\documentclass[11pt,a4paper]{article}
\usepackage{amsmath,amsthm,amsopn,amsfonts,graphicx,amssymb,dsfont,color,soul}

\usepackage[dvipsnames]{xcolor}
\usepackage{paralist}

\usepackage{hyperref}

\usepackage[left=25mm,right=25mm,top=25mm,bottom=25mm,a4paper]{geometry}

\def\N{{\mathbb N}}
\def\R{{\mathbb R}}

\usepackage{psfrag}
\usepackage{graphicx}
\usepackage{mathdots}
\usepackage{wasysym}
\usepackage{subfigure}
\usepackage{url}
\usepackage{cite}
\usepackage{array}
\usepackage{mathtools}
\usepackage{mathrsfs}
\usepackage{float}
\usepackage{epsfig}
\usepackage{caption}
\usepackage{kotex}
\usepackage{tikz}
\usepackage{bbm}

\theoremstyle{plain}
\newtheorem{theorem}{Theorem}

\newtheorem{assumption}{Assumption}
\newtheorem{proposition}[theorem]{Proposition}
\newtheorem{lemma}[theorem]{Lemma}
\newtheorem{corollary}[theorem]{Corollary}

\newtheorem{definition}[theorem]{Definition}

\newtheorem{remark}{Remark}
\newtheorem{example}{Example}

\theoremstyle{definition}

\definecolor{green}{rgb}{0,0.6,0}

\numberwithin{equation}{section}
\numberwithin{theorem}{section}
\def\ul{\underline}
\def\W{\mathcal{W}}
\def\ais{asymptotic invasion shape}
\def\1{\mathbbm{1}}
\def\Sph{{\mathbb{S}}^{N-1}}
\def\.{\cdot}
\def\t{\tilde}

\def\L{\mathcal{L}}

\def\mc{\mathcal}

\DeclareMathOperator\inter{int}
\DeclareMathOperator\supp{supp}
\DeclareMathOperator\conv{conv}
\DeclareMathOperator\dist{dist}
\DeclareMathOperator\tr{tr}

\DeclareMathOperator\esssup{esssup}

\DeclareMathOperator\dom{dom}

\newenvironment{formula}[1]{\begin{equation}\label{#1}}
                       {\end{equation}\noindent}

\def\Fi#1{\begin{formula}{#1}}
\def\Ff{\end{formula}\noindent}

\begin{document}

\title{\bf{The asymptotic invasion shape for nonlocal Fisher-KPP equations}}

\author{Matthieu Alfaro$^{\hbox{\small{ a}}}$, Lele Du$^{\hbox{\small{ b}}}$ and Luca Rossi$^{\hbox{\small{ b}}}$\\
\\
\footnotesize{$^{\hbox{a }}$Univ. Rouen Normandie, LMRS, CNRS, Rouen, France}\\
\footnotesize{$^{\hbox{b }}$SAPIENZA Univ Roma, Instituto ``G.~Castelnuovo'', Roma, Italy}}
\date{}

\maketitle

\begin{abstract}

We investigate the asymptotic invasion shape for nonlocal Fisher--KPP equations with exponentially bounded convolution kernels. We aim to understand how the underlying geometry of the kernel and the strength of the reaction jointly determine the large-time shape of propagation.

We show that two distinct limiting geometries emerge in the extreme reaction regimes. In the strong-reaction limit $f'(0)\to+\infty$, for $\rho$-gauge-convolution kernel, the suitably rescaled asymptotic invasion shape converges to the $\rho$-ball. In contrast, in the weak-reaction limit $f'(0)\to0^+$, after subtracting the possible drift, the rescaled asymptotic invasion shape converges to the ellipsoid determined by the second-moment matrix of the kernel.

We also analyze the finite-reaction regime $0<f'(0)<+\infty$, in which geometric rigidity turns out to be exceptional rather than generic. In particular, for $\ell_p$-norm-convolution kernels with $p\neq2$, the asymptotic invasion shape is never a closed $\ell_p$-ball at any finite reaction, even though the $\ell_p$-geometry is recovered in the strong-reaction regime.

\medskip
\noindent{\small{{\em Keywords}: Nonlocal Fisher--KPP equation; Gauge-convolution kernel; Asymptotic invasion shape; Convex geometry.}}

\medskip
\noindent{\small{{\em Mathematics Subject Classification}:  45K05, 35K57, 35B40, 52A20.}}
\end{abstract}

\tableofcontents

\section{Introduction}

The spatial propagation of biological invasions, epidemic outbreaks, and advantageous genes is a classical topic in mathematical biology and population dynamics. Since the
pioneering works of Fisher \cite{Fisher}, Kolmogorov--Petrovsky--Piskunov \cite{Kol-Pet-Pis-37}, and Aronson--Weinberger \cite{Aro-Wei-75}, the standard mathematical framework for such phenomena has been the Fisher--KPP equation with local diffusion. In that setting, dispersal is described by Brownian motion, or more generally by an elliptic diffusion operator. For the classical homogeneous case,
\[
    u_t = \tr(A D^2 u) + f(u), \qquad t>0,\ x\in \mathbb{R}^N,
\]
where $A$ is a constant symmetric positive definite matrix and $f$ is of KPP type (see below for a precise statement), the initially compactly supported populations invade space with a deterministic spreading speed. The geometry of this invasion is described by the Freidlin--G\"artner formula \cite{FG}, which reconstructs the spreading set from the minimal wave speeds. In the isotropic case $A=dI_N$, the spreading set is a Euclidean ball, while for a general diffusion matrix it is an ellipsoid determined by $A$, see \cite{Ber-Ham-02,Jon-83,HR-FG,BHN05,RossiFG,rossi2026} for further developments. Thus, the diffusion operator determines the geometric type of the invasion region, the reaction term changes the scale of propagation, but not the underlying geometry.

However, many dispersal processes arising in ecology, epidemiology and spatial genetics are not well described by purely local motion. Rare but significant long-range events, such as wind-borne seed transport, migration across fragmented habitats, or pathogen transmission through transportation networks, may have a decisive effect on large-scale spreading. Such mechanisms naturally lead to integro-differential models, in which dispersal is driven by a jump kernel rather than by a second-order differential operator. This raises the following geometric question: to what extent is the eventual invasion region determined by the geometry of the jump kernel, and to what extent can it be modified by the reaction dynamics?

In this paper, we therefore study the nonlocal Fisher--KPP equation
\begin{equation}\label{convolution-J}
    u_t = J * u - u + f(u), \qquad t>0,\ x\in \R^N,
\end{equation}
where $f$ is of KPP type and $J$ is a probability density describing the jump distribution. In ecological and population-dynamical models, convolution operators arise when nonlocal dispersal includes spatial jumps, especially long-range movements that cannot be captured by local diffusion. In spatially homogeneous environments, the resulting dynamics are translation invariant, and the basic well-posedness theory, together with the persistence of the hair-trigger effect, has been established in \cite{CD,Fin-Tka-18,Lut-Pac-Lew-05,Schumacher}.

A crucial feature of the nonlocal theory is that the propagation behavior depends on the tails of the kernel. Heavy-tailed kernels may lead to accelerating fronts and the loss of finite spreading speed, see \cite{Gar-11,Cab-Roq-13} (and \cite{Ham-Roq-10} for heavy-tailed initial data in a local context). In that heavy-tailed regime, the classical Wulff-shape description breaks down. By contrast, when the kernel is exponentially bounded, planar traveling waves exist \cite{CD,Schumacher,SZ,ZLW,CJDM,AGT,SLW}, and the propagation recovers a finite spreading speed. What remains much less understood is the geometry of the corresponding spreading set in higher dimensions. Existing results identify the spreading speed, but do not resolve the finer question of how the spreading set depends on the interaction between nonlocal dispersal and reaction. The main purpose of the present work is to address this question. Our result will show that, unlike in the local diffusion setting, the linear growth rate $f'(0)$ does not merely rescale the propagation: it changes the geometry of the spreading set itself.

Our main object is the \emph{asymptotic invasion shape} (denoted by $\W$ in Definition \ref{def:W}). Before specifying the class of kernels considered in this paper, it is useful to place our setting within the broader framework of heterogeneous dispersal. If one suppresses the reaction term, a general mass-preserving jump process in a spatially heterogeneous environment can be written as 
\[
u_t=\int_{\mathbb R^N}\mathcal J(y,x)u(t,y)dy-a(x)u(t,x),
\qquad
a(x):=\int_{\mathbb R^N}\mathcal J(x,y)dy,
\]
where the nonnegative kernel $\mathcal J(x,y)$ represents the jump rate from $x$ to $y$ and $a(x)$ is the total jump rate out of the point $x$. In this formulation, the departure and arrival points play distinct roles, allowing one to encode environmental heterogeneity, directional bias, or more general spatially dependent nonlocal dispersal. We refer to \cite{Hut-Mar-Mis-Vic-03} for the derivation of such continuous-time models from discrete random walks, and to \cite{Alf-Gil-Kim-Pel-Seo-22} for related singular-limit results.

In this paper, we restrict attention to the translation-invariant case
\[
\mathcal J(x,y)=J(y-x),
\]
that is, to \emph{convolution kernels}. This is the nonlocal analogue of restricting, in the local diffusion setting, to constant-coefficient operators. In both cases, translation invariance removes environmental heterogeneity and leaves the geometry of dispersal as the primary source of anisotropy. For convolution kernels, the total jump rate reduces to the constant
\[
a(x)=\int_{\R^N}\mathcal J(x,y)dy=\int_{\R^N}J(z)dz=:a,
\]
which can be normalized to $a=1$ by a rescaling of time.

Some of our results will concern convolution kernels that are induced by a geometric {\em gauge} on $\mathbb R^N$, that is
\[
J(x-y)=K(\rho(x-y)).
\]
We refer to them as \emph{gauge-convolution kernels}, see Assumption \ref{ass:conv-gauge-kernel}. In particular, if 
$\rho$ is even, then it is a norm and this reduces to the class of \emph{norm-convolution kernels} $J(x-y)=K(\|x-y\|)$, see Remark \ref{rem:gauge-convolution kernel}.

Another relevant subclass of nonlocal kernels is obtained by requiring the jump intensity to depend only on the distance $d$ between the two endpoints, namely the \emph{metric kernels}
\[
\mathcal J(x,y)=K(d(x,y)).
\]
Such kernels combine two distinct features: the geometry of the jump, determined by the distance $d$, and the possible spatial heterogeneity of the environment, reflected in the separate dependence on $x$ and $y$. In particular, if $d$ is translation invariant, then $d(x,y)=d(0,x-y)$, and therefore
\[
J(x-y)=K(d(0,x-y))
\]
is a convolution kernel. 
We call this class the \emph{metric-convolution kernels}, which contains the norm-convolution kernels. 

Under the above setting, one may ask whether the asymptotic invasion shape reproduces the underlying jump geometry, or whether the interaction between reaction and nonlocal dispersal selects a different one. One might expect that the asymptotic invasion shape simply reduces to the closed gauge ball associated to the kernel geometry, however, we shall show that this intuition is wrong. The asymptotic invasion shape is not a passive imprint of the jump geometry, but the outcome of a diffusion-reaction-dependent geometric selection mechanism. Furthermore, its geometry changes qualitatively with the reaction rate $f'(0)$. This phenomenon has no analogue in the classical local problem.

\medskip

The paper is organized as follows. 

In Section \ref{s:W}, we set up the problem and state
the main results. We recall the definition of the asymptotic invasion shape and the Wulff construction for exponentially bounded convolution kernels. After this preparation, we state the main results of the paper.

In Section \ref{s:convex}, we present the analytical and geometric tools used throughout the paper. We develop the convex-analytic framework needed to describe the asymptotic invasion shape and study the basic properties of the associated minimization problem.

In Section \ref{s:r-to-infty}, we focus on the strong-reaction limit
$f'(0)\to+\infty$. We derive the appropriate scaling of the asymptotic invasion shape, and prove that for gauge-convolution kernels the rescaled asymptotic invasion shape converges to the corresponding gauge ball.

In Section \ref{s:r-to-zero}, we turn to the weak-reaction limit
$f'(0)\to0^+$. After subtracting the possible drift and rescaling by the 
diffusive factor, we prove that the rescaled asymptotic invasion shape converges to the ellipsoid determined by the second-moment matrix of the jump distribution.

In Section \ref{s:not-p-ball}, we analyze the finite-reaction regime $0<f'(0)<+\infty$, where the
competition between reaction and tail decay is genuinely visible. We study the regularity and rigidity of the asymptotic invasion shape. The main conclusion is that the finite-reaction asymptotic invasion shape is not a passive copy of the $\ell_p$-geometry of the kernel.

\section{The asymptotic invasion shape}\label{s:W}

In this section, we define the asymptotic invasion shape within the nonlocal setting and formulate our main results on its qualitative behavior in the strong-, weak- and finite-reaction regimes.

\subsection{Setting of the problem}

We fix the framework for the nonlocal Fisher--KPP equation \eqref{convolution-J}. The assumptions on the kernel $J$ and the KPP nonlinearity $f$ are stated below. Henceforth, we denote by $|\cdot|$ the Euclidean norm in $\mathbb{R}^N$ and by $B(x_0,R)$ the Euclidean ball of center $x_0$ and radius $R$.

\begin{assumption}[Convolution kernel]\label{ass:conv-kernel}
The convolution kernel $J$ belongs to
$L^1(\mathbb{R}^N)\cap L^\infty(\mathbb{R}^N)$,  is nonnegative and normalized by
\[
\int_{\mathbb{R}^N}J(x)dx=1.
\]
Moreover, $J$ has an exponential moment:
\begin{equation}\label{lambda0}
\exists\,\lambda_0>0 \quad \text{such that}\quad
\int_{\mathbb{R}^N}J(x)e^{\lambda_0|x|}dx<+\infty,
\end{equation}
and is nondegenerate near the origin:
\begin{equation}\label{nearzero}
\exists\,\tau>0 \quad \text{such that}\quad
J\ge \tau\1_{B(0,\tau)}.
\end{equation}
\end{assumption}

\begin{remark}
Condition \eqref{nearzero} ensures a local coupling in the dynamics by ruling out kernels whose support stays away from the origin. Without this condition, the evolution may decompose into disjoint invariant components, causing the failure of the strong comparison principle and possibly leading to anomalous propagation behavior.

Moreover, \eqref{nearzero} yields a uniform lower bound on the second moments: 
\begin{equation}\label{positivesecond}
m(\xi):=\int_{\mathbb{R}^N}(x\cdot \xi)^2J(x)dx
\ge
\tau\int_{B(0,\tau)}(x\cdot \xi)^2dx=
\frac{\tau}{N}\int_{B(0,\tau)}|x|^2dx
\end{equation}
uniformly in $\xi\in\Sph$. Hence the kernel $J$ is nondegenerate in every direction.

Assumption \eqref{lambda0} is equivalent to the seemingly weaker condition
\begin{equation}\label{weaker-condition}
\forall\,\xi\in\Sph, \quad \exists\,\lambda_\xi>0
\quad \text{such that} \quad
\int_{\mathbb{R}^N} J(x)e^{\lambda_\xi x\cdot \xi}dx<+\infty.
\end{equation}
Indeed, let $(e_1,\dots,e_N)$ be the canonical basis of $\mathbb{R}^N$, and consider the $2N$ closed cones
\[
E_i^\sigma:=\left\{x\in\mathbb{R}^N: |x|\le \sqrt{N}x\cdot(\sigma e_i)\right\},
\qquad i=1,\dots,N,\ \sigma\in\left\{\pm1\right\}.
\]
These cones cover $\mathbb{R}^N$. Applying \eqref{weaker-condition} to the directions $\sigma e_i$, we find numbers $\lambda_i^\sigma>0$ such that
\[
\int_{\mathbb{R}^N}J(x)e^{\lambda_i^\sigma x\cdot(\sigma e_i)}dx<+\infty
\qquad \text{for all } i=1,\dots,N,\ \sigma\in\left\{\pm1\right\}.
\]
Set
\[
\lambda_0:=\frac{1}{\sqrt N}\min_{1\le i\le N,\ \sigma\in\left\{\pm1\right\}}\lambda_i^\sigma>0.
\]
If $x\in E_i^\sigma$, then
\[
\lambda_0|x|
\le \frac{\lambda_i^\sigma}{\sqrt N}|x|
\le \lambda_i^\sigma x\cdot(\sigma e_i).
\]
Therefore,
\[
\begin{aligned}
\int_{\mathbb{R}^N}J(x)e^{\lambda_0|x|}dx
\le \sum_{i=1}^N\sum_{\sigma\in\left\{\pm1\right\}}
\int_{E_i^\sigma}J(x)e^{\lambda_i^\sigma x\cdot(\sigma e_i)}dx <+\infty.
\end{aligned}
\]
Hence \eqref{lambda0} follows.
\end{remark}

In addition to Assumption \ref{ass:conv-kernel}, we will place ourselves in a more structured setting, in order to extract explicit geometric information on the asymptotic invasion shape. For this reason, part of our analysis will be carried out within the class of gauge-convolution kernels $J=K(\rho)$, where the jump geometry is determined by a convex positively $1$-homogeneous gauge $\rho$. This framework provides a natural class of anisotropic kernels in which the ambient geometry is explicitly prescribed by the gauge $\rho$. It is therefore well suited to analyzing how the geometry of the jump kernel interacts with the reaction to determine the asymptotic invasion shape.

\begin{assumption}[Gauge-convolution kernel]\label{ass:conv-gauge-kernel}
In addition to Assumption \ref{ass:conv-kernel}, the convolution kernel $J$ has the form $J(x)=K(\rho(x))$, where $K:[0,+\infty)\to[0,+\infty)$ and $\rho:\mathbb R^N\to[0,+\infty)$ is a {\em positive gauge}, i.e., it is:
\begin{enumerate}[$(a)$]
\item Positive: $\rho(x)>0$ for all $x\neq0$;
\item Positively homogeneous: $\rho(tx)=t\rho(x)$ for all $t\ge0,\ x\in\R^N$;
\item Subadditive: $\rho(x+y)\le \rho(x)+\rho(y)$ for all $x,y\in\R^N$.
\end{enumerate}
\end{assumption}

Based on the above definition of the gauge $\rho$, we consider the  \emph{polar gauge}
\Fi{polar-gauge}
\rho^\circ(z):=\max_{\rho(x)\le1}x\cdot z,
\qquad z\in\mathbb R^N.
\Ff
For $x_0\in\mathbb R^N$ and $R>0$, we write
\[
B_\rho(x_0,R):=\{x\in\mathbb R^N: \rho(x-x_0)<R\}
\]
for the corresponding \emph{gauge ball}, i.e. $\rho$-ball, and $\Sph_\rho:=\partial B_\rho(0,1)$ for its unit sphere. The closed $\rho$-ball can be expressed via the dual formula
\begin{equation}\label{dual-rho-ball}
\overline{B_\rho(0,R)}
=
\bigcap_{\xi\in\Sph}
\left\{
x\in\mathbb R^N: x\cdot\xi\le R\rho^\circ(\xi)
\right\}.
\end{equation}

\begin{remark}\label{rem:gauge-convolution kernel} 
Assumption \ref{ass:conv-gauge-kernel} contains several familiar classes of kernels.
\begin{enumerate}[1.]

\item 
Properties $(b)$-$(c)$ imply that the gauge function~$\rho$ is convex.
If in addition it is even, then it is a norm on $\mathbb R^N$, and $J=K(\rho)$ is a norm-convolution kernel. 
In that case the gauge ball is a geodesic ball and 
the polar gauge $\rho^\circ$ coincides with the usual dual norm.
In general the gauge $\rho$ may not be even, 
thus Assumption \ref{ass:conv-gauge-kernel} allows for asymmetric jump geometries. 

\item If $\rho(x)=\sqrt{x^TAx}$, with a symmetric positive definite $N\times N$ matrix $A$ (we may assume without loss of generality that $A$ is symmetric since the antisymmetric part of $A$ does not contribute to the quadratic form), then $\rho$ is an elliptic norm (i.e.~it is induced by a scalar product), and we call $J(x)=K(\sqrt{x^TAx})$  an {\em elliptic-norm-convolution kernel}.

\item If $\rho(x)=\|x\|_p$, with the $\ell_p$-norm
\begin{align*}
\|x\|_{p}:=\left\lbrace 
\begin{aligned}
&\left(\sum_{i=1}^{N}|x_i|^{p}\right)^{\frac{1}{p}},&&1\leq p<+\infty,\\[4pt]
&\max_{1\leq i\leq N}\left|x_{i}\right|,&&p=+\infty,
\end{aligned}
\right.
\end{align*}
we call $J(x)=K(\|x\|_p)$ an {\em $\ell_p$-norm-convolution kernel}. Its polar gauge, defined by \eqref{polar-gauge}, is
\[
\rho^\circ(z)=\max_{\|x\|_p\le1}x\cdot z=\|z\|_{p'},
\]
where $p'\in[1,+\infty]$ is the conjugate exponent of $p$,
defined by $\frac1p+\frac1{p'}=1$
with the usual convention $\frac1{+\infty}=0$.

\item The gauge $\rho$ is viewed as the \emph{Minkowski functional} (see definition in Section \ref{ss:convex}) of the unit gauge ball $B_\rho(0,1)$, namely
\[
\rho(x)=\inf\{t>0:x\in t\overline{B_\rho(0,1)}\}.
\]
\end{enumerate}
\end{remark}

Throughout the paper, even if not stated, we  assume that the nonlinearity $f$ is of KPP type.

\medskip

\noindent{\bf KPP Assumption}. {\em The function
$f:\mathbb{R}\to\mathbb{R}$ is locally Lipschitz-continuous on $[0,1]$, satisfies $f(0)=f(1)=0$ and
\[
r:=f'(0)>0,\qquad 0<f(u)\le ru
\qquad \text{for all } u\in(0,1).
\]
}

The KPP condition implies that the propagation is driven by the leading edge of the front. In particular, the asymptotic spreading speed is governed by the linearization at $u=0$, and therefore by the growth rate $r$.

\subsection{Definition of the asymptotic invasion shape}

A central object in this paper is the asymptotic invasion shape, which describes the large-time propagation of solutions through the geometry of the rescaled level sets. It separates the invaded region, where the solution approaches $1$, from the exterior region, where it approaches $0$. We denote by $\inter(A)$ the interior of a set $A$.

\begin{definition}[Asymptotic invasion shape]\label{def:W}
A set $\W\subset\mathbb{R}^N$, which coincides with the closure of its interior, is called an \emph{asymptotic invasion shape} for \eqref{convolution-J} if, for every solution $u=u(t,x)$ issued from a nontrivial compactly supported initial datum $0\leq u_0\leq 1$, one has
\begin{equation}\label{ais}
\begin{cases}
\displaystyle \lim_{t\to+\infty}\left(\inf_{x\in C}  u(t,tx)\right)=1
& \text{for every compact set } C\subset \inter(\W),\vspace{3pt}\\
\displaystyle \lim_{t\to+\infty}\left(\sup_{x\in C} u(t,tx)\right)=0
& \text{for every closed set } C\subset \mathbb{R}^N\setminus \W.
\end{cases}
\end{equation}
\end{definition}

This notion was formulated in \cite{RossiFG} under the name of {\em asymptotic set of 
spreading}.
The requirement that $\W$ coincides with the closure of its interior is a natural topological regularity condition, and guarantees the uniqueness of the asymptotic invasion shape whenever it exists.

Since the solution $u$ converges to $1$ in the interior of $t\W$, and to $0$ in its exterior, 
it follows that the upper level sets of $u$ expand asymptotically like~$t\W$. More precisely, one has
\Fi{WHaus}
\forall \eta\in(0,1),\qquad
\frac1t\left\{x\in\mathbb{R}^N:u(t,x)\ge \eta\right\}\longrightarrow \W
\qquad \text{as } t\to+\infty.
\Ff
Above and in the rest of the paper, convergence of sets is always understood with respect to the Hausdorff distance, which is defined by
\[
d_{\mathcal H}(A,B):=
\max\left(
\sup_{x\in A}\Big(\dist(x,B)\Big),
\sup_{y\in B}\Big(\dist(y,A)\Big)
\right).
\]
The convergence in \eqref{WHaus} readily follows from the definition 
\eqref{ais} and the compactness of $\W$ (see Lemma \ref{lem:support-function}). We refer to \cite[Theorem 2.4]{HR-FG} for a derivation of this fact in the local case \footnote{We note that \cite{HR-FG} defines the asymptotic invasion shape as the interior of our set $\W$, but this difference is immaterial for  the Hausdorff distance.}.

A fundamental fact is that the asymptotic invasion shape is determined by the minimal speeds of planar traveling fronts through a Wulff construction. This connection is closely
related to the works \cite{Fin-Kon-Tka-19,SZ,Wei-82,Cao-Du-Li-Li19,Lut-Pac-Lew-05,PengZhao2016}. Actually, for each $\xi\in\Sph$, there exists a minimal speed $c^*(\xi)\in\mathbb{R}$ such that \eqref{convolution-J} admits a traveling front of the form
\[
u(t,x)=\varphi(x\cdot\xi-ct),
\qquad
\varphi(-\infty)=1,
\qquad
\varphi(+\infty)=0,
\]
if and only if $c\ge c^*(\xi)$, see for instance \cite{CD,Schumacher,SZ,ZLW} in the symmetric case and \cite{CJDM,AGT,SLW,DuFangNi2025} in the asymmetric case. Then, the
asymptotic invasion shape $\W$, according to the Wulff shape established in \cite{Fin-Kon-Tka-21,Wei-82,GLL,RoquejoffreZhang2026}, is given by 
\begin{equation}\label{W-FG}
\W=\bigcap_{\xi\in\Sph}\left\{x\in\mathbb{R}^N: x\cdot\xi\le c^*(\xi)\right\}.
\end{equation}

The representation \eqref{W-FG} is formulated in terms of supporting half-spaces and is well suited to convex-geometric arguments established in Section \ref{s:convex}. In particular, after translating to a frame moving with a suitable speed $\mathbf{v}$, one may equivalently write $\W_{\mathbf v}:=\W-\{\mathbf v\}$ in radial form:
\[
\W_{\mathbf v}=\left\{\rho e:0\le \rho\le w_{\mathbf v}(e), e\in\Sph\right\},
\]
where $w_{\mathbf v}(e)$ is the positive {\em spreading speed} in the direction $e$
for the problem in the moving frame. Thus, the Wulff representation \eqref{W-FG} and the radial representation provide two descriptions of the same object: the former is adapted to convex geometry, while the latter is adapted to spreading dynamics. We shall return to this correspondence in Section \ref{ss:support-function} through the Freidlin--G\"artner formula in a moving frame.

Under KPP assumption, the determination of $c^*(\xi)$ reduces to the linearized equation at the unstable equilibrium $u\equiv0$,
\begin{equation}\label{linearized}
u_t=J*u-u+ru,\qquad r:=f'(0).
\end{equation}
Looking for solutions of the form $e^{-\lambda(x\cdot\xi-ct)}$, $\lambda>0$ leads formally to the dispersion relation
\begin{equation}\label{dispersion}
c=\frac{1}{\lambda}
\left(
\int_{\mathbb{R}^N}J(x)e^{\lambda x\cdot\xi}dx
-1+r
\right).
\end{equation}
Unlike the local diffusion case, this ansatz is meaningful only when the exponential moment in the chosen direction is finite. This yields the exponential integrability threshold
\begin{equation}\label{abssica}
\Lambda(\xi):=
\sup\left\{\lambda>0: \int_{\mathbb{R}^N}J(x)e^{\lambda x\cdot\xi}dx<+\infty\right\},
\qquad \xi\in\Sph.
\end{equation}
The minimal wave speed is therefore given by the variational characterization
\begin{equation}\label{c*}
c^*(\xi)=
\inf_{\lambda\in(0,\Lambda(\xi))}
\frac{1}{\lambda}
\left(
\int_{\mathbb{R}^N}J(x)e^{\lambda x\cdot\xi}dx
-1+r
\right),
\end{equation}
see \cite{SZ,CJDM,Fin-Kon-Tka-21} and the references therein. 

When $J$ is compactly supported, or more generally decays super-exponentially, there holds $\Lambda(\xi)=+\infty$ for every $\xi\in\Sph$. By contrast, kernels with purely exponential tails may lead to finite values of $\Lambda(\xi)$. A key issue in the present work is whether the infimum in \eqref{c*} is achieved at some interior point $\lambda\in(0,\Lambda(\xi))$, or instead is approached only in the limit $\lambda\to\Lambda(\xi)^-$. This distinction is at the heart of the reaction-driven/tail-constrained dichotomy that will play a central role in this work.

\subsection{Main results}

Of particular interest to us is understanding the link between the \ais\ $\W$, 
the geometry underlying the diffusion kernel $J$, and the amplitude of the reaction term $f$.

As a benchmark, we consider elliptic-norm-convolution kernels.

\begin{example}\label{ex:elliptic}
Let $J=K(\|\.\|)$ be an elliptic-norm-convolution kernel with
\Fi{elliptic}
\|x\|=\sqrt{x^TAx},
\Ff
where $A$ is a symmetric positive definite $N\times N$ 
matrix. 
In such a case the norm is {\em elliptic}, i.e.~induced by a scalar product,
and therefore can be reduced to the Euclidean norm by a linear change of variables. More precisely, let $u$ be a solution to the equation
\begin{equation}
    \label{benchmark}
u_t
=
\int_{\mathbb{R}^N}K(\sqrt{y^TAy})u(t,x-y)dy-u
+f(u).
\end{equation}
Rewriting $\sqrt{y^TAy}=|\sigma y|$ with $\sigma:=\sqrt{A}$ (the unique symmetric positive definite matrix such that $\sigma^2=A$), 
one sees that
$\tilde u(t,x):=u(t,\sigma^{-1}x)$ solves the equation 
\[
\tilde u_t
=
\int_{\mathbb{R}^N}\frac1{\sqrt{\det A}}\;K(|z|)\tilde u(t,x-z)dz-\tilde u
+f(\tilde u)=\frac1{\sqrt{\det A}}\;K(|\cdot|)*\tilde u-\tilde u+f(\tilde u).
\]
The kernel in the equation above is radial so that
the minimal wave speed is independent of the direction, i.e. $c^*(\xi)\equiv c^*$ for all $\xi\in\Sph$,
and the the associated \ais\ is a closed Euclidean ball $\overline{B(0,R)}$  for some $R>0$ depending on $A$, $K$ and $r$. Since
\[
\frac1t\left\{x\in\mathbb{R}^N: u(t,x)\geq \eta\right\}
=
\frac1t
\left\{
z\in\mathbb{R}^N: \tilde u\left(t,\sigma z\right)\geq \eta
\right\},
\]
passing to the large-time limit and employing \eqref{WHaus}, one finds
that the \ais\ for the original equation \eqref{benchmark} is the closed ellipsoid
\[
\W=
\left\{
z\in\mathbb{R}^N: z^TAz\leq R^2
\right\}
=\sigma^{-1}\left(\overline{B(0,R)}\right).
\]
\end{example}

In the above example, 
the \ais\ coincides with a closed geodesic ball, corresponding to the norm of the kernel, 
regardless of the growth rate~$r$. The latter
just affects the size of the ball.
The final objective of our study is to understand whether such 
rigid behavior is a general fact, or it is a 
specific feature of elliptic-norm-convolution kernels.

In order to answer this question, we derive several properties of the \ais, which are of independent interest. We analyze three regimes: the strong-reaction limit $f'(0)\!\to\!+\infty$, the weak-reaction limit $f'(0)\!\to\!0^+$, and the finite-reaction regime $0<f'(0)<+\infty$.

For each direction $\xi\in\Sph$, we define the \emph{moment generating function} (also viewed as the two-side Laplace transform of the kernel)
\[
    F_\xi(\lambda):=
    \int_{\R^N}J(x)e^{\lambda x\cdot\xi}dx\;\in\,(0,+\infty],
\]
and its abscissa of convergence 
\[
    \Lambda(\xi):=
    \sup\left\{\lambda>0: F_\xi(\lambda)<+\infty\right\},
\]
which satisfies $\Lambda(\xi)\in[\lambda_0,+\infty]$ by assumption 
\eqref{lambda0}. 
The minimization problem \eqref{c*} in direction $\xi$ is equivalent to 
\begin{equation}\label{c*main}
c^*(\xi)=\inf_{\lambda\in(0,\Lambda(\xi))}
\frac{F_\xi(\lambda)-1+r}{\lambda},
\qquad r=f'(0).
\end{equation}
Throughout the paper, $\W$ is the asymptotic invasion shape for \eqref{convolution-J}, which depends on the growth rate $r$.
However, in most places, we omit the reference to $r$ in the notation of $\W$.

We recall that in the following the convergence of sets is always understood with respect to the Hausdorff distance.

\refstepcounter{subsubsection}
\subsubsection*{\thesubsubsection\quad Strong-reaction regime}

We first consider the regime in which the reaction becomes large. In this limit, the minimization problem \eqref{c*main} is driven toward large exponential rates, or toward the right endpoint of the admissible interval. Consequently, the leading-order propagation is determined by the far-tail geometry of the kernel.

Let 
\[G_\xi(\lambda):=\ln F_\xi(\lambda)\;\in\,(-\infty,+\infty],\] 
be the \emph{cumulant generating function}. 
The first result gives the strong-reaction asymptotics for general convolution kernels.

\begin{theorem}[Convolution kernels, $r\to+\infty$]\label{thm:con_infty}
Let $J$ satisfy Assumption \ref{ass:conv-kernel}.
\begin{enumerate}[$(1)$]
\item Assume that $\Lambda(\xi)=+\infty$ for all $\xi\in\Sph$ and that there exist $a\in[1,+\infty)$ and a function
$L:\Sph\to(0,+\infty)$ such that
\[
    \lim_{\lambda\to+\infty}
    \sup_{\xi\in\Sph}
    \left|
    \frac{G_\xi(\lambda)}{\lambda^a}-L(\xi)
    \right|=0.
\]
Then
\[
    \frac{(\ln r)^{1/a}}{r}\W
    \longrightarrow
    \bigcap_{\xi\in\Sph}
    \left\{
    x\in\R^N: x\cdot\xi\le L(\xi)^{1/a}
    \right\}
    \qquad \text{as } r\to+\infty.
\]

\item Assume that $\Lambda(\xi)<+\infty$ for all $\xi\in\Sph$. Then
\[
    \frac1r\W
    \longrightarrow
    \bigcap_{\xi\in\Sph}
    \left\{
    x\in\R^N: x\cdot\xi\le \frac{1}{\Lambda(\xi)}
    \right\}
    \qquad \text{as } r\to+\infty.
\]
\end{enumerate}
\end{theorem}

\begin{remark}\label{rem:remark1}
Here are some comments about Theorem \ref{thm:con_infty}.
\begin{enumerate}[1.]
\item 
The two parts of Theorem \ref{thm:con_infty} correspond to the two homogeneous regimes in which $\Lambda$ is either identically infinite or everywhere finite on $\Sph$. If $\Lambda$ takes both finite and infinite values (for instance, in dimension $N=2$, consider $J(x)=Ce^{-\vert x_1\vert-x_2^2}$, where $x=(x_1,x_2)$ and $C>0$ is the adequate normalization constant), then the large-reaction behavior becomes anisotropic as $r\to+\infty$. In particular, there is in general no single scalar normalization $\varphi(r)$ such that the rescaled sets $\varphi(r)\W$ converge to a nondegenerate limiting shape in the mixed case. 

\item Since $L$ in statement $(1)$ is the uniform limit of $G_\xi(\lambda)/\lambda^a$, it is 
continuous on~$\Sph$.

\item If $J$ is even, then $\W$ is centrally symmetric. However,  
$\W$ may not be centrally symmetric for asymmetric kernels.

\item Theorem \ref{thm:con_infty} implies that for all sufficiently large $r$, invasion (pointwise converge to $1$) occurs for all nontrivial, compactly supported initial data (note that $\Lambda\geq \lambda_0$ in \eqref{lambda0}).
It also gives the asymptotics of the spreading speed as $r\to+\infty$: 
$r/(\ln r)^{1/a}$ in the case $(1)$, $r$ in the case~$(2)$.

\end{enumerate}
\end{remark}

\begin{remark}\label{rem:tail-driven} The two alternatives in Theorem~\ref{thm:con_infty} correspond to two different tail mechanisms. When $r\to+\infty$, the minimization problem \eqref{c*main} is driven toward large $\lambda$. In this regime, the minimizing exponential rate is determined by the far-tail of its exponential moments. The formal analysis is as follows.

In case $(1)$, at the level of exponential scales, the minimizer $\lambda^*(\xi)$ of \eqref{c*main} solves
\[
\lambda F_\xi'(\lambda)-F_\xi(\lambda)+1-r=0.
\]
The assumption $G_\xi(\lambda)\sim L(\xi)\lambda^a$  as $\lambda\to+\infty$ implies that the leading balance is, as $r\to+\infty$, $aL(\xi)(\lambda^*)^aF_\xi(\lambda^*)\sim r$, which gives $\ln F_\xi(\lambda^*)\sim \ln r$ and therefore
\[
\lambda^*(\xi)\sim\left(\frac{\ln r}{L(\xi)}\right)^{1/a}.
\]
The balance also gives $F_\xi(\lambda^*)-1+r\sim r$ and consequently
\[
c^*(\xi)
\sim
\frac{r}{(\ln r)^{1/a}}L(\xi)^{1/a}.
\]

In case $(2)$, the admissible exponential rates are bounded above by $\Lambda(\xi)$. Since the dominant term of \eqref{c*main} is $r/\lambda$, minimization pushes $\lambda^*(\xi)$ to the right endpoint $\Lambda(\xi)$ as $r\to+\infty$. One is therefore led to the asymptotic law
\[
c^*(\xi)\sim \frac{r}{\Lambda(\xi)}.
\]
 \end{remark}
 
We derive some consequences of Theorem \ref{thm:con_infty}. We begin with the case of compactly supported convolution kernels. In this setting, the large-$\lambda$ asymptotics of $G_\xi(\lambda)$ are linear, and the coefficients $L(\xi)$ are
precisely given by the support function of $\supp J$. Hence the asymptotic invasion shape reduces to the convex hull of $\supp J$, denoted by
$\conv(\supp J)$.

\begin{corollary}[Compactly supported convolution kernels, $r\to+\infty$]\label{cor:compact}
Let $J$ be a convolution kernel satisfying Assumption \ref{ass:conv-kernel},
which in addition is compactly supported. Then    
\[
\frac{\ln r}{r}\W
\longrightarrow \conv(\supp J)
\qquad \text{as } r\to+\infty.   
\]
\end{corollary}

Corollary \ref{cor:compact} shows that, for compactly supported kernels, the strong-reaction regime only involves the extremal points of the support of $J$ in each direction, and
it is unaffected by the detailed distribution of mass inside $J$. This is consistent with the variational characterization of~$c^*(\xi)$: the dominant contribution comes from those jumps maximizing the projection $x\cdot\xi$.

Theorem \ref{thm:con_infty} and Corollary \ref{cor:compact} become more explicit for the 
subclass of gauge-convolution kernels $J=K(\rho)$, where the strong-reaction regime recovers the geometry induced by $\rho$. 

\begin{theorem}[Gauge-convolution kernels, $r\to+\infty$]\label{thm:gauge_infty}
Let $J=K(\rho)$ satisfy Assumption \ref{ass:conv-gauge-kernel}. Then the following limits hold.

\begin{enumerate}[$(1)$]
\item If $K$ is compactly supported, then
\[
\frac{\ln r}{r}\W
\longrightarrow
B_\rho(0,R_K)
\qquad \text{as } r\to+\infty, 
\]
with
\[
R_K:=\esssup\{s\ge0: K(s)>0\}.
\]

\item If there exists $a\in(1,+\infty)$ such that
\[
\lim_{s\to+\infty}
-\frac{\ln K(s)}{s^{a'}}
=
b\;\in\,(0,+\infty),
\]
where $a'$ is the conjugate exponent of $a$, 
namely $1/a+1/a'=1$, then
\[
\frac{(\ln r)^{1/a}}{r}\W
\longrightarrow
B_\rho\left(
0,
a^{-1/a}(a'b)^{-1/a'}
\right)
\qquad \text{as } r\to+\infty.
\]

\item If
\[
\lim_{s\to+\infty}
-\frac{\ln K(s)}{s}
=
b\;\in\,(0,+\infty),
\]
then
\[
\frac1r\W
\longrightarrow
B_\rho\left(0,\frac1b\right)
\qquad \text{as } r\to+\infty.
\]
\end{enumerate}
\end{theorem}

Theorem \ref{thm:gauge_infty} shows that, for gauge-convolution kernels $J=K(\rho)$, the strong-reaction regime recovers the geometry induced by the gauge $\rho$. Although compact support, superlinear exponential decay, and linear exponential decay give rise to different propagation scales, the limiting rescaled asymptotic invasion shape is, in all three cases, a $\rho$-ball.

\begin{remark}
Typical kernels $K$ satisfying the assumption in statement $(2)$, resp. $(3)$, are those satisfying $K(s)\sim e^{-bs^{a'}}$ (as $s\to +\infty$) for $a'> 1$, resp. $a'=1$. Therefore, in statement $(2)$, $\Lambda(\xi)=+\infty$ for all $\xi\in\Sph$, while in statement $(3)$, $\Lambda(\xi)<+\infty$ for all $\xi\in\Sph$.

Statement $(1)$ is a direct consequence
of Corollary \ref{cor:compact} and the convexity of the $\rho$-ball. Indeed, since $\supp J=\rho^{-1}(\supp K)$ and
\[
\partial B_\rho(0,R_K)=\rho^{-1}(\{R_K\})\subset
\rho^{-1}(\supp K)
\subset\rho^{-1}([0,R_K])=\overline{B_\rho(0,R_K)},
\]
one infers $\conv(\supp J)=\overline{B_\rho(0,R_K)}$, which can be replaced by
$B_\rho(0,R_K)$ because this is irrelevant for Hausdorff
convergence.
\end{remark}

\begin{remark}
In the superlinear case $\ln K(s)\sim -bs^{a'}$ as $s\to+\infty$, for $\lambda\to+\infty$, one is led heuristically to
\[
\frac{G_\xi(\lambda)}{\lambda^a}\sim\frac{1}{\lambda^a}\ln\int_{\rho(x)\gg1}e^{\lambda x\cdot\xi-b\rho(x)^{a'}}dx
\sim
\frac{1}{\lambda^a}\max_{x\in\mathbb R^N}
\left(
\lambda \xi\cdot x-b\rho(x)^{a'}
\right).
\]
The right-hand side is the Legendre--Fenchel transform of the convex function $b\rho^{a'}$ evaluated at~$\lambda\xi$. By the duality between $\rho$ and the polar gauge~$\rho^\circ$ given by \eqref{polar-gauge}, 
the large-$\lambda$ behavior~becomes
\[
\frac{G_\xi(\lambda)}{\lambda^a}
\sim
\frac{1}{\lambda^a}\max_{s\ge0}
\left(
\lambda \rho^\circ(\xi)s-bs^{a'}
\right)=\frac{\rho^\circ(\xi)^a}{a(a'b)^{a-1}}=:L(\xi).
\]
Therefore, in view of Theorem \ref{thm:con_infty}, the limiting rescaled asymptotic invasion shape in 
Theorem~\ref{thm:gauge_infty}$(2)$ is a $\rho$-ball.

The same geometric principle also explains the other two cases. If $K$ is compactly supported with maximal radius $R_K$, then the farthest admissible jumps determine the large-$\lambda$ behavior, and the limit is the gauge ball $B_\rho(0,R_K)$. If $K$ has an exponential tail $\ln K(s)\sim -bs$, then $\Lambda(\xi)=b/\rho^\circ(\xi)$, so that Theorem \ref{thm:gauge_infty}$(3)$ again yields a $\rho$-ball.
\end{remark}

\refstepcounter{subsubsection}
\subsubsection*{\thesubsubsection\quad Weak-reaction regime}

We next consider the opposite regime $r\to0^+$. In this limit, the minimization problem \eqref{c*main} is governed by the behavior of $F_\xi(\lambda)$ near $\lambda=0$, and therefore the leading-order geometry is determined by the first two moments of the kernel rather than by its tail.

Define the drift vector
\begin{equation}\label{def:v}
\mathbf v:=
    \int_{\R^N}xJ(x)dx
\end{equation}
and the second moment
\[
    m(\xi):=
    \int_{\R^N}(x\cdot\xi)^2J(x)dx.
\]
Equivalently, let us define the second-moment matrix
\[
    M:=
    \left(
    \int_{\R^N}x_i x_j J(x)dx
    \right)_{1\le i,j\le N},
\]
then $m(\xi)=\xi^T M\xi$. Observe that, from \eqref{positivesecond}, $M$ is symmetric positive definite. After subtracting the drift and rescaling by $1/\sqrt r$, the nonlocal spreading problem reduces, at leading order, to a local KPP propagation law. The following theorem
makes this diffusion-dominated limit precise.

\begin{theorem}[Convolution kernels, $r\to0^+$]\label{thm:con_0}
Let $J$ satisfy Assumption \ref{ass:conv-kernel}. Then
\[
\frac{1}{\sqrt r}\left(\W-\{\mathbf v\}\right)
\longrightarrow
\mathcal C
\qquad \text{as } r\to0^+,
\]
where 
\[
\mathcal C 
=\bigcap_{\xi\in\Sph}
\left\{x\in\R^N: x\cdot\xi\le \sqrt{2m(\xi)}
\right\}
=\left\{x\in\R^N: x^TM^{-1}x\le2\right\}
\]
is a nondegenerate closed ellipsoid.
\end{theorem}

Theorem \ref{thm:con_0} shows that, after subtracting the first moment~$\mathbf v$, 
one recovers a purely diffusive limiting geometry. Consequently, the weak-reaction regime does not probe the detailed geometry of the far tail of the kernel. It retains only the transport-diffusion core given by the first two moments of $J$. This is why the asymptotic invasion shape in the limit $r\to0^+$ is determined by the quadratic form
$\xi^TM\xi$, rather than by the anisotropic geometry of the jump kernel.

\begin{remark}
 For even kernels, $\mathbf v=0$, so there is no shift.
Instead, if $J$ is not even, then the first moment $\mathbf v$ is in general nonzero and the invasion front acquires a drift. In that case, the invasion property (i.e.~pointwise converge to $1$) fails for small values of $r$, 
because $\W\sim \{\mathbf v\}+\sqrt{r}\,\mathcal{C}\not\ni 0$.
\end{remark}

\begin{remark}
The weak-reaction regime has a different nature from the strong-reaction regime. When $r\to0^+$, the minimization problem \eqref{c*main} is forced to concentrate near $\lambda=0$. Thus the
leading-order behavior is determined only by the low-frequency expansion of the moment generating function.

Indeed, for each $\xi\in\Sph$, one has the Taylor expansion at $\lambda=0$,
\[
F_\xi(\lambda)
\sim
1+(\mathbf v\cdot\xi)\lambda
+\frac12 m(\xi)\lambda^2
\qquad\text{as }\lambda\to0^+.
\]
Substituting this expansion into
\eqref{c*main} yields
\[
\frac{F_\xi(\lambda)-1+r}{\lambda}
\sim
\mathbf v\cdot\xi+\frac12 m(\xi)\lambda+\frac{r}{\lambda}.
\]
The leading-order balance is therefore between the singular reaction rate
$r/\lambda$ and the quadratic dispersal term $m(\xi)\lambda/2$. Minimizing
this approximation gives
\[
\lambda\sim\sqrt{\frac{2r}{m(\xi)}},
\qquad
c^*(\xi)\sim \mathbf v\cdot\xi+\sqrt{2rm(\xi)}
\qquad\text{as }r\to0^+.
\]
This is precisely the asymptotic law appearing in
Theorem \ref{thm:con_0}.

This also explains why the limit is local-like. The quantity
$F_\xi(\lambda)-1$ is the exponential symbol of the nonlocal dispersal operator
$J*-Id$. Its expansion at $\lambda=0$ shows that, at low
frequency, the nonlocal operator is formally Taylor approximated ($\approx$) by a transport-diffusion
operator with the convention
\[
J*u-u
\approx
-\mathbf v\cdot\nabla u
+\frac12\nabla\cdot(M\nabla u).
\]
Thus the corresponding local Fisher--KPP approximation is
\[
u_t
=
-\mathbf v\cdot\nabla u
+\frac12\tr(MD^2u)
+f(u).
\]
For this local advection-diffusion equation, the minimal wave speed is
\[
c^*(\xi)
=
\mathbf v\cdot\xi
+\sqrt{2r\xi^TM\xi}
=
\mathbf v\cdot\xi+\sqrt{2rm(\xi)},
\]
in agreement with the weak-reaction asymptotics of the nonlocal problem.
\end{remark}

Since Assumption \ref{ass:conv-kernel} provides an exponential moment, the kernel has finite moments of all orders. In particular, its second moment is finite:
\[
m_0:=\int_{\mathbb R^N}|x|^2J(x)dx<+\infty.
\]
In the weak-reaction regime, the limiting rescaled asymptotic invasion shape is determined by the second-moment matrix of the kernel and is therefore, in general, an ellipsoid. Under additional symmetry assumptions, this matrix becomes a scalar multiple of the identity, so that the ellipsoid reduces to a Euclidean ball. This yields the following corollary.

\begin{corollary}[Highly symmetric convolution kernels, $r\to0^+$]\label{cor:gauge_0}
Let $J$ satisfy Assumption \ref{ass:conv-kernel}. Assume moreover that

\begin{enumerate}[$(i)$]
\item for every $i\in\{1,\dots,N\}$,
\[
J(x_1,\dots,-x_i,\dots,x_N)
=
J(x_1,\dots,x_N)
\qquad \text{for all }x\in\R^N,
\]
that is, $J$ is invariant under reflection with respect to each coordinate hyperplane;

\item for every permutation $\sigma$ of $\{1,\dots,N\}$,
\[
J(x_{\sigma(1)},\dots,x_{\sigma(N)})=J(x_1,\dots,x_N)
\qquad \text{for all }x\in\R^N,
\]
that is, $J$ is invariant under permutations of the coordinates.
\end{enumerate}
Then
\[
\frac{1}{\sqrt r}\W
\longrightarrow
B\left(0,\sqrt{\frac{2m_0}{N}}\right)
\qquad \text{as }r\to0^+.
\]
\end{corollary}

\begin{remark}
A typical class of kernels satisfying the symmetry assumptions in Corollary \ref{cor:gauge_0} is given by norm-convolution kernels of the form $J=K(\|\cdot\|)$, provided that the norm $\|\cdot\|$ is invariant under reflections with respect to each coordinate hyperplane and under permutations of the coordinates; 
for instance, the $\ell_p$-norm-convolution kernel $J=K(\|\cdot\|_p)$ with $1\leq p\leq+\infty$.
\end{remark}

Corollary \ref{cor:gauge_0} describes the geometric homogenization phenomenon. Even when the jump kernel is anisotropic, the large-scale invasion geometry becomes Euclidean after the $1/\sqrt r$-rescaling, provided the kernel has sufficiently strong discrete symmetries. In this regime, the asymptotic invasion shape no longer reflects the full gauge geometry; instead, it retains only the second-order dispersal statistics determined by the covariance matrix. Under the symmetry assumptions above, this matrix is isotropic, and the limiting shape is therefore a Euclidean ball.

\refstepcounter{subsubsection}
\subsubsection*{\thesubsubsection\quad Finite-reaction regime}\label{ss:finite}

We now turn to the finite-reaction regime $0<r<+\infty$. Unlike the strong and weak regimes, 
where the large-scale geometry is determined by explicit asymptotic laws, the finite-reaction regime is characterized by a nontrivial interaction between reaction and nonlocal diffusion. In this intermediate range, the invasion geometry ceases to be dictated by a single mechanism and begins to reflect a competition between growth and kernel tails.

A fundamental observation is that the asymptotic invasion shape $\W$ depends continuously on $r$. We therefore regard it as a one-parameter family $\{\W_r\}_{r>0}$, and we view the map $r\mapsto \W_r$ as a continuous curve in the space of convex sets equipped with the Hausdorff distance.

\begin{theorem}[Continuity of $\W_r$]\label{thm:W_r}
Let $J$ satisfy Assumption \ref{ass:conv-kernel}. 
Then the asymptotic invasion shape $\W_r$ depends 
locally Lipschitz continuously on $r \in (0, +\infty)$, under the Hausdorff metric.
\end{theorem}

This continuity result is important for two reasons. First, it justifies treating $\W_r$ as an evolving geometric object as $r$ varies. Second, it places the finite-reaction regime in direct connection with the two asymptotic limits established in Theorem \ref{thm:con_infty} and Theorem \ref{thm:con_0} respectively. These limits are driven by uniform asymptotic estimates for the minimal wave speed $c^*(\xi)$ on $\Sph$, see Lemma \ref{lem:ctoinfty}, Lemma \ref{lem:Lambda} and Lemma \ref{lem:cto0} for details.

The finite-reaction regime is more subtle. Although the map $r\mapsto \W_r$ is continuous, the  mechanism defining $c^*(\xi)$ need not remain uniform on $\Sph$. As $r$ increases from $0$ to $+\infty$, the minimizer in \eqref{c*main} may behave differently in different directions. More precisely, the key question is whether the infimum in \eqref{c*main} is attained at an interior point of the admissible interval $(0,\Lambda(\xi))$, or instead is approached only in the limit $\lambda\to\Lambda(\xi)^-$. This distinction leads naturally to two complementary regions on $\Sph$. Thus, even though the asymptotic invasion shape varies continuously with $r$, its geometric evolution is not uniform: different directions may switch from one selection mechanism to the other at different reaction levels. To describe this mechanism, we give the following definition.

\begin{definition}[Reaction-driven/Tail-constrained dichotomy]\label{def:directions}
For $\xi\in\Sph$, we define
\[
\Upsilon(\xi)
:=
\lim_{\lambda\to\Lambda(\xi)^-}\left(\lambda F'_\xi(\lambda)-
F_\xi(\lambda)+1\right).
\]
The sets
\[
    \mathcal R:=\left\{\xi\in\Sph: \Upsilon(\xi)>r\right\},
    \qquad
    \mathcal T:=\left\{\xi\in\Sph: \Upsilon(\xi)\le r\right\}
\]
are called respectively the set of \emph{reaction-driven} directions and of 
\emph{tail-constrained} directions.
\end{definition}

We will see in the proof of Lemma \ref{lem:minimizer} that $\Upsilon(\xi)$ is positive and possibly equal to $+\infty$, with in particular $\Upsilon(\xi)=+\infty$ when $\Lambda(\xi)=+\infty$. 
Moreover, it is lower semicontinuous on $\Sph$ (in the extended real topology), 
as shown by Lemma \ref{lem:Upsilon-lsc} below. Consequently, as $r$ increases from~$0$ to $+\infty$, $\mathcal R$ is a nonincreasing open set with respect to $r$, whereas $\mathcal T$ is a nondecreasing closed~set.

The phase dichotomy between $\mc R$ and $\mc T$ reflects the nature
of the minimizer in \eqref{c*main}. 
Indeed Lemma~\ref{lem:minimizer} below ensures that, for every $\xi\in\Sph$, the infimum in \eqref{c*main} (i.e.~the minimum in~\eqref{minimum}) is attained at a unique point $\lambda^*(\xi)\in(0,\Lambda(\xi)]\cap\R$, and that
\[
\xi\in\mc R \iff \lambda^*(\xi)<\Lambda(\xi),
\qquad
\xi\in\mc T \iff \lambda^*(\xi)=\Lambda(\xi).
\]
This characterization makes the underlying mechanism transparent. In the region $\mc R$, the minimal wave speed is selected by an interior point. In this sense, the propagation is reaction-driven: the speed $c^*(\xi)$ results from a balance between the reaction $r$ and the moment generating function $F_\xi$. In the region $\mc T$, by contrast, the minimizer saturates the boundary value $\Lambda(\xi)$. The propagation is tail-constrained: the speed $c^*(\xi)$ is dictated by the exponential tail of the kernel. This dichotomy is the basis of the geometric phase structure in the finite-reaction regime.

At this stage, the phase dichotomy of the propagation is understood as follows. Let us set
\[
    \Upsilon_*:=\inf_{\xi\in\Sph}\Upsilon(\xi),
    \qquad
    \Upsilon^*:=\sup_{\xi\in\Sph}\Upsilon(\xi).
\]
The comparison between $r$ and the two thresholds
$\Upsilon_*$ and $\Upsilon^*$ gives the classification of directions on the sphere. First, if $0<r<\Upsilon_*$, then $\mathcal R=\Sph$, the propagation is purely reaction-driven. Next, if $\Upsilon_*\le r<\Upsilon^*$, then both regions $ \mathcal R$ and $ \mathcal T$ are nonempty, the sphere splits into reaction-driven and tail-constrained directions. Finally, if $r\ge \Upsilon^*$, then $\mathcal T=\Sph$,
the propagation is purely tail-constrained.

The passage from the reaction-driven to the tail-constrained
regimes may not be a single global switch. Rather, as $r$ increases, directions could cross their own thresholds one by one. The value $r=\Upsilon_*$ marks the onset of tail-constrained propagation: the first tail-constrained directions appear. As $r$ grows further, the region $\mathcal T$
expands while $\mathcal R$ shrinks; when $r\ge \Upsilon^*$, the region $\mathcal R$ disappears altogether. This transition is the finite-reaction mechanism
behind the deformation of the asymptotic invasion shape. Therefore, the shape of $\W_r$ is determined not only by the geometry of the kernel, but also by the way in which the reaction $r$ partitions the unit sphere into these two competing speed-selection mechanisms.

As an example to expose the above dichotomy, we consider the kernel
\[
J(x_1,x_2)=C\frac{e^{-\sqrt{x_1^2+x_2^2}}}{1+|x_2|^3},
\qquad (x_1,x_2)\in\R^2.
\]
Then we obtain $\Lambda(\xi)\equiv1$ and, as far as $F_\xi(\lambda)$ is concerned,
\[
F_{(1,0)}(1)=+\infty,\qquad F_{(0,1)}(1)<+\infty,\qquad F_{(0,1)}'(1)<+\infty.
\]
It follows from Lemma \ref{lem:minimizer}$(A1)$-$(A2)$ that $(1,0)\in\mc R$ for all $r>0$, i.e.~$\Upsilon((1,0))=+\infty$,
while $\Upsilon((0,1))<+\infty$, whence $0<\Upsilon_*<\Upsilon^*=+\infty$. Therefore, whenever $r\geq\Upsilon_*$, some directions belong to $\mc R$, while others belong to $\mc T$.

In the region $\mc R$, the propagation is reaction-driven, so the corresponding invasion boundary is generated by interior minimization. This in turn yields a high regularity of the asymptotic invasion shape.
\begin{theorem}[Smoothness in $\mc R$]\label{thm:strict-convex}
Let $J$ satisfy Assumption \ref{ass:conv-kernel}. For any direction $\xi\in \mathcal R$, there exists a unique $X(\xi)\in\partial\W_r$ such that $X(\xi)\cdot\xi=c^*(\xi)$. Moreover, $\partial\W_r$ is of class $C^\infty$ with finite positive principal curvatures in a neighbourhood of $X(\xi)$. In particular, if $0<r<\Upsilon_*$, then $\W_r$ is strictly convex and $\partial\W_r$ is of class $C^\infty$ with finite positive principal curvatures.
\end{theorem}

\begin{remark}
If $J$ decays faster than exponentially, in the sense that \eqref{lambda0} holds for every $\lambda_0>0$, then $\Lambda(\xi)=+\infty$ for all $\xi\in\Sph$; in particular, $\Upsilon_* = +\infty$. Therefore the assumption $0<r<\Upsilon_*$ in Theorem \ref{thm:strict-convex} is automatically satisfied for every $r>0$.
\end{remark}

This interior minimization balance prevents the appearance of flat pieces or corner-type singularities in the Wulff construction. Thus Theorem \ref{thm:strict-convex} shows that, before any tail-constrained direction appears, the invasion boundary is globally smooth and strictly convex.

\refstepcounter{subsubsection}
\subsubsection*{\thesubsubsection\quad Finite-reaction geometry: non-conformity to the limit objects}

The strong- and weak-reaction regimes described by Theorem~\ref{thm:gauge_infty} and \ref{thm:con_0} respectively,
already indicate two distinct canonical geometries for norm-convolution kernels $J=K(\|\.\|)$. 
In the strong-reaction limit $r\to+\infty$ the  rescaled asymptotic invasion shape converges to the geodesic ball, while in the weak-reaction limit $r\to0^+$ it converges to the ellipsoid determined by the second-moment matrix of $J$. Thus the two extreme regimes lead to two different rigid geometric models: the  geodesic ball dictated by the tail geometry of the kernel, and the ellipsoid dictated by its diffusive quadratic approximation.

Once these two limiting geometries are identified, a natural question is what may happen at finite reaction. 
In particular, as shown in Example \ref{ex:elliptic}, elliptic-norm-convolution kernels provide a rigid \lq\lq positive'' example. Namely, 
for a norm $\|x\|=\sqrt{x^TAx}$ with $A$ symmetric positive definite, 
the asymptotic invasion shape $\W_r$ remains a closed geodesic ball 
(an ellipsoid centered at the origin) for every $r>0$. 
Thus, within this special class, the geometric type is preserved throughout the whole finite-reaction~regime.

One may then ask whether geometric conformity extends to general norm-convolution kernels. The continuity of the map $r\mapsto\W_r$, provided by Theorem \ref{thm:W_r},
yields a first negative answer: except for the elliptic norms, the finite-reaction asymptotic invasion shape $\W_r$ cannot remain locked to the two limiting model geometries throughout the whole range of $r$. 

\begin{theorem}[Non-coincidence with the limit objects]\label{thm:non-gauge-ball}
Let $N\ge2$, and let $J=K(\|\.\|)$ be a norm-convolution kernel satisfying Assumption \ref{ass:conv-kernel}. 
Assume further that $K$ satisfies one of the tail hypotheses in Theorem \ref{thm:gauge_infty}, and that 
$\|\.\|$ is not elliptic, i.e.~not in the form \eqref{elliptic} for some matrix $A$.  Then the following hold:
\begin{enumerate}[$(1)$]
\item $\W_r$ is not a closed geodesic ball with respect to the norm $\|\.\|$ for all sufficiently small $r>0$;
\item $\W_r$ is not a closed ellipsoid for all sufficiently large $r>0$;
\item there exists at least one $r>0$ such that $\W_r$ belongs to neither of these two classes.
\end{enumerate}
\end{theorem}

Theorem \ref{thm:non-gauge-ball} shows that, under the hypotheses of Theorem \ref{thm:gauge_infty}, there are some values of the growth rate $r$ for which the \ais\ exhibits a geometry that matches neither of the two limiting shapes. Moreover, even when Theorem \ref{thm:non-gauge-ball} holds, one could ask a sharper question: is the failure of coincidence with the closed geodesic ball merely an exceptional phenomenon, confined to a restricted range of $r$, or is it instead a generic feature of the entire finite-reaction regime?

We are not able to answer this question in full generality. However, we give a complete answer for a prototypical class of metric-convolution kernels, namely, $\ell_p$-norm-convolution kernels with $p\neq2$, introduced in Remark \ref{rem:gauge-convolution kernel}. In such a case, the geodesic balls are the $\ell_p$-balls, denoted by
\[
B_p(x_0,R):=\{x\in\mathbb R^N: \|x-x_0\|_p<R\},
\]
where $x_0\in\mathbb R^N$ is the center and $R>0$ is the radius. 
We then prove that 
the asymptotic invasion shape $\W_r$ is never a closed $\ell_p$-ball at any finite reaction. Thus these kernels provide a canonical family of \lq\lq negative'' examples: 
although the strong-reaction limit recovers the $\ell_p$-geometry of the kernel, that conformity is immediately lost as soon as $r$ is finite.

\begin{theorem}[Non-coincidence with $\ell_p$-balls]\label{thm:not-p-ball}
Let $N\ge2$, and let $J$ satisfy Assumption \ref{ass:conv-kernel} and be of the form 
$J=K(\|\cdot\|_p)$ with $1\leq p\leq+\infty$. Then, for every finite $r>0$, the asymptotic invasion shape $\W_r$ is not a closed $\ell_p$-ball, unless $p=2$.
\end{theorem}

\begin{remark}
This obstruction is geometric. The $\ell_p$-balls with $p\neq2$ possess rigid singular features that are incompatible with the regularity properties induced by propagation in the finite-reaction regime. More precisely, the selection mechanism governed by the minimization problem \eqref{c*main} yields an asymptotic invasion shape whose boundary geometry is constrained by the reaction-driven/tail-constrained decomposition of the sphere. Such a structure cannot coincide with the singular geometry of an $\ell_p$-ball. In this sense, the nonlocal Fisher--KPP dynamics regularizes the kernel geometry just enough to prevent geometric conformity at finite reaction.
\end{remark}

The example of $\ell_p$-norm-convolution kernels suggests that geometric rigidity is exceptional rather than generic. It points toward the following conjectural picture: for a general norm-convolution kernel $J=K(\|\.\|)$, conformity with the kernel geometry at finite reaction should be an all-or-nothing phenomenon. In other words, one may conjecture that \emph{``either $\W_r$ is a closed geodesic ball for every finite $r>0$, or else $\W_r$ is never a closed geodesic ball for any finite $r>0$''} or even the stronger assertion \emph{``elliptic-norm-convolution kernels are the only ones for which geometric conformity survives at some finite $r>0$''}. From this perspective, the geometry of invasion in nonlocal Fisher--KPP dynamics is generically governed by a genuine selection mechanism involving both the convolution kernel and the reaction. Understanding this mechanism, and characterizing the exceptional kernels for which geometric rigidity persists, appears to be a meaningful direction for future work.

\subsection{Illustrative examples}

In the standard isotropic situation $J(x)=K(|x|)$, where $|\cdot|$ is the Euclidean norm,
the minimal wave speed is independent of the direction, i.e. $c^*(\xi)\equiv c^*$ for all $\xi\in\Sph$,
and the asymptotic invasion shape is a Euclidean ball. 

We present two examples of $\ell_p$-norm-convolution kernels in which 
the minimal wave speed can be computed explicitly. These examples provide a 
clear illustration of the geometric phenomena highlighted by our main results, 
and help clarify their underlying mechanisms.

\begin{example}[Compactly supported kernel, $\ell_\infty$-norm]\label{example1}
Consider
\[
J(x)=\frac14K(\|x\|_\infty),
\qquad
K(s)=\1_{(0,1)}(s).
\]
Since the kernel is compactly supported, we have $\Lambda(\xi)\equiv+\infty$ for every $\xi\in\Sph$.

Writing $\xi=(\cos\theta,\sin\theta)$, a direct computation in \eqref{c*} gives
\[
c_r^*(\theta)
=
\inf_{\lambda>0}
\frac{1}{\lambda}
\left(
\frac{\sinh(\lambda\cos\theta)}{\lambda\cos\theta}\,
\frac{\sinh(\lambda\sin\theta)}{\lambda\sin\theta}
-1+r
\right).
\]
The spreading speed $w_r(\theta)$ is then obtained from the Freidlin--G\"artner formula  
\eqref{FG-shifted} below, with $\mathbf v=0$. It parametrizes the boundary of the \ais\ $\W$. 
The polar plot of $c_r^*(\theta)$ and the set $\partial \W$ are shown in Figure~\ref{fig:example1}. They confirm that, for small $r$, the asymptotic invasion shape is close to a Euclidean ball, whereas for large $r$ it approaches the $\ell_\infty$-ball associated with the kernel geometry.

\begin{figure}[htbp!]
   \centering
  \includegraphics[scale=0.4]{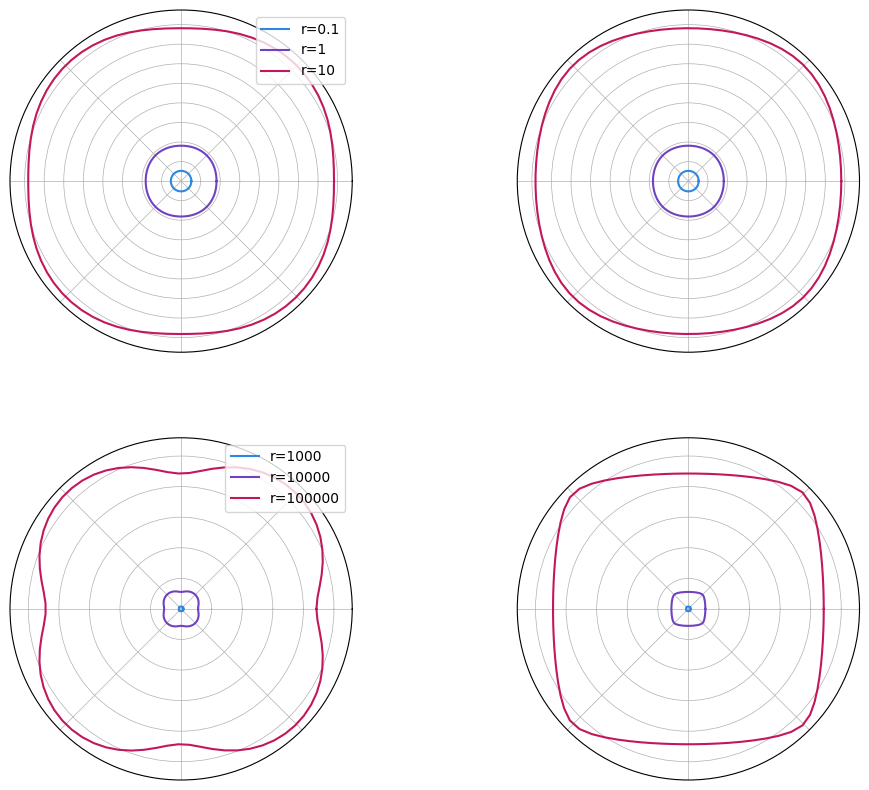}
  \caption{Polar plot of $c_r^*(\theta)$ (left) and the set $\partial\W$ (right) in Example \ref{example1}, for small $r$ (top row) and large $r$ (bottom row).}
  \label{fig:example1}
\end{figure}
\end{example}

\begin{example}[Exponential kernel, $\ell_1$-norm]\label{example2}
Consider
\[
J(x)=\frac14K(\|x\|_1),
\qquad
K(s)=e^{-s}.
\]
Writing $\xi=(\cos\theta,\sin\theta)$, one computes
\[
\Lambda(\theta)
=
\frac{1}{\max\left\{|\cos\theta|,|\sin\theta|\right\}}.
\]
The corresponding minimal speed is
\[
c_r^*(\theta)
=
\inf_{0<\lambda<\Lambda(\theta)}
\frac{1}{\lambda}
\left(
\frac{1}{(1-\lambda^2\cos^2\theta)(1-\lambda^2\sin^2\theta)}
-1+r
\right),
\]
from which one derives $w_r(\theta)$ numerically using \eqref{FG-shifted}.
The plots in Figure \ref{fig:example2} show the same qualitative pattern as in Example \ref{example1}: for small $r$, the asymptotic invasion shape is close to a Euclidean ball, while for large $r$ it approaches the $\ell_1$-ball.

\begin{figure}[htbp!]
   \centering
  \includegraphics[scale=0.4]{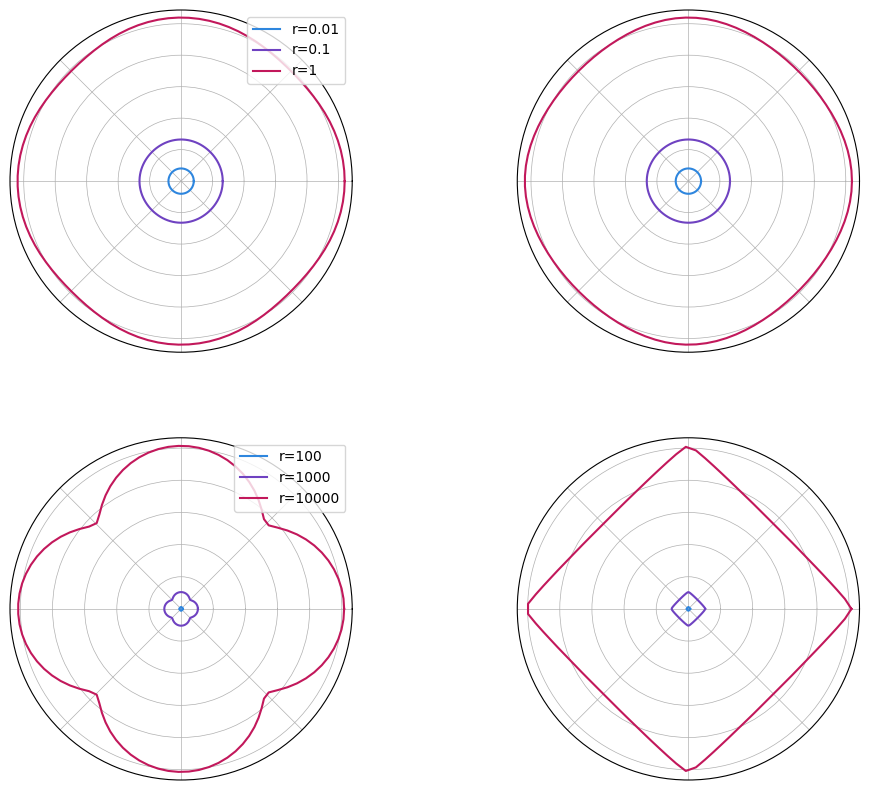}
  \caption{Polar plot of $c_r^*(\theta)$ (left) and the set $\partial\W$ (right) in Example \ref{example2}, for small $r$ (top row) and large $r$ (bottom row).}
  \label{fig:example2}
\end{figure}
\end{example}

\begin{remark}
In dimension $N=2$, one can transform $\ell_1$-norm-kernels into $\ell_\infty$-norm-kernels,
and vice~versa. Indeed, for $x\in\R^2$ one has the algebraic identity
\[
\|x\|_1=\|A x\|_\infty,
\qquad
A=
\begin{pmatrix}
1 & 1\\
-1 & 1
\end{pmatrix}.
\]
Therefore, a function $u$ solves
\[
u_t
=
\int_{\mathbb{R}^2}K(\|y\|_1)u(t,x-y)dy-u
+f(u),
\]
if and only if $\tilde u(t,x):=u(t,A^{-1}x)$ solves
\[
\tilde u_t
=
\int_{\mathbb{R}^2}\frac 12 K(\|y\|_\infty)\tilde u(t,x-y)dy-\tilde u
+f(\tilde u).
\]
The upper level sets of $u$ and $\t u$ are related by
\[
\left\{x\in\mathbb{R}^2: u(t,x)\geq \eta\right\}
=
A^{-1}
\left\{
z\in\mathbb{R}^2: \tilde u\left(t,z\right)\geq \eta
\right\},
\]
thus, rescaling by $1/t$ and passing to the limit as $t\to+\infty$ and employing \eqref{WHaus}, one finds
that the \ais s $\W_{1}$ and $\W_{\infty}$, corresponding to the kernels $K(\|\cdot\|_1)$ and 
$\frac 1 2 K(\|\cdot\|_\infty)$ respectively, are related by $\W_{\infty}=A\,\W_{1}$. 
Observe that the matrix $A$ corresponds to a clockwise rotation by $\pi/4$ and a dilation by $\sqrt 2$.

The isometry between $\ell_1$- and $\ell_\infty$-norms is restricted to dimension two
and does not extend to higher dimensions or to arbitrary conjugate exponents (notice for instance that
the $\ell_1$-ball in $\mathbb{R}^N$ has $2N$ vertices, whereas the $\ell_\infty$-ball has $2^N$ vertices). 
\end{remark}

\section{Convex analysis framework}\label{s:convex}

We recall the convex-analytic framework to describe the geometry of the asymptotic invasion shape. Standard references can be found in \cite{Schneider,Rockafellar}.

\subsection{Convex bodies and support functions}\label{ss:convex}

A \emph{convex body} is a compact convex set with nonempty interior. The convex body $S$ is encoded by its \emph{support function}
\[
h_S(z):=\max_{x\in S}\,x\cdot z,
\qquad z\in\mathbb R^N.
\]
The function $h_S$ is globally Lipschitz, convex, and positively $1$-homogeneous. For each $z\neq0$, the value $h_S(z)$ determines the supporting hyperplane
\[
\mathscr H_z:=\left\{x\in\mathbb R^N: x\cdot z=h_S(z)\right\},
\]
whose outer normal is parallel to $z$. In particular,
\[
S=\bigcap_{z\in\mathbb R^N}
\left\{x\in\mathbb R^N: x\cdot z\le h_S(z)\right\}.
\]

Conversely, every continuous, convex and positively $1$-homogeneous function on $\mathbb R^N$ is the support function of a unique nonempty compact convex set. 
A crucial observation in our analysis is that the support function of the asymptotic invasion shape $\W$
coincides with the minimal wave speed function $c^*$, extended $1$-homogeneously from $\Sph$ to $\mathbb R^N$,
see Lemma \ref{lem:support-function} below.

To study the geometry of the asymptotic invasion shape, we use the Hausdorff metric. For convex bodies, this distance has a representation in terms of support functions.

\begin{proposition}\cite[Lemma 1.8.14]{Schneider}\label{pro:support-Hausdorff}
For any two convex bodies $S_1,S_2$,
\[
d_{\mathcal H}(S_1,S_2)
=
\sup_{\xi\in\Sph}\left|h_{S_1}(\xi)-h_{S_2}(\xi)\right|.
\]
\end{proposition}

This identity will be used repeatedly below. It allows us to reduce Hausdorff convergence of asymptotic invasion shapes to
uniform convergence of the corresponding support functions, and therefore to uniform convergence of the minimal wave speeds on $\Sph$.

In order to describe the convex-geometric structure considered in this paper, it is convenient to recall the notion of Minkowski functional, see \cite[Section 1.7.2]{Schneider}. Let $S$ be a convex body with $0\in\inter(S)$. The \emph{Minkowski functional} (or \emph{gauge}) is defined by
\[
g_S(x):=\inf\{t>0:x\in tS\},
\qquad x\in\mathbb R^N.
\]
Equivalently,
\[
S=\{x\in\mathbb R^N:g_S(x)\le1\}.
\]
The Minkowski functional is obviously a gauge, in the sense of Assumption \ref{ass:conv-gauge-kernel}. Conversely, every gauge is the Minkowski functional of its unit ball. Therefore the Minkowski functional/gauge and convex bodies containing the origin in their interior are in one-to-one correspondence.

\subsection{Hamiltonian structure}

The variational minimization \eqref{c*} admits a natural Hamiltonian structure. Consider the extended real-valued Hamiltonian
\begin{equation}\label{def:H}
H(z):=\int_{\mathbb R^N}J(x)e^{x\cdot z}dx-1+r\;\in\,(r-1,+\infty],
\qquad z\in\mathbb R^N,
\end{equation}
with its effective domain
\[
\dom(H):=\{z\in\R^N: H(z)<+\infty\}=\left\{z\in\R^N: \int_{\mathbb R^N}J(x)e^{x\cdot z}dx<+\infty\right\}.
\]
The traveling fronts for the linearized equation \eqref{linearized} rewrites in terms of $H$ as
$e^{-x\cdot z+H(z)t}$, for every $z\in\dom(H)$.
Thus, in analogy with the Hamilton--Jacobi formulation of KPP spreading, we refer to $H$ as the Hamiltonian associated with the exponential symbol, or dispersion relation, of the linearized nonlocal operator $J*-Id+rId$.

For the direction $\xi\in\Sph$, the extended real-valued moment generating function $F_\xi$ is obtained by restricting $H$ to the ray
\[
Z_\xi:=\{\lambda\xi:\lambda\ge0\},\qquad\xi\in\Sph,
\]
namely $F_\xi(\lambda)=H(\lambda\xi)+1-r$. The abscissa of convergence, defined by \eqref{abssica}, is equivalent to
\begin{equation}\label{link-Lambda-dom-H}
\Lambda(\xi)=\sup\{\lambda>0:\lambda\xi\in\dom(H)\}.
\end{equation}
Hence $\Lambda(\xi)$ describes the maximal distance one can move along the ray $Z_\xi$ while remaining inside the effective domain $\dom(H)$.

The minimal wave speed is given by minimizing the dispersion relation \eqref{dispersion} over the effective domain of $F_\xi(\lambda)$:
\[
c^*(\xi)
=
\inf_{\lambda\in(0,\Lambda(\xi))}
\frac{H(\lambda\xi)}{\lambda}.
\]
Therefore the asymptotic invasion shape $\W$ defined by \eqref{W-FG} is the Wulff reconstruction by the Hamiltonian after restriction to rays $Z_\xi$.

\subsection{Analytical properties of the variational quantities}

It is convenient to regard $F_\xi(\lambda)$ as an extended real-valued function
\[
F_\xi(\lambda):=\int_{\R^N}J(x)e^{\lambda x\cdot\xi}dx\;\in\,(0,+\infty],
\qquad \lambda\in[0,+\infty),
\]
with its abscissa of convergence
\[
\Lambda(\xi):=\sup\left\{\lambda>0: F_\xi(\lambda)<+\infty\right\}\;\in\,(0,+\infty].
\]
Among other things, we show below that the formula \eqref{c*main} for the minimal speed
rewrites as
\begin{equation}\label{minimum}
c^*(\xi):=\min_{\lambda\in(0,\Lambda(\xi)]\cap\R}\, \frac{F_\xi(\lambda)-1+r}{\lambda}\,.
\end{equation}

\refstepcounter{subsubsection}
\subsubsection*{\thesubsubsection\quad Analyticity of the moment generating function}

We begin by recording the basic convex-analytic properties of $H$ and the corresponding regularity properties of its slices $F_\xi$.

\begin{lemma}\label{lem:LambdaC}
Let $J$ satisfy Assumption~\ref{ass:conv-kernel}. Then the following properties hold.

\begin{enumerate}[$(1)$]
\item The Hamiltonian $H$, defined by \eqref{def:H}, is a lower semicontinuous convex function on $\R^N$, and $\dom(H)$ is a convex set containing $B(0,\lambda_0)$.

\item The Hamiltonian $H$ is analytic on $\inter(\dom(H))$. Moreover, for every multi-index $\alpha\in\N_0^N$ with $|\alpha|\ge1$,
\[
\partial^\alpha H(z)
=
\int_{\R^N}x^\alpha J(x)e^{x\cdot z}dx,
\qquad z\in\inter(\dom(H)).
\]

\item For every $\xi\in\Sph$, the function $F_\xi(\lambda)$ is convex and analytic in $[0,\Lambda(\xi))$, with
\begin{equation}\label{der-of-F-xi}
F_\xi(0)=1 \quad\text{ and }\quad
F_\xi^{(k)}(\lambda)=\int_{\R^N}(x\cdot\xi)^kJ(x)e^{\lambda x\cdot\xi}dx,
\qquad \lambda\in[0,\Lambda(\xi)),\quad k\in\mathbb N.
\end{equation}
Moreover, for every $k\in\N\cup\{0\}$, there holds
\[
\lim_{\lambda\to\Lambda(\xi)^-}F_\xi^{(k)}(\lambda)=
\int_{\R^N}(x\cdot\xi)^k J(x)e^{\Lambda(\xi) x\cdot\xi}dx\;\in\,\R\cup\{+\infty\},
\]
with the convention that the right-hand side is $+\infty$ if $\Lambda(\xi)=+\infty$.

\item There exists a constant $C_0>0$ such that
\[
F_\xi''(\lambda)\ge C_0
\qquad \text{for all }\xi\in\Sph\text{ and }\lambda\in[0,\Lambda(\xi)].
\]

\item The function $\Lambda:\Sph\to(0,+\infty]$ is continuous 
(in the extended real topology). 

\item The map $(\xi,\lambda)\mapsto F_\xi(\lambda)$ is analytic  on the admissible set
\[
\Sigma=\left\{(\xi,\lambda)\in\Sph\times[0,+\infty): \lambda<\Lambda(\xi)\right\}.
\]
Moreover, it is lower semicontinuous on $\Sph\times[0,+\infty)$
(in the extended real topology).
\end{enumerate}
\end{lemma}

\begin{proof}
$(1)$ The lower semicontinuity of $H$ follows from Fatou's lemma, while both the convexity of $H$  and $\dom(H)$ follow from the convexity of  $z\mapsto e^{\lambda x\cdot z}$. Moreover, Assumption \eqref{lambda0} implies that $B(0,\lambda_0)\subset\dom(H)$.

\medskip\noindent
$(2)$ Let $z_0\in\inter(\dom(H))$. Choose a cube $U_{z_0}\subset\subset\inter(\dom(H))$ centered at $z_0$. One may dominate $e^{x\cdot z}$ for $z\in U_{z_0}$ by a finite sum of exponentials $e^{x\cdot \nu}$, where $\nu$ ranges over the vertices of $U_{z_0}$. Since every such vertex belongs to $\dom(H)$, this gives an integrable dominating function. 

The same remains true after multiplication by any polynomial in $x$, because polynomial factors is absorbed by slightly enlarging the cube inside $\inter(\dom(H))$. Hence all derivatives are passed under the integral sign, and for every multi-index $\alpha\in\N_0^N$ with $|\alpha|\ge1$,
\[
\partial^\alpha H(z)
=
\int_{\R^N}x^\alpha J(x)e^{x\cdot z}dx,
\qquad z\in U_{z_0}.
\]
The same domination also justifies term-by-term integration of the exponential power series, yielding a convergent local power series expansion of $H$ around each point of $\inter(\dom(H))$. Therefore $H$ is analytic on $\inter(\dom(H))$.

\medskip\noindent
$(3)$ Since $F_\xi(\lambda)=H(\lambda\xi)+1-r$, it follows from $(2)$ that $F_\xi$ is convex and analytic in $[0,\Lambda(\xi))$, and that \eqref{der-of-F-xi} holds. Splitting \eqref{der-of-F-xi} as follows:
\[F_\xi^{(k)}(\lambda)=
\int_{\{x\.\xi\leq0\}}(x\cdot\xi)^k J(x)e^{\lambda x\cdot\xi}dx+
\int_{\{x\.\xi>0\}}(x\cdot\xi)^k J(x)e^{\lambda x\cdot\xi}dx,\]
one can pass to the limit as $\lambda\to\Lambda(\xi)^-$ using
the dominated convergence theorem on the first integral and the 
monotone convergence theorem on the second one. Observe that the latter limit
is equal to $+\infty$ if $\Lambda(\xi)=+\infty$, due to assumption \eqref{nearzero}.
Statement $(3)$ is then proved.

\medskip\noindent 
$(4)$ Let $\tau$ be given by hypothesis \eqref{nearzero}.
For $\xi\in\Sph$ and $\lambda\in[0,\Lambda(\xi)]$, there holds
\[
F_\xi''(\lambda)\ge\int_{x\cdot\xi>\tau/2} (x\cdot\xi)^2 J(x)e^{\lambda x\cdot\xi}dx
\ge \frac{\tau^3}4\int_{x\cdot\xi>\tau/2}\1_{B(0,\tau)}dx=:C_{0}>0.
\]

\medskip\noindent
$(5)$ Since $\dom(H)$ is convex and $0\in\inter(\dom(H))$, the set $Y:=\overline{\dom(H)}$ is a closed convex set with $0\in\inter(Y)$. 
Recall from \eqref{link-Lambda-dom-H} that
\[
\Lambda(\xi)=
\sup\left\{\lambda>0: \lambda\xi\in Y\right\}.
\]
Let $g_{Y}$ be the Minkowski functional of $Y$, defined by 
\[
g_{Y}(z):=\inf\left\{t>0: z\in tY\right\},
\qquad z\in\mathbb R^N.
\]
The functional $g_{Y}$ is finite, convex, and globally Lipschitz on $\mathbb R^N$. Moreover,
\[
\Lambda(\xi)=\frac{1}{g_Y(\xi)},\qquad \xi\in\Sph,
\]
where, by convention, $\Lambda(\xi)=+\infty$ whenever $g_Y(\xi)=0$. Therefore $\Lambda(\xi)$ is continuous in the extended real topology on $\Sph$.

\medskip\noindent
$(6)$  For any $(\xi,\lambda)\in\Sigma$, from \eqref{link-Lambda-dom-H} we may 
choose $\mu\in(\lambda,\Lambda(\xi))$ such that $\mu\xi\in\dom(H)$. Since $B(0,\lambda_0)\subset\dom(H)$ and $\dom(H)$ is convex, one has $\conv(B(0,\lambda_0),\,\mu\xi)\subset\dom(H)$. Hence $
\lambda\xi\in\inter(\dom(H))$. Since $H$ is analytic on $\inter(\dom(H))$ by $(2)$ and $F_\xi(\lambda)=H(\lambda\xi)+1-r$, it follows that the map $(\xi,\lambda)\mapsto F_\xi(\lambda)$ is analytic on $\Sigma$.

Finally, by the equality $F_\xi(\lambda)=H(\lambda\xi)+1-r$, the lower semicontinuity on $\Sph\times[0,+\infty)$ follows directly from the lower semicontinuity of $H$.\qedhere
\end{proof}

\begin{remark}
Lemma \ref{lem:LambdaC}$(6)$ shows that the map $(\xi,\lambda)\mapsto F_\xi(\lambda)$ is continuous on $\Sigma$. Thus any possible loss of joint continuity can occur only at the points $(\xi,\Lambda(\xi))\in\partial\Sigma$ with $F_\xi(\Lambda(\xi))<+\infty$. Notice that the set $\left\{\xi\in\Sph: F_\xi(\Lambda(\xi))<+\infty\right\}$ may have a variety of topological forms, such as open, closed, or neither, hence the map $\xi\mapsto F_\xi(\Lambda(\xi))$ could only be lower semicontinuous on $\Sph$. This explains why lower semicontinuity of the map $(\xi,\lambda)\mapsto F_\xi(\lambda)$ is the general statement, whereas full continuity of $(\xi,\lambda)\mapsto F_\xi(\lambda)$ requires a blow-up condition on $\partial\Sigma$.
\end{remark}

\refstepcounter{subsubsection}
\subsubsection*{\thesubsubsection\quad Minimizers of the minimal wave speed}

The next lemma establishes, starting from \eqref{c*main}, the minimization formula \eqref{minimum} and 
gives a complete classification of the minimization, in terms of the notions of
reaction-driven/tail-constrained directions $\mathcal R$ / $\mathcal T$
given in Definition \ref{def:directions}.

\begin{lemma}\label{lem:minimizer}
Let $J$ satisfy Assumption \ref{ass:conv-kernel}. For each $\xi\in\Sph$, the formula 
\eqref{minimum} holds, with a unique minimizer $\lambda^*(\xi)\in(0,\Lambda(\xi)]\cap\R$. Moreover, the following three conditions are equivalent:
\begin{enumerate}
\item[$(A1)$]
$\xi\in\mc{R}$
\item[$(A2)$]
$\lambda^*(\xi)=\bar\lambda<\Lambda(\xi)$
\item[$(A3)$]
the equation
\begin{align}\label{criticalpoint}
\lambda F'_\xi(\lambda)-F_\xi(\lambda)+1-r=0
\end{align}
admits a solution $\bar\lambda\in(0,\Lambda(\xi))$;
\end{enumerate}
and the following two conditions are equivalent:
\begin{enumerate}
\item[$(B1)$]
$\xi\in\mc{T}$
\item[$(B2)$] $\lambda^*(\xi)=\Lambda(\xi)$.
\end{enumerate}
\end{lemma}

\begin{proof}
We use the extension of the function $F_\xi$ to $[0,+\infty)$, and we define, for $\lambda>0$,
\[
c_\xi(\lambda):=\frac{F_\xi(\lambda)-1+r}{\lambda}.
\]
Since $F_\xi(0)=1$ and $r>0$, one has
$c_\xi(\lambda)\to+\infty$ as $\lambda\to0^+$.
Differentiating on $(0,\Lambda(\xi))$~yields
\[
c'_\xi(\lambda)=\frac{\L_\xi(\lambda)-r}{\lambda^2},\qquad
\text{where}\quad
\L_\xi(\lambda):=\lambda F'_\xi(\lambda)-F_\xi(\lambda)+1.\]
Hence $c'_\xi(\lambda)=0$ if and only if \eqref{criticalpoint} holds.
Moreover, by Lemma \ref{lem:LambdaC}$(4)$
one has
\Fi{L'>}
\L_\xi'(\lambda)=\lambda F''_\xi(\lambda)\ge C_0\lambda
\qquad \text{for all } \lambda\in(0,\Lambda(\xi)),
\Ff
thus $\L_\xi$ is strictly increasing and strictly positive on $(0,\Lambda(\xi))$. 
Observe that $F_\xi$  and $F'_\xi$ are continuous on $[0,\Lambda(\xi)]\cap\R$ in the extended real topology 
due to Lemma \ref{lem:LambdaC}$(3)$, hence $c_\xi$ and~$\L_\xi$ are continuous on $(0,\Lambda(\xi)]\cap\R$. 

Next, recall from Definition \ref{def:directions} that 
\[\xi\in\mathcal R\iff \Upsilon(\xi)>r,\qquad
  \xi\in\mathcal T\iff \Upsilon(\xi)\le r,\]
with
\[\Upsilon(\xi):=\lim_{\lambda\to\Lambda(\xi)^-}\L_\xi(\lambda)\;\in\,(0,+\infty].\]
Observe that the sign of $c_\xi'(\lambda)$ as $\lambda\to\Lambda(\xi)^-$ is dictated by
$\Upsilon(\xi)-r$. 
We then deduce the following dichotomy:
\Fi{r<>}
\begin{cases}
\text{$\xi\in\mathcal R\implies c_\xi$ has a unique minimizer
$\lambda^*(\xi)$ in $(0,\Lambda(\xi))$, i.e.~a solution to \eqref{criticalpoint};}\\ 
\text{$\xi\in\mathcal T\implies c_\xi$ is strictly decreasing on 
$(0,\Lambda(\xi)]\cap\R$.}
\end{cases}
\Ff
We now distinguish the cases according to the behavior of $F_\xi$ at the right endpoint $\Lambda(\xi)$.

\medskip
\noindent\emph{Case 1: $\Lambda(\xi)=+\infty$.}
By \eqref{L'>} we have $\L_\xi(\lambda)\to+\infty$ as $\lambda\to+\infty$, whence $\Upsilon(\xi)=+\infty$.
Therefore, the first alternative in \eqref{r<>} holds for any $r>0$. 

\medskip
\noindent\emph{Case 2: $0<\Lambda(\xi)<+\infty$ and $F_\xi(\Lambda(\xi))=+\infty$.}
We have that $c_\xi(\lambda)\to c_\xi(\Lambda(\xi))=+\infty$
as $\lambda\to\Lambda(\xi)^-$, which rules out the second alternative in \eqref{r<>}, independently
of $r>0$. 

\medskip
\noindent\emph{Case 3: $0<\Lambda(\xi)<+\infty$ and $F_\xi(\Lambda(\xi))<+\infty$.} 
\begin{enumerate}[$(a)$]
\item If $F'_\xi(\Lambda(\xi))=+\infty$, then $\Upsilon(\xi)=+\infty$, whence 
the first alternative in \eqref{r<>} holds for any $r>0$. 

\item If $F'_\xi(\Lambda(\xi))<+\infty$, then $\Upsilon(\xi)<+\infty$.
Hence, both alternatives in \eqref{r<>} can occur, depending on $r$:
if $0<r<\Upsilon(\xi)$, i.e. $\xi\in\mc{R}$,
then the minimizer $\lambda^*(\xi)$ is in $(0,\Lambda(\xi))$;
while, if $r\ge\Upsilon(\xi)$, i.e. $\xi\in\mc{T}$, 
then the minimizer is $\Lambda(\xi)$
and \eqref{criticalpoint} has no solution in $(0,\Lambda(\xi))$.
\end{enumerate}
The lemma is proved.\qedhere
\end{proof}

\refstepcounter{subsubsection}
\subsubsection*{\thesubsubsection\quad Continuity of the minimal wave speed}

We establish the continuity properties of the minimal wave speed $c^*(\xi)$ and the
minimizer $\lambda^*(\xi)$. 

\begin{lemma}\label{lem:continuous}
Let $J$ satisfy Assumption \ref{ass:conv-kernel}. Then $c^*(\xi)$ and $\lambda^*(\xi)$ are continuous on $\Sph$ and are analytic on $\mathcal R$.
\end{lemma}

\begin{proof}
Let $\xi_0\in\mathcal R$. Then, by Lemma \ref{lem:minimizer}, 
$\lambda^*(\xi_0)<\Lambda(\xi_0)$, and $\mathcal{I}(\xi_0,\lambda^*(\xi_0))=0$ where
\[
\mathcal{I}(\xi,\lambda):=\lambda F_\xi'(\lambda)-F_\xi(\lambda)+1-r.
\]
We know from Lemma \ref{lem:LambdaC}$(6)$ that $\mathcal{I}\in C^\infty(\Sigma)$, and 
we infer from Lemma \ref{lem:LambdaC}$(4)$ that
\[
\partial_\lambda \mathcal{I}(\xi_0,\lambda^*(\xi_0))
=
\lambda^*(\xi_0)F_{\xi_0}''(\lambda^*(\xi_0))>0.
\]
Hence, by the implicit function theorem, there exist a neighborhood $U_{\xi_0}\subset\Sph$ of $\xi_0$ and a unique $C^\infty$ map $\xi\mapsto\lambda(\xi)$ such that $\mathcal{I}(\xi,\lambda(\xi))=0$ for all $\xi\in U_{\xi_0}$. 
By Lemma \ref{lem:minimizer} one has $\lambda^*(\xi)=\lambda(\xi)\in C^\infty(U_{\xi_0})$. 
Since the map 
\[
(\xi,\lambda)\longmapsto c_\xi(\lambda):=\frac{F_\xi(\lambda)-1+r}{\lambda}
\]
is smooth on $\Sigma$, it follows that  $c^*(\xi)\!=\!c_\xi(\lambda^*(\xi))\in C^\infty(U_{\xi_0})$. 
We have proved that ${c^*,\lambda^*\!\in\! C^\infty(\mathcal R)}$.

Next, let $\xi_0\in\mathcal T$. By Lemma \ref{lem:minimizer}, $\lambda^*(\xi_0)=\Lambda(\xi_0)<+\infty$.  

We first prove the continuity of $c^*$ at $\xi_0$. Take a sequence $(\xi_n)_{n\in\N}$ in $\Sph$ converging to $\xi_0$. Lemma~\ref{lem:LambdaC}$(5)$ yields 
$\lambda^*(\xi_n)\le \Lambda(\xi_n)\to\Lambda(\xi_0)$. Passing to a subsequence if necessary, we can assume $\lambda^*(\xi_n)\to\lambda_\infty\le \Lambda(\xi_0)$. By Lemma~\ref{lem:LambdaC}$(6)$, 
the function $(\xi,\lambda)\mapsto c_\xi(\lambda)$ is lower semicontinuous
on $\Sph\times(0,+\infty)$ and it tends to $+\infty$ as $\lambda\to0$,
uniformly in $\xi\in\Sph$,~thus
\[
\liminf_{n\to\infty}c^*(\xi_n)
=\liminf_{n\to\infty}c_{\xi_n}(\lambda^*(\xi_n))
\geq
c_{\xi_0}(\lambda_\infty)
\geq
c^*(\xi_0).
\]
Fix now $\lambda\in(0,\Lambda(\xi_0))$. By Lemma \ref{lem:LambdaC}$(5)$, for $n$ sufficiently large one has $\lambda<\Lambda(\xi_n)$. Due to Lemma \ref{lem:LambdaC}$(6)$, we deduce that
\[
\limsup_{n\to\infty}c^*(\xi_n)
\le
\lim_{n\to\infty}c_{\xi_n}(\lambda)
=
c_{\xi_0}(\lambda)\qquad\text{for any }\lambda\in(0,\Lambda(\xi_0)).
\]
Therefore,
\[
\limsup_{n\to\infty}c^*(\xi_n)\le \lim_{\lambda\to\Lambda(\xi_0)^-}c_{\xi_0}(\lambda)=c^*(\xi_0).
\]
This proves the continuity of $c^*$ on $\mathcal T$ and thus on $\Sph$.

We next prove the continuity of $\lambda^*$ at $\xi_0$. Take a sequence $(\xi_n)_{n\in\N}$ in $\Sph$ converging to $\xi_0$. As above, passing to a subsequence if necessary, we can assume $\lambda^*(\xi_n)\to\lambda_\infty\le \Lambda(\xi_0)$. By the continuity of $c^*$ and the lower semicontinuity of $c_\xi$, we obtain
\[
c_{\xi_0}(\lambda_\infty)
\le
\liminf_{n\to\infty}c_{\xi_n}(\lambda^*(\xi_n))
=
\lim_{n\to\infty}c^*(\xi_n)
=
c^*(\xi_0).
\]
Since $\lambda^*(\xi_0)$ is the unique minimizer of $c_{\xi_0}$, one 
eventually gets $\lambda_\infty=\lambda^*(\xi_0)$. Because
$\lambda_\infty$ was the limit of an arbitrary converging subsequence
of the bounded sequence $(\lambda^*(\xi_n))_{n\in\N}$,
this proves the continuity of $\lambda^*$ on $\mathcal T$ and thus on $\Sph$.\qedhere
\end{proof}

\refstepcounter{subsubsection}
\subsubsection*{\thesubsubsection\quad Semicontinuity of the threshold function}

Although the threshold function $\Upsilon$ may take the value $+\infty$, it is lower semicontinuous in the extended real topology. One can deduce from this property that the reaction-driven region $\mathcal R$ is open, the tail-constrained region $\mathcal T$ is closed, and that the global threshold $\Upsilon_*$ is strictly positive.

\begin{lemma}\label{lem:Upsilon-lsc}
Let $J$ satisfy Assumption \ref{ass:conv-kernel}. Then the function $\Upsilon:\Sph\to(0,+\infty]$ is lower semicontinuous (in the extended real topology).
\end{lemma}

\begin{proof}
Take $\xi_0\in\Sph$ and $0\leq\lambda<\Lambda(\xi_0)$. By Lemma \ref{lem:LambdaC}$(5)$,
there exists a neighborhood $U_{\xi_0}$ of $\xi_0$ in $\Sph$ such that $\lambda<\Lambda(\xi)$
for all $\xi\in U_{\xi_0}$. Recall that
\[
\Upsilon(\xi)=
\lim_{\lambda\to\Lambda(\xi)^-}\L_\xi(\lambda),
\]
where $\L_\xi(\lambda)=\lambda F_\xi'(\lambda)-F_\xi(\lambda)+1$. Hence by \eqref{L'>}, one has $
\Upsilon(\xi)\ge\L_\xi(\lambda)$ for all $\xi\in U_{\xi_0}$. It follows from Lemma \ref{lem:LambdaC}$(6)$ that
\[
\liminf_{\xi\to\xi_0}\Upsilon(\xi)\ge
\lim_{\xi\to\xi_0}\L_\xi(\lambda)=
\L_{\xi_0}(\lambda).
\]
Passing to the limit as $\lambda\to\Lambda(\xi_0)^-$ one eventually gets 
$\Upsilon(\xi_0)$ on the right-hand side.\qedhere
\end{proof}

\refstepcounter{subsubsection}
\subsubsection*{\thesubsubsection\quad Abscissa of convergence for gauge-convolution kernels}

We determine the abscissa of convergence $\Lambda(\xi)$ for gauge-convolution kernels $J=K(\rho)$. We use the gauge-polar decomposition: for every $g\in L^1(\R^N)$,
\Fi{decomp}
\int_{\R^N} g(x)dx
=
\int_0^{+\infty}s^{N-1}
\left(
\int_{\Sph_\rho} g(s\omega)d\sigma_\rho(\omega)
\right)ds,
\Ff
where $\sigma_\rho$ is the cone measure defined by 
\[
\sigma_\rho(A)=N|\{t\omega:\omega\in A,0<t<1\}|,\qquad A\subset\Sph_\rho\text{ is a Borel set}.
\]
The next lemma shows that, for gauge-convolution kernels, the threshold $\Lambda(\xi)$ is completely determined by a one-dimensional Laplace transform and by the polar gauge~$\rho^\circ$ given by \eqref{polar-gauge}.

\begin{lemma}\label{lem:endpoint-zero-one}
Let $J=K(\rho)$ satisfy Assumption \ref{ass:conv-gauge-kernel}. Define
\[
\varphi(t):=\int_0^{+\infty}K(s)s^{N-1}e^{ts}ds,
\qquad 0<t<R_\varphi,
\]
where
\[
R_\varphi:=\sup\{t>0:\varphi(t)<+\infty\}\;\in\,(0,+\infty].
\]
Then, for every $\xi\in\Sph$,
\[
\Lambda(\xi)=
\begin{cases}
+\infty, &\text{if }\;R_\varphi=+\infty,\\[4pt]
\dfrac{R_\varphi}{\rho^\circ(\xi)}, & \text{if }\;0<R_\varphi<+\infty.
\end{cases}
\]
\end{lemma}

\begin{proof}
Using the gauge-polar decomposition, we obtain
\[
F_\xi(\lambda)
=
\int_0^{+\infty}
K(s)s^{N-1}
\left(
\int_{\Sph_\rho} e^{\lambda s\omega\cdot\xi}d\sigma_\rho(\omega)
\right)ds.
\]
By the definition of the polar gauge, $\omega\cdot\xi\le \rho^\circ(\xi)$ for all $\omega\in\Sph_\rho$, hence
\[
F_\xi(\lambda)
\le
\sigma_\rho(\Sph_\rho)
\int_0^{+\infty}K(s)s^{N-1}e^{\lambda \rho^\circ(\xi)s}ds
=
\sigma_\rho(\Sph_\rho)\varphi(\lambda\rho^\circ(\xi)).
\]
It follows that, whenever $\lambda\rho^\circ(\xi)<R_\varphi$, one has $F_\xi(\lambda)<+\infty$. Therefore
\[
\Lambda(\xi)
\begin{cases}
=+\infty, &\text{if }\;R_\varphi=+\infty,\\[4pt]
\ge \dfrac{R_\varphi}{\rho^\circ(\xi)}, & \text{if }\;0<R_\varphi<+\infty.
\end{cases}
\]

It remains to prove the reverse inequality when $0<R_\varphi<+\infty$. Let $\lambda\rho^\circ(\xi)>R_\varphi$. Choose $\varepsilon>0$ such that $
\lambda\left(\rho^\circ(\xi)-\varepsilon\right)>R_\varphi$. Since the map $\omega\mapsto \omega\cdot\xi$ is continuous on $\Sph_\rho$, the set
\[
\Gamma_{\xi,\varepsilon}
:=
\left\{
\omega\in\Sph_\rho:\ \omega\cdot\xi> \rho^\circ(\xi)-\varepsilon
\right\}
\]
is a nonempty relatively open subset of $\Sph_\rho$ with $\sigma_\rho(\Gamma_{\xi,\varepsilon})>0$. Using again the gauge-polar decomposition, we obtain
\[
\begin{aligned}
F_\xi(\lambda)
&\ge
\int_0^{+\infty}
K(s)s^{N-1}
\left(
\int_{\Gamma_{\xi,\varepsilon}}e^{\lambda s\omega\cdot\xi}d\sigma_\rho
\right)ds\\
&\ge
\sigma_\rho(\Gamma_{\xi,\varepsilon})
\int_0^{+\infty}
K(s)s^{N-1}e^{\lambda(\rho^\circ(\xi)-\varepsilon)s}ds\\
&=
\sigma_\rho(\Gamma_{\xi,\varepsilon})
\varphi\left(\lambda(\rho^\circ(\xi)-\varepsilon)\right)
=+\infty.
\end{aligned}
\]
Thus $F_\xi(\lambda)=+\infty$ whenever $\lambda\rho^\circ(\xi)>R_\varphi$, and so $\Lambda(\xi)\le R_\varphi/\rho^\circ(\xi)$. Combining this with the opposite inequality proved above yields
\[
\Lambda(\xi)=\frac{R_\varphi}{\rho^\circ(\xi)},
\qquad \text{if }\;0<R_\varphi<+\infty. \qedhere
\]
\end{proof}

\subsection{Geometric aspects of the asymptotic invasion shape}\label{ss:support-function}

Although the Definition \ref{def:W} of the asymptotic invasion shape $\W$ is related to the large-time propagation of solutions, the formula \eqref{W-FG} reveals its geometric nature. The study of $\W$ can then be casted
in the convex analysis framework of 
Section~\ref{ss:convex}.
The key observation in this subsection is that~$\W$ is a convex body whose support function is given by the minimal wave speed~$c^*(\xi)$. This allows one to pass from the minimization problem \eqref{c*} to a global representation of $\W$ as a Wulff shape.

\refstepcounter{subsubsection}
\subsubsection*{\thesubsubsection\quad Support function representation}

In order to prove that $c^*$ coincides on $\Sph$ with the support function 
$h_{\W}$ of the convex body~$\W$,
we use the representation in term of the Hamiltonian $H$, 
 defined in \eqref{def:H}. Namely, according to the formula \eqref{minimum}, we write
\begin{equation}\label{cstar-H}
c^*(\xi)=\min_{\lambda>0}\,
\frac{H(\lambda\xi)}{\lambda}.
\end{equation}

\begin{lemma}\label{lem:support-function}
Let $J$ satisfy Assumption \ref{ass:conv-kernel}. Then the asymptotic invasion shape $\W$ is a convex body, and its support function satisfies $h_{\W}(\xi)=c^*(\xi)$ for all $\xi\in\Sph$.
\end{lemma}

\begin{proof}
From the Wulff representation \eqref{W-FG}, $\W$ is closed and convex. Moreover, for every $x\in\W$,
\[
|x|
\le\sum_{i=1}^{N}|x_i|\le
\sum_{i=1}^{N}\max\left\{\left|c^*(-e_i)\right|,\left|c^*(e_i)\right|\right\}=:C_N<+\infty.
\]
Thus $\W$ is bounded.

Let us prove that $\W$ has nonempty interior. 
Since by Lemma \ref{lem:LambdaC}$(1)(2)$, $H$ is strictly convex on its effective domain $\dom(H)$ and differentiable at the origin, one~has
\[
H(\lambda\xi)>H(0)+\nabla H(0)\cdot(\lambda\xi)
=r+\lambda\mathbf v\cdot\xi
\qquad\text{for all }\lambda>0\text{ and }\xi\in\Sph,
\]
where $\mathbf v$ is the drift vector defined in \eqref{def:v}.
Let $\lambda^*(\xi)$ be the minimizer given by Lemma \ref{lem:minimizer}. Since $\lambda^*(\xi)\in(0,+\infty)$, evaluating the above inequality at $\lambda=\lambda^*(\xi)$ gives
\[
c^*(\xi)
=\frac{H(\lambda^*(\xi)\xi)}{\lambda^*(\xi)}
>
\frac{r+\lambda^*(\xi)\mathbf v\cdot\xi}{\lambda^*(\xi)}
>
\mathbf v\cdot\xi.
\]
Thus $c^*(\xi)>\mathbf v\cdot\xi$ for all $\xi\in\Sph$, whence by the continuity of $c^*(\xi)$, cf.~Lemma \ref{lem:continuous}, there holds
\begin{equation}\label{c*positive}
\delta:=\min_{\xi\in\Sph}\left(c^*(\xi)-\mathbf v\cdot\xi\right)>0,
\end{equation}
which implies by \eqref{W-FG} 
that $B(\mathbf v,\delta)\!\subset\!\W$, and so $\mathbf v\!\in\!\inter(\W)$. We conclude that $\W$ is a convex~body.

Now let $\widetilde{c^*}:\mathbb R^N\to\mathbb R$ be the positively $1$-homogeneous extension of $c^*$, defined by
\[
\widetilde{c^*}(z):=
\begin{cases}
|z|c^*\left(\dfrac{z}{|z|}\right), & z\neq0,\\[4pt]
0, & z=0.
\end{cases}
\]
On the one hand, the expression \eqref{W-FG} rewrites in terms of $\widetilde{c^*}$ as
\[
\W=
\bigcap_{z\in\mathbb R^N}
\left\{x\in\mathbb R^N: x\cdot z\le \widetilde{c^*}(z)\right\}.
\]
On the other hand, by \eqref{cstar-H} we have
\[
\widetilde{c^*}(z)=\inf_{\lambda>0}\frac{H(\lambda z)}{\lambda},
\qquad z\in\mathbb R^N.
\]
Since $H$ is convex, its {\em perspective}
\[
(\mu,z)\longmapsto \mu H\left(\frac{z}{\mu}\right),
\qquad \mu>0
\]
is jointly convex on $(0,+\infty)\times\mathbb R^N$, see \cite[Section 3.2.6]{BV}. Therefore the minimal projection
\[
z\longmapsto \inf_{\mu>0}\mu H\left(\frac{z}{\mu}\right)
\]
is convex on $\R^N$, see \cite[Section 3.2.5]{BV}, so that $\widetilde{c^*}$ is convex on $\R^N$. 

By continuity of $c^*$ established in Lemma \ref{lem:continuous}, the function $\widetilde{c^*}$ is indeed a continuous and positively $1$-homogeneous convex function. Thus, by the characterization theorem for support functions of convex bodies, cf.\cite[Theorem 1.7.1]{Schneider}, $\widetilde{c^*}$ is the support function
of a unique convex body $\{x\in\R^N: x\cdot z\le \widetilde{c^*}(z)\text{ for all }z\in\R^N\}$. This set is exactly $\W$, hence $\widetilde{c^*}\equiv h_{\W}$ is the support function of $\W$.
In particular, $h_{\W}(\xi)=c^*(\xi)$ for all $\xi\in\Sph$.\qedhere
\end{proof}

\refstepcounter{subsubsection}
\subsubsection*{\thesubsubsection\quad Freidlin--G\"artner formula in a moving frame}

Let us consider the translated asymptotic invasion shape
\Fi{Wv}
\W_{\mathbf v}:=\W-\{\mathbf v\}=\bigcap_{\xi\in\Sph}\left\{x\in\mathbb{R}^N: x\cdot\xi\le c_{\mathbf v}^*(\xi)\right\},
\Ff
where
\[
c^*_{\mathbf v}(\xi):=c^*(\xi)-\mathbf v\cdot\xi,\qquad\xi\in\Sph.
\]
By \eqref{c*positive}, we have $c^*_{\mathbf v}(\xi)\geq\delta>0$ for all $\xi\in\Sph$,
hence $\W_{\mathbf v}$ is a convex body containing the origin in its interior, and thus
can be represented in radial form as
\begin{align}\label{F-G}
\W_{\mathbf v}=\left\{\rho e\ :\ 0\le \rho\le w_{\mathbf v}(e),\ e\in\Sph\right\}.
\end{align}
Since $\W=\W_{\mathbf v}+\{\mathbf v\}$, one deduces from Definition \ref{def:W} that
for all $e\in\Sph$,
\[
\lim_{t\to+\infty}u\left(t,t(\mathbf v+ce)\right)=
\begin{cases}
1, &\text{if }\;0\le c<w_{\mathbf v}(e),\\[4pt]
0, &\text{if }\;c>w_{\mathbf v}(e),
\end{cases}
\]
for every solution issued from a nontrivial compactly supported initial datum $0\leq u_0\leq 1$.
This means that $w_{\mathbf v}(e)$ is the {\em spreading speed} one observes 
in a frame moving with constant speed $\mathbf v$.
The latter can be computed, according to \eqref{Wv}-\eqref{F-G}:
\begin{equation}\label{FG-shifted}
w_{\mathbf v}(e)
=
\min_{\substack{\xi\in\Sph\\ \xi\cdot e>0}}
\frac{c^*_{\mathbf v}(\xi)}{\xi\cdot e}
=
\min_{\substack{\xi\in\Sph \\ \xi\cdot e>0}}
\frac{c^*(\xi)-\mathbf v\cdot\xi}{\xi\cdot e}\,.    
\end{equation}
This is the extension to non-symmetric equations of the classical Freidlin--G\"artner formula, originally derived by probabilistic methods for local KPP equations in periodic media \cite{Freidlin,FG}.

Equivalently, defining the Minkowski functional of $\W_{\mathbf v}$ by
\[
g_{\W_{\mathbf v}}(z)=\inf\{t>0:z\in t\W_{\mathbf v}\},\qquad z\in\R^N,
\]
one can write $w_{\mathbf v}(e)$ as
\[
w_{\mathbf v}(e)=\frac{1}{g_{\W_{\mathbf v}}(e)},\qquad e\in\Sph.
\]

The variational formula \eqref{FG-shifted} again has a convex-geometric interpretation 
as discussed in \cite[Section 2.2]{Schneider}. For each ${\xi\in\Sph}$, the hyperplane 
\[
\mathscr H_\xi:=
\left\{x\in\mathbb R^N: x\cdot\xi=c_{\mathbf v}^*(\xi)\right\}
\]
supports the convex body $\W_{\mathbf v}$ at some boundary point $w_{\mathbf v}(e)e$, $e\in\Sph$,
if and only if $\xi$ minimizes \eqref{FG-shifted}. In particular, $\partial\W_{\mathbf v}$ admits 
a unique exterior unit normal $\nu$ at $w_{\mathbf v}(e)e$ if and only if it admits a unique supporting hyperplane there,
that is, if and only if $\nu$ is the unique minimizer in \eqref{FG-shifted},~and
\[
w_{\mathbf v}(e)
=
\frac{c_{\mathbf v}^*(\nu)}{\nu\cdot e}
=
\frac{c^*(\nu)-\mathbf v\cdot\nu}{\nu\cdot e}.
\]
If the minimum in \eqref{FG-shifted} were attained by several distinct directions $\xi$, then several supporting hyperplanes would meet at the same boundary point $w_{\mathbf v}(e)e$. This would be the 
convex-geometric signature of a possible singular point on $\partial\W_{\mathbf v}$: in such a situation, the boundary would not be differentiable there.

\subsection{Support-function parametrization}\label{parametrization}

In order to analyze the local geometry of the boundary $\partial\W$, we recall the support-function parametrization of convex hypersurfaces. This will be crucial for the regularity result, Theorem~\ref{thm:strict-convex}. It will also provide us with the necessary information in order to discern $\W$ from the $\ell_p$-ball, which will prove Theorem \ref{thm:not-p-ball}.
For background on convex geometry, we refer the reader to the classical monograph \cite[Section 2.5]{Schneider}; for the relevant differential-geometric material, see also \cite{do-Carmo,Lee} and the references therein.

Let $S$ be a convex body and $U$ be an open subset of $\Sph$. Here and below, we denote $\overline h_S:=h_S|_{\mathbb S^{N-1}}$ and we assume $\overline h_S\in C^k(U)$ for some $k\ge2$. This assumption implies that $h_S$ is differentiable at every $\xi\in U$, hence each $\xi\in U$ determines a unique support point $X(\xi)$ in the support set: 
\[
\partial S\cap\left\{x\in\R^N:x\cdot\xi=h_S(\xi)\right\}=\{X(\xi)\}.
\]
Namely, $X(\xi)$ is the unique point on $\partial S$ whose exterior normal is $\xi$.
The map $X:U\rightarrow\partial S$ is called the {\em reverse Gauss map}. By \cite[Corollary 1.7.3]{Schneider}, $X$ is of class $C^{k-1}$ and satisfies
\[
X(\xi)=\nabla h_S(\xi),\qquad X(\xi)\cdot\xi=h_S(\xi).
\]
We decompose the Euclidean gradient $\nabla h_S(\xi)$ as the sum of
its spherical gradient $\nabla_{\mathbb S}\overline h_S(\xi)$ and the
normal component, which is $\overline h_S(\xi)\xi$ because $h_S$ is 1-homogeneous.
We get
\[
X(\xi)=\nabla_{\mathbb S}\overline h_S(\xi)+\overline h_S(\xi)\xi,
\qquad \xi\in U.
\]
Since $X(\xi)\in C^{k-1}(U)$, we differentiate $X(\xi)$ to obtain
\[
dX(\xi)[v]
=
\nabla_{\mathbb S}^2\overline h_S(\xi)[v]+\overline h_S(\xi)v,\qquad v\in T_\xi\mathbb S^{N-1},
\]
where $T_\xi\mathbb S^{N-1}$ is the tangent spaces of $\Sph$ at $\xi$. Consequently, we can define the 
{\em reverse Weingarten map} $Q_\xi:T_\xi\mathbb S^{N-1}\to T_\xi\mathbb S^{N-1}$ by
\[
Q_\xi:=dX(\xi)|_{T_\xi\mathbb S^{N-1}}=\nabla_{\mathbb S}^2\overline h_S(\xi)+\overline h_S(\xi)I,\qquad \xi\in U,
\]
where $\nabla_{\mathbb S}^2$ denotes the covariant Hessian on $\Sph$ and $I$ is the identity on $T_\xi\Sph$. According to \cite[Theorem 1.5.13]{Schneider} (also \cite[Lemma 2.5.1]{Schneider}), the curvature-radius operator $Q_\xi$ is positive semi-definite in the sense that the 
reverse second fundamental form $\left\langle Q_\xi v,v\right\rangle\geq 0$ for $v\in T_\xi\mathbb S^{N-1}$.

Assume from now on that $Q_\xi$ is positive definite for every $\xi\in U$. We denote by $X(U)$ the boundary portion parametrized by the normal directions in $U$. A fundamental fact in convex geometry is that $X(U)$ is locally a strictly convex hypersurface of class
$C^k$ when $\overline h_S\in C^k(U)$ and $Q_\xi$ is positive definite. Therefore, the Gauss map defined by $\nu:X(U)\rightarrow U$ and the reverse Gauss map $X(\xi)$ are inverse $C^{k-1}$ diffeomorphism, the outer unit normal $\xi\in U$ and the boundary point $X(\xi)$ are one-to-one correspondence.

Next we define the {\em Weingarten map} $W_x:T_x\partial S\to T_x\partial S$ by
\[
W_x:=d\nu(x)|_{T_x\partial S},\qquad x\in X(U),
\]
where $T_x\partial S$ is the tangent spaces to $\partial S$ at $x$ (now it is canonically identified with $T_\xi \Sph$). Since $\nu\circ X=I_U$, differentiation at $\xi\in U$ yields
\[
d\nu(X(\xi))\circ dX(\xi)=I,
\]
we thus obtain
\[
W_{X(\xi)}=Q_\xi^{-1}.
\]
Hence the eigenvalues $k_1,\dots,k_{N-1}$ of $Q_\xi^{-1}$ are the positive principal curvatures of $X(U)$ at $X(\xi)$,  while the eigenvalues $r_1,\dots,r_{N-1}$ of $Q_\xi$ are the principal radii of curvature of $X(U)$ at $\xi$.

In our framework, according to Lemma \ref{lem:support-function}, the relevant support function of the asymptotic invasion shape $\W$ satisfies $h_\W(\xi)=c^*(\xi)$ for all $\xi\in\Sph$. Therefore, on every open set $U\subset\mathbb S^{N-1}$ where $c^*$ is (at least) of class $C^2$, the local geometry of the boundary $\partial\W$ is described by the curvature-radius operator
\[
Q_\xi=\nabla_{\mathbb S}^{2} c^*(\xi)+c^*(\xi)I.
\]
In particular, the support-function parametrization applies in the reaction-driven region $\mathcal R$, where $c^*\in C^\infty(\mc R)$ by Lemma \ref{lem:continuous}. Whenever the positive definiteness of $Q_\xi$ on $\mathcal R$ is ensured, the preceding construction yields a smooth, strictly convex parametrization of the corresponding portion of $\partial\W$. This establishes the precise link between the
variational formula for the minimal wave speed and the differential geometry of the invasion front.

\section{The tail-dominated regime: \texorpdfstring{$f'(0)\to+\infty$}{}}\label{s:r-to-infty}

In this section, we study the asymptotic geometry in the strong-reaction limit $r=f'(0)\to+\infty$, in which the propagation is controlled by the far-tail of the kernel. As will be seen, this tail-driven analysis yields the geometric limit stated in Theorems \ref{thm:con_infty} and \ref{thm:gauge_infty}, in particular, for gauge-convolution kernels, the suitably rescaled asymptotic invasion shape converges to the gauge ball.

\subsection{Linear and superlinear Laplace growth: Proof of Theorem \ref{thm:con_infty}\texorpdfstring{$(1)$}{}}

We first show how the large-$\lambda$ asymptotics of the cumulant generating function $G_\xi(\lambda)$ determine the strong-reaction asymptotics of the minimal wave speed $c^*(\xi)$.

\begin{lemma}\label{lem:ctoinfty}
Let $J$ satisfy Assumption \ref{ass:conv-kernel}. Assume that there exist $a\in[1,+\infty)$ and a function $L:\Sph\to(0,+\infty)$ such that
\begin{equation}\label{superlinear-Laplace-growth}
\lim_{\lambda\to+\infty}\sup_{\xi\in\Sph}
\left|\frac{G_\xi(\lambda)}{\lambda^a}-L(\xi)\right|=0.
\end{equation}
Then
\[
\lim_{r\to+\infty}\sup_{\xi\in\Sph}
\left|
\frac{(\ln r)^{1/a}}{r}c^*(\xi)-L(\xi)^{1/a}
\right|=0.
\]
\end{lemma}

\begin{proof}
Since the function $L$ is continuous on $\Sph$ (see Remark \ref{rem:remark1}), we define
\[
L_*:=\min_{\xi\in\Sph}L(\xi),\qquad L^*:=\max_{\xi\in\Sph}L(\xi).
\]
Let $\varepsilon\in(0,L_*/2)$. By \eqref{superlinear-Laplace-growth}, there exists $\lambda_\varepsilon>0$ such that for every $\lambda\ge\lambda_\varepsilon$ and every $\xi\in\Sph$,
\begin{equation}\label{F-bounds}
e^{(L(\xi)-\varepsilon)\lambda^a}
\le
F_\xi(\lambda)
\le
e^{(L(\xi)+\varepsilon)\lambda^a}.
\end{equation}

For each $r>1$, $\delta\in(0,1)$ and $\xi\in\Sph$, define
\[
\lambda^-_\xi
:=
\left(
\frac{(1-\delta)\ln r}{L(\xi)+\varepsilon}
\right)^{1/a}.
\]
We have
\[
\lambda^-_\xi\ge
\left(
\frac{(1-\delta)\ln r}{L^*+\varepsilon}
\right)^{1/a}\to+\infty\qquad\text{as $r\to+\infty$ uniformly on $\Sph$}.
\]
Therefore, applying \eqref{F-bounds}, for all sufficiently large $r$ such that $\lambda^-_\xi>\lambda_\varepsilon$,
\[
\frac{(\ln r)^{1/a}}{r}c^*(\xi)
\le
\frac{(\ln r)^{1/a}}{r}\cdot\frac{F_\xi(\lambda^-_{\xi})-1+r}{\lambda^-_{\xi}}
\le
\left(\frac{L(\xi)+\varepsilon}{1-\delta}\right)^{1/a}
\left(1+r^{-\delta}\right).
\]
Hence
\begin{equation}\label{upper-cstar}
\limsup_{r\to+\infty}\sup_{\xi\in\Sph}
\left(
\frac{(\ln r)^{1/a}}{r}c^*(\xi)
-
\left(\frac{L(\xi)+\varepsilon}{1-\delta}\right)^{1/a}
\right)
\le 0.
\end{equation}

Now define
\[
\lambda^+_{\xi}
:=
\left(
\frac{(1+\delta)\ln r}{L(\xi)-\varepsilon}
\right)^{1/a}.
\]
We obtain
\[
\lambda^+_{\xi}
\ge
\left(
\frac{(1+\delta)\ln r}{L^*-\varepsilon}
\right)^{1/a}
\to+\infty\qquad\text{as $r\to+\infty$ uniformly on $\Sph$}.
\]

We distinguish two cases. For any $\lambda\in(0,\lambda^+_{\xi})$, there holds
\[
\frac{(\ln r)^{1/a}}{r}\cdot\frac{F_\xi(\lambda)-1+r}{\lambda}
\ge
\left(\frac{L(\xi)-\varepsilon}{1+\delta}\right)^{1/a}
\left(1-\frac1r\right).
\]
For any $\lambda\in[\lambda^+_{\xi},+\infty)$, consider the function
\[
\psi_\xi(\lambda):=
\frac{e^{(L(\xi)-\varepsilon)\lambda^a}}{\lambda},
\qquad \lambda>0.
\]
Notice that for all sufficiently large $r$ such that
\[
\lambda^+_\xi>\max\left\{\lambda_\varepsilon,(a(L_*-\varepsilon))^{-1/a}\right\},
\]
the function $\psi_\xi$ is increasing on $[\lambda^+_{\xi},+\infty)$ uniformly on $\Sph$. Hence, by \eqref{F-bounds}, for every $\lambda\ge\lambda^+_{\xi}$,
\[
\frac{(\ln r)^{1/a}}{r}\cdot\frac{F_\xi(\lambda)-1+r}{\lambda}
\ge
\frac{(\ln r)^{1/a}}{r}\psi_\xi(\lambda^+_{\xi})
\ge
\left(\frac{L(\xi)-\varepsilon}{1+\delta}\right)^{1/a}r^\delta.
\]
Combining the two cases and taking the infimum over $\lambda>0$, we obtain
\[
\frac{(\ln r)^{1/a}}{r}c^*(\xi)
\ge
\left(\frac{L(\xi)-\varepsilon}{1+\delta}\right)^{1/a}
\left(1-\frac1r\right)
\]
for all sufficiently large $r$ uniformly on $\Sph$. Therefore
\begin{equation}\label{lower-cstar}
\liminf_{r\to+\infty}\inf_{\xi\in\Sph}
\left(
\frac{(\ln r)^{1/a}}{r}c^*(\xi)
-
\left(\frac{L(\xi)-\varepsilon}{1+\delta}\right)^{1/a}
\right)
\ge 0.
\end{equation}

Finally, sending $\varepsilon\to0^+$ and $\delta\to0^+$ in \eqref{upper-cstar} and \eqref{lower-cstar} concludes the proof.
\end{proof}

\begin{remark}
As explained in Remark \ref{rem:tail-driven}, the minimization \eqref{c*main} is confined to the logarithmic balancing region where $F_\xi(\lambda)$ and $r$ are of the same exponential order, which corresponds to 
\[
\lambda^*(\xi)\sim\left(\frac{\ln r}{L(\xi)}\right)^{1/a}\qquad\text{as }r\to+\infty.
\]
The proof then follows this heuristic by introducing two nearby logarithmic scales $\lambda^-_{\xi}$ and $\lambda^+_{\xi}$.
\end{remark}

\begin{proof}[Proof of Theorem \ref{thm:con_infty}$(1)$]

For every $r>1$, the rescaled asymptotic invasion shape admits the representation
\[
\frac{(\ln r)^{1/a}}{r}\W
=
\bigcap_{\xi\in\Sph}
\left\{
x\in\R^N: x\cdot\xi\le \frac{(\ln r)^{1/a}}{r}c^*(\xi)
\right\}.
\]
By Lemma \ref{lem:support-function}, the function $(\ln r)^{1/a}c^*/r$ is the restriction to $\Sph$ of the support function of the convex body $(\ln r)^{1/a}\W/r$.

By Lemma \ref{lem:ctoinfty},
\[
\frac{(\ln r)^{1/a}}{r}c^*(\xi)\longrightarrow L(\xi)^{1/a}
\qquad \text{as $r\to+\infty$ uniformly on $\Sph$}.
\]
It follows from the compactness theorem for support functions, cf. \cite[Theorem 1.8.15]{Schneider}, that $h_\mathcal A(\xi)=L(\xi)^{1/a}$ for all $\xi\in\Sph$, where $\mathcal A$ is a  convex body defined by
\[
\mathcal A
:=
\bigcap_{\xi\in\Sph}
\left\{
x\in\R^N: x\cdot\xi\le L(\xi)^{1/a}
\right\}.
\]
Therefore, Proposition \ref{pro:support-Hausdorff} yields
\[
d_{\mathcal H}\left(\frac{(\ln r)^{1/a}}{r}\W,\mathcal A\right)
=
\sup_{\xi\in\Sph}
\left|
\frac{(\ln r)^{1/a}}{r}c^*(\xi)-L(\xi)^{1/a}
\right|
\longrightarrow0
\qquad \text{as } r\to+\infty.\qedhere
\]
\end{proof}

\subsection{Finite abscissa of convergence: Proof of Theorem \ref{thm:con_infty}\texorpdfstring{$(2)$}{}}

We consider the case where the two-side Laplace transform $F_\xi(\lambda)$ has a finite radius of convergence $\Lambda(\xi)<+\infty$ for all $\xi\in\Sph$. 

\begin{lemma}\label{lem:Lambda}
Let $J$ satisfy Assumption \ref{ass:conv-kernel}. Assume that $\Lambda(\xi)<+\infty$ for all $\xi\in\Sph$. Then
\[
\lim_{r\to+\infty}\sup_{\xi\in\Sph}
\left|
\frac{c^*(\xi)}{r}-\frac{1}{\Lambda(\xi)}
\right|
=0.
\]
\end{lemma}

\begin{proof}
By Lemma \ref{lem:LambdaC}$(5)$, the function $\Lambda$ is continuous on $\Sph$ so that we can define
\[
\Lambda_*:=\min_{\xi\in\Sph}\Lambda(\xi)>0.
\]
According to \eqref{c*main},
\[
c^*(\xi)=\inf_{\lambda\in(0,\Lambda(\xi))}\frac{F_\xi(\lambda)-1+r}{\lambda}\ge
\frac{r-1}{\Lambda(\xi)}.
\]
Hence for every $\xi\in\Sph$,
\begin{equation}\label{Lambda-lower}
\frac{c^*(\xi)}{r}-\frac{1}{\Lambda(\xi)}\ge -\frac{1}{\Lambda_*r}.
\end{equation}

Next, for any $\varepsilon\in(0,\Lambda_*)$, we define the compact set
\[
K_\varepsilon
:=
\left\{(\xi,\lambda)\in\Sph\times[0,+\infty): 0\le \lambda\le \Lambda(\xi)-\varepsilon\right\}.
\]
By Lemma \ref{lem:LambdaC}$(6)$, the map $(\xi,\lambda)\mapsto F_\xi(\lambda)$ is continuous on $K_\varepsilon$, hence
\[
M_\varepsilon
:=
\max\left\{F_\xi(\lambda): (\xi,\lambda)\in K_\varepsilon\right\}
<+\infty.
\]
Consequently, for every $\xi\in\Sph$,
\[
c^*(\xi)
\le
\frac{F_\xi(\Lambda(\xi)-\varepsilon)-1+r}{\Lambda(\xi)-\varepsilon}
\le
\frac{M_\varepsilon+r}{\Lambda(\xi)-\varepsilon}.
\]
Dividing by $r$, we obtain
\[
\frac{c^*(\xi)}{r}-\frac{1}{\Lambda(\xi)}
\le
\frac{1}{\Lambda(\xi)-\varepsilon}-\frac{1}{\Lambda(\xi)}+\frac{M_\varepsilon}{(\Lambda_*-\varepsilon)r}.
\]
Taking $r\to+\infty$ yields
\[
\limsup_{r\to+\infty}\sup_{\xi\in\Sph}
\left(
\frac{c^*(\xi)}{r}-\frac{1}{\Lambda(\xi)}
\right)
\le
\sup_{\xi\in\Sph}
\left(
\frac{1}{\Lambda(\xi)-\varepsilon}-\frac{1}{\Lambda(\xi)}
\right).
\]
The right-hand side tends to $0$ as $\varepsilon\to0^+$. Together with \eqref{Lambda-lower}, this proves the lemma.\qedhere
\end{proof}

\begin{remark}
Lemma \ref{lem:Lambda} shows that, in the finite abscissa case, the strong-reaction asymptotics are determined by the right endpoint $\Lambda(\xi)$. A more refined analysis based on Lemma \ref{lem:minimizer} reveals this phenomenon: as $r\to+\infty$, the minimizer $\lambda^*(\xi)$ is driven to $\Lambda(\xi)$, either by attaining it or by approaching it from below.
\end{remark}

\begin{proof}[Proof of Theorem \ref{thm:con_infty}$(2)$]

For every $r>0$, the rescaled asymptotic invasion shape admits the representation
\[
\frac{1}{r}\W
=
\bigcap_{\xi\in\Sph}
\left\{
x\in\R^N: x\cdot\xi\le \frac{c^*(\xi)}{r}
\right\}.
\]
By Lemma \ref{lem:support-function}, the function $c^*(\xi)/r$ is the restriction to $\Sph$ of the support function of the convex body $\W/r$. 

By Lemma \ref{lem:Lambda} and the compactness theorem for support functions, cf. \cite[Theorem 1.8.15]{Schneider}, $h_\mathcal B(\xi)=1/\Lambda(\xi)$ for all $\xi\in\Sph$, where $\mathcal B$ is a  convex body defined by
\[
\mathcal B
:=
\bigcap_{\xi\in\Sph}
\left\{
x\in\R^N: x\cdot\xi\le \frac{1}{\Lambda(\xi)}
\right\}.
\]
Therefore, Proposition \ref{pro:support-Hausdorff} yields
\[
d_{\mathcal H}\left(\frac{1}{r}\W,\mathcal B\right)
=
\sup_{\xi\in\Sph}
\left|
\frac{c^*(\xi)}{r}-\frac{1}{\Lambda(\xi)}
\right|
\longrightarrow0
\qquad \text{as } r\to+\infty.\qedhere
\]
\end{proof}

\subsection{Compactly supported kernels: Proof of Corollary \ref{cor:compact}}

We turn to the compactly supported convolution kernels. In this case, the rescaled asymptotic invasion shape converges to the closed convex hull of $\supp J$.

\begin{proof}[Proof of Corollary \ref{cor:compact}]
We denote $J_0:=\conv(\supp J)$. Since $J$ is compactly supported, then $J_0$ is compact and convex. Notice that the support function of $J_0$ satisfies
\[
h_{J_0}(\xi)=\max_{x\in J_0}x\cdot \xi=\max_{x\in\supp J}x\cdot \xi.
\]

For every $\xi\in\Sph$,
\[
F_\xi(\lambda)
=
\int_{\supp J} J(x)e^{\lambda x\cdot \xi}dx
\le e^{\lambda h_{J_0}(\xi)}.
\]
Therefore
\begin{equation}\label{compact-upper}
\limsup_{\lambda\to+\infty}\sup_{\xi\in\Sph}
\left(
\frac{G_\xi(\lambda)}{\lambda}-h_{J_0}(\xi)
\right)
\le 0.
\end{equation}

Let $\varepsilon>0$. For each $\xi\in\Sph$, choose $x_\xi\in \supp J$ such that $x_\xi\cdot \xi=h_{J_0}(\xi)$, hence every neighborhood of $x_\xi$ has positive $J$-mass. By continuity of the map $x\mapsto x\cdot\xi$, there exists an open neighborhood $U_{x_\xi}\subset\R^N$ of $x_\xi$ such that
\[
x\cdot \xi>h_{J_0}(\xi)-\frac{\varepsilon}{2}
\qquad\text{for all }x\in U_{x_\xi}\cap\supp J.
\]
We call
\[
m_\xi:=\int_{U_{x_\xi}\cap\,\supp J}J(x)dx>0.
\]

Next, by the continuity of $h_{J_0}$ and the uniform continuity of $(x,\xi)\mapsto x\cdot\xi$ on the compact set $\supp J\times\Sph$, there exists an
open neighborhood $V_\xi\subset\Sph$ of $\xi$ such that, for every
$\eta\in V_\xi$,
\[
U_{x_\xi}\cap \supp J
\subset
\Gamma_\eta:=
\left\{
x\in \supp J:x\cdot\eta>h_{J_0}(\eta)-\varepsilon
\right\}.
\]
Consequently, for every $\eta\in V_\xi$,
\[
\int_{\Gamma_\eta}J(x)dx
\ge
\int_{U_{x_\xi}\cap\,\supp J}J(x)dx
=
m_\xi.
\]

Since $\Sph$ is compact, there exist finite neighborhoods $V_{\xi_1},\dots,V_{\xi_k}$ covering $\Sph$. Let
\[
m_\varepsilon:=\min_{1\le i\le k}m_{\xi_i}>0.
\]
Then for every $\xi\in\Sph$,
\begin{align*}
F_\xi(\lambda)
=
\int_{\supp J} J(x)e^{\lambda x\cdot\xi}dx
\ge
\int_{\Gamma_\xi}
J(x)e^{\lambda x\cdot\xi}dx
\ge
m_\varepsilon e^{\lambda(h_{J_0}(\xi)-\varepsilon)}.
\end{align*}
Taking logarithms gives
\[
\frac{G_\xi(\lambda)}{\lambda}-h_{J_0}(\xi)
\ge
-\varepsilon+\frac{\ln m_\varepsilon}{\lambda}.
\]
Passing to the limit $\lambda\to+\infty$, and then letting $\varepsilon\to0^+$, yields
\begin{equation}\label{compact-lower}
\liminf_{\lambda\to+\infty}\inf_{\xi\in\Sph}
\left(
\frac{G_\xi(\lambda)}{\lambda}-h_{J_0}(\xi)
\right)
\ge0.
\end{equation}
Combining \eqref{compact-upper} and \eqref{compact-lower}, we conclude that
\[
\lim_{\lambda\to+\infty}\sup_{\xi\in\Sph}
\left|
\frac{G_\xi(\lambda)}{\lambda}-h_{J_0}(\xi)
\right|
=0.
\]

We apply Theorem \ref{thm:con_infty}$(1)$ with $a=1$ and $L(\xi)=h_{J_0}(\xi)$ to conclude that
\[
\frac{\ln r}{r}\W
\longrightarrow
\bigcap_{\xi\in\Sph}
\left\{
x\in\R^N:x\cdot\xi\le h_{J_0}(\xi)
\right\}=\conv(\supp J)\qquad \text{as } r\to+\infty.\qedhere
\]
\end{proof}

\subsection{Superlinear exponential gauge kernels: Proof of Theorem \ref{thm:gauge_infty}\texorpdfstring{$(2)$}{}}

We next consider gauge-convolution kernels with superlinear exponential tails. In this regime, the large-$\lambda$ behavior of the cumulant generating function $G_\xi(\lambda)$ is no longer linear as in the compactly supported case, but superlinear. The decisive point is that the tail function $K$ induces a polynomial growth of $G_\xi(\lambda)$ with order $\lambda^a$. The corresponding coefficient is the Legendre--Fenchel dual constant associated with the attenuation potential $b\rho^{a'}$.

\begin{lemma}\label{lem:uniform_laplace_lp}
Let $J=K(\rho)$ satisfy Assumption \ref{ass:conv-gauge-kernel}. Assume that there exists $a\in(1,+\infty)$ such that
\begin{equation}\label{Gamma_tail}
\lim_{s\to+\infty}
-\frac{\ln K(s)}{s^{a'}}
=
b\;\in\,(0,+\infty),
\end{equation}
where $a'$ is the conjugate exponent of $a$. Then
\[
\lim_{\lambda\to+\infty}\sup_{\xi\in\Sph}
\left|
\frac{G_\xi(\lambda)}{\lambda^a}
-
\frac{\rho^\circ(\xi)^a}{a(a'b)^{a-1}}
\right|
=0.
\]
\end{lemma}

\begin{proof}
Since $\rho^\circ$ is continuous and positive on $\Sph$, let
\[
\sigma_*:=\min_{\xi\in\Sph}\rho^\circ(\xi),
\qquad
\sigma^*:=\max_{\xi\in\Sph}\rho^\circ(\xi),
\]
such that $0<\sigma_*\le \sigma^*<+\infty$.

The tail assumption \eqref{Gamma_tail} implies that, for every $\varepsilon\in(0,b)$, there exists $s_\varepsilon>0$ such that
\begin{equation}\label{K-two-sided-gauge}
e^{-(b+\varepsilon)s^{a'}}
\le
K(s)
\le
e^{-(b-\varepsilon)s^{a'}}
\qquad \text{for all } s\ge s_\varepsilon.
\end{equation}
We split $F_\xi(\lambda)$ as
\[
F_\xi(\lambda)
=
\int_{\rho(x)\le s_\varepsilon}K(\rho(x))e^{\lambda x\cdot\xi}dx
+
\int_{\rho(x)> s_\varepsilon}K(\rho(x))e^{\lambda x\cdot\xi}dx
=:I_1+I_2.
\]

For the first term $I_1$, since $x\cdot\xi\le \rho(x)\rho^\circ(\xi)\le s_\varepsilon \sigma^*$, we have $I_1\le e^{\lambda s_\varepsilon \sigma^*}$. Hence
\[
\sup_{\xi\in\Sph}\frac{\ln I_1}{\lambda^a}\to0
\qquad \text{as } \lambda\to+\infty.
\]
For the second term $I_2$, using \eqref{K-two-sided-gauge}, together with the gauge-polar decomposition, and the gauge inequality $\omega\cdot\xi\le \rho^\circ(\xi)$ for all $\omega\in\Sph_\rho$, we obtain
\[
I_2
\le
\sigma_\rho(\Sph_\rho)
\int_{s_\varepsilon}^{+\infty}
e^{\lambda \rho^\circ(\xi) s-(b-\varepsilon)s^{a'}}s^{N-1}ds.
\]
By Lemma \ref{lem:laplace}, uniformly for $\rho^\circ(\xi)\in[\sigma_*,\sigma^*]$,
\[
\lim_{\lambda\to+\infty}
\frac1{\lambda^a}
\ln
\int_{s_\varepsilon}^{+\infty}
e^{\lambda \rho^\circ(\xi) s-(b-\varepsilon)s^{a'}}s^{N-1}ds
=
\frac{\rho^\circ(\xi)^a}{a(a'(b-\varepsilon))^{a-1}}.
\]
Hence
\[
\limsup_{\lambda\to+\infty}\sup_{\xi\in\Sph}
\left(
\frac{\ln I_2}{\lambda^a}
-
\frac{\rho^\circ(\xi)^a}{a(a'(b-\varepsilon))^{a-1}}
\right)
\le0
\qquad \text{as } \lambda\to+\infty.
\]
Therefore the inequality $\ln(I_1+I_2)\le \max\{\ln I_1,\ln I_2\}+\ln2$ yields the upper bound
\begin{equation}\label{upper-superlinear-gauge}
\limsup_{\lambda\to+\infty}\sup_{\xi\in\Sph}
\left(
\frac{G_\xi(\lambda)}{\lambda^a}
-
\frac{\rho^\circ(\xi)^a}{a(a'(b-\varepsilon))^{a-1}}
\right)
\le0.
\end{equation}

Now we establish lower bound. Fix $\delta\in(0,\sigma_*)$. For each $\xi\in\Sph$, choose $\omega_\xi\in\Sph_\rho$ such that $\omega_\xi\cdot\xi=\rho^\circ(\xi)$. Since the map $(\omega,\xi)\mapsto \omega\cdot\xi$ is uniformly continuous, there exist a neighborhood $U_{\omega_\xi}\subset \Sph_\rho$ of $\omega_\xi$, a neighborhood $V_\xi\subset \Sph$ of $\xi$, and $\gamma_\xi>0$ such that
\[
\omega\cdot\eta>\rho^\circ(\eta)-\delta
\qquad
\text{for all }\omega\in U_{\omega_\xi}\text{ and }\eta\in V_\xi, 
\]
with $\sigma_\rho(U_{\omega_\xi})\ge \gamma_\xi>0$. By the compactness of $\Sph$, finitely many neighborhoods $V_{\xi_1},\dots,V_{\xi_k}$ cover $\Sph$. Set
\[
\gamma_\delta:=\min_{1\le i\le k}\gamma_{\xi_i}>0.
\]
Then for every $\xi\in\Sph$, there exists a cap
\[
\Gamma_{\xi,\delta}
:=
\left\{
\omega\in\Sph_\rho: \omega\cdot\xi> \rho^\circ(\xi)-\delta
\right\}
\]
such that $\sigma_\rho(\Gamma_{\xi,\delta})\ge\gamma_\delta$.

Using the gauge-polar decomposition with \eqref{K-two-sided-gauge}, we infer
\[
\begin{aligned}
F_\xi(\lambda)
&\ge
\int_{s_\varepsilon}^{+\infty}
K(s)s^{N-1}
\left(
\int_{\Gamma_{\xi,\delta}}e^{\lambda s\omega\cdot\xi}d\sigma_\rho
\right)ds\\
&\ge
\gamma_\delta
\int_{s_\varepsilon}^{+\infty}
e^{\lambda(\rho^\circ(\xi)-\delta)s-(b+\varepsilon)s^{a'}}s^{N-1}ds.
\end{aligned}
\]
Again by Lemma \ref{lem:laplace}, uniformly for $\rho^\circ(\xi)\in[\sigma_*,\sigma^*]$,
\[
\lim_{\lambda\to+\infty}
\frac1{\lambda^a}
\ln
\int_{s_\varepsilon}^{+\infty}
e^{\lambda(\rho^\circ(\xi)-\delta)s-(b+\varepsilon)s^{a'}}s^{N-1}ds
=
\frac{(\rho^\circ(\xi)-\delta)^a}{a(a'(b+\varepsilon))^{a-1}}.
\]
This yields the lower bound
\begin{equation}\label{lower-superlinear-gauge}
\liminf_{\lambda\to+\infty}
\inf_{\xi\in\Sph}
\left(
\frac{G_\xi(\lambda)}{\lambda^a}
-
\frac{(\rho^\circ(\xi)-\delta)^a}{a(a'(b+\varepsilon))^{a-1}}
\right)
\ge0.
\end{equation}

Combining \eqref{upper-superlinear-gauge} and \eqref{lower-superlinear-gauge}, and letting $\delta\to0^+$ and $\varepsilon\to0^+$, we conclude
\[
\lim_{\lambda\to+\infty}\sup_{\xi\in\Sph}
\left|
\frac{G_\xi(\lambda)}{\lambda^a}
-
\frac{\rho^\circ(\xi)^a}{a(a'b)^{a-1}}
\right|
=0.\qedhere
\]
\end{proof}

\begin{proof}[Proof of Theorem \ref{thm:gauge_infty}$(2)$]

By Lemma \ref{lem:uniform_laplace_lp}, the assumptions of Theorem \ref{thm:con_infty}$(1)$ are satisfied with
\[
L(\xi)=\frac{\rho^\circ(\xi)^a}{a(a'b)^{a-1}}.
\]
Therefore we use \eqref{dual-rho-ball} to conclude that
\begin{align*}
\frac{(\ln r)^{1/a}}{r}\W
\longrightarrow&
\bigcap_{\xi\in\Sph}
\left\{
x\in\mathbb R^N: x\cdot\xi\le \frac{\rho^\circ(\xi)}{a^{1/a}(a'b)^{1/a'}}
\right\}\\
&=\overline{B_\rho\left(0,a^{-1/a}(a'b)^{-1/a'}\right)}\qquad \text{as } r\to+\infty.\qedhere
\end{align*}
\end{proof}

\subsection{Linear exponential gauge kernels: Proof of Theorem \ref{thm:gauge_infty}\texorpdfstring{$(3)$}{}}

We finally deal with the linear tail in which the radial function $K$ decays at an exponential rate. The admissible interval are no longer global, and the linear tail produces a finite abscissa of convergence in every direction.

\begin{lemma}\label{lem:uniform_laplace}
Let $J=K(\rho)$ satisfy Assumption \ref{ass:conv-gauge-kernel}. Assume that
\begin{equation}\label{Gamma_tail1}
\lim_{s\to+\infty}
-\frac{\ln K(s)}{s}
=
b\;\in\,(0,+\infty).
\end{equation}
Then
\[
\Lambda(\xi)=\frac{b}{\rho^\circ(\xi)}
\qquad \text{for all } \xi\in\Sph.
\]
\end{lemma}

\begin{proof}
By Lemma \ref{lem:endpoint-zero-one}, one has $
\Lambda(\xi)=R_\varphi/\rho^\circ(\xi)$, where
\[
R_\varphi:=\sup\{t>0:\varphi(t)<+\infty\},
\qquad
\varphi(t):=\int_0^{+\infty}K(s)s^{N-1}e^{ts}ds.
\]
It therefore suffices to prove that $R_\varphi=b$.

Let $\varepsilon\in(0,b)$. By \eqref{Gamma_tail1}, there exists $s_\varepsilon>0$ such that
\[
e^{-(b+\varepsilon)s}
\le
K(s)
\le
e^{-(b-\varepsilon)s}
\qquad \text{for all } s\ge s_\varepsilon.
\]
If $t<b$, choose $\varepsilon>0$ so that $t-b+\varepsilon<0$. Then
\[
\int_{s_\varepsilon}^{+\infty}K(s)s^{N-1}e^{ts}ds
\le
\int_{s_\varepsilon}^{+\infty}s^{N-1}e^{(t-b+\varepsilon)s}ds
<+\infty.
\]
Since the integral over $[0,s_\varepsilon]$ is finite, it follows that $\varphi(t)<+\infty$ for every $t<b$. Hence $R_\varphi\ge b$.

Conversely, if $t>b$, choose $\varepsilon>0$ so that $t-b-\varepsilon>0$. We obtain
\[
\int_{s_\varepsilon}^{+\infty}K(s)s^{N-1}e^{ts}ds
\ge
\int_{s_\varepsilon}^{+\infty}s^{N-1}e^{(t-b-\varepsilon)s}ds
=+\infty.
\]
Therefore $\varphi(t)=+\infty$ for every $t>b$, and thus $R_\varphi\le b$. Combining the two inequalities yields $R_\varphi=b$. The proof is complete.\qedhere
\end{proof}

\begin{proof}[Proof of Theorem \ref{thm:gauge_infty}$(3)$]
By Lemma \ref{lem:uniform_laplace}, the assumptions of Theorem \ref{thm:con_infty}$(2)$ are satisfied with $\Lambda(\xi)=b/\rho^\circ(\xi)$. Therefore \eqref{dual-rho-ball} implies 
\[
\frac{1}{r}\W
\longrightarrow
\bigcap_{\xi\in\Sph}
\left\{
x\in\mathbb R^N:x\cdot\xi\le \frac{\rho^\circ(\xi)}{b}
\right\}
=\overline{B_\rho\left(0,\frac1b\right)}
\qquad \text{as } r\to+\infty.\qedhere
\]
\end{proof}

\section{The diffusion-dominated regime: \texorpdfstring{$f'(0)\to0^+$}{}}\label{s:r-to-zero}

In this section, we turn to the weak-reaction limit $r=f'(0)\to0^+$. In contrast to Section \ref{s:r-to-infty}, when $r\to0^+$, the relevant  asymptotic behavior of the minimal wave speed is no longer governed by the global tail structure of the kernel, but by the local expansion of the moment generating function near the origin.

\subsection{Weak-reaction asymptotics of the minimal wave speed}

We begin with the weak-reaction asymptotics of the minimal wave speed. The leading-order behavior is determined by the first terms in the Taylor expansion of $F_\xi(\lambda)$ at the origin.

\begin{lemma}\label{lem:cto0}
Let $J$ satisfy Assumption \ref{ass:conv-kernel}. Define the drift vector
\[
\mathbf v:=\int_{\mathbb R^N} xJ(x)dx
\]
and the second-moment matrix
\[
M:=\left(\int_{\mathbb R^N} x_i x_jJ(x)dx\right)_{1\le i,j\le N}.
\]
For $\xi\in\Sph$, we set
\[
m(\xi):=\xi^TM\xi=\int_{\mathbb R^N}(x\cdot\xi)^2J(x)dx.
\]
Then
\[
\lim_{r\to0^+}\sup_{\xi\in\Sph}
\left|
\frac{c^*(\xi)-\mathbf v\cdot\xi}{\sqrt r}
-
\sqrt{2m(\xi)}
\right|
=0.
\]
\end{lemma}

\begin{proof}
For $\xi\in\Sph$, denote
\[
\L_\xi(\lambda):=\lambda F_\xi'(\lambda)-F_\xi(\lambda)+1,\qquad\lambda\in[0,\Lambda(\xi)).
\]
By Lemma \ref{lem:LambdaC}$(3)$, we get $\L_\xi(0)=0$ and $\L_\xi'(\lambda)=\lambda F_\xi''(\lambda)$. Therefore, Lemma \ref{lem:LambdaC}$(4)$ implies
\[
\L_\xi\left(\lambda\right)
=
\int_0^{\lambda} sF_\xi''(s)ds
\ge
\frac{C_0}{2}\lambda^2\qquad\text{for all $\lambda\in(0,\Lambda(\xi))$ uniformly on $\Sph$}.
\]

Notice that Lemma \ref{lem:Upsilon-lsc} implies that $\Upsilon_*>0$. Hence for every $0<r<\Upsilon_*$, we have $\mc{R}=\Sph$. Thus the minimizer $\lambda^*=\lambda^*(\xi)\in(0,\Lambda(\xi))$ given by Lemma \ref{lem:minimizer} satisfies 
\[
r=\L_\xi(\lambda^*)
\ge
\frac{C_0}{2}(\lambda^*)^2\qquad\text{for all $\xi\in\Sph$},
\]
there holds $\lambda^*\to0^+$ as $r\to0^+$ uniformly on $\Sph$.

Assumption \ref{ass:conv-kernel} implies that $\Lambda(\xi)\geq\lambda_0$ for all $\xi\in\Sph$. Hence by Lemma \ref{lem:LambdaC}$(6)$, there exists $C>0$ such that
\[
\sup_{\xi\in\Sph}\sup_{0\le \lambda\le \lambda_0/2}|F_\xi'''(\lambda)|\le C.
\]
By Taylor expansion at $\lambda=0$, for all $\xi\in\Sph$,
\[
F_\xi''(\lambda)=m(\xi)+O(\lambda)\qquad \text{as $\lambda\to0^+$}.
\]
Using this uniform expansion, as $r\to0^+$, we compute
\begin{align}\label{plug}
r=\L_\xi(\lambda^*)
=
\int_0^{\lambda^*} s\left(m(\xi)+O(s)\right)ds
=
\frac12 m(\xi)(\lambda^*)^2+O\left((\lambda^*)^3\right).
\end{align}
Therefore,
\begin{equation}\label{asymptotic}
\lambda^*
=
\sqrt{\frac{2r}{m(\xi)}}\left(1+O(\sqrt r)\right)\qquad \text{as $r\to0^+$ uniformly on $\Sph$}.
\end{equation}

Finally, for any $\xi\in\Sph$, we expand $F_\xi(\lambda)$ at $\lambda=0$, namely
\[
F_\xi(\lambda)
=
1+(\mathbf v\cdot\xi)\lambda+\frac12 m(\xi)\lambda^2+O(\lambda^3)\qquad \text{as $\lambda\to0^+$}.
\]
Hence, when $r\to0^+$,
\[
c^*(\xi)
=
\frac{F_\xi(\lambda^*)-1+r}{\lambda^*}
=
\mathbf v\cdot\xi+\frac12 m(\xi)\lambda^*+\frac{r}{\lambda^*}+O\left((\lambda^*)^2\right).
\]
Using \eqref{plug}, we reach
\[
c^*(\xi)
=
\mathbf v\cdot\xi+m(\xi)\lambda^*+O\left((\lambda^*)^2\right).
\]
Substituting the asymptotic expression \eqref{asymptotic}, we conclude
\[
c^*(\xi)
=
\mathbf v\cdot\xi+\sqrt{2rm(\xi)}+o(\sqrt r)
\qquad\text{as $r\to0^+$ uniformly on $\Sph$}.\qedhere 
\]
\end{proof}

\subsection{Weak-reaction homogenization: Proof of Theorem \ref{thm:con_0}}

We pass from the asymptotics of the minimal wave speed to the corresponding limit geometry of the asymptotic invasion shape. By Lemma \ref{lem:cto0}, once the drift $\mathbf v$ is removed, the leading-order spreading is governed by the quadratic form associated with the second-moment matrix $M$.

\begin{proof}[Proof of Theorem \ref{thm:con_0}]

For every $r>0$, the shifted and rescaled asymptotic invasion shape admits the representation
\[
\frac{1}{\sqrt r}\left(\W-\{\mathbf v\}\right)
=
\bigcap_{\xi\in\Sph}
\left\{
x\in\R^N: x\cdot\xi\le \frac{c^*(\xi)-\mathbf v\cdot\xi}{\sqrt r}
\right\}.
\]
Motivated by Lemma \ref{lem:cto0}, define
\[
\mathcal C
:=
\bigcap_{\xi\in\Sph}
\left\{
x\in\R^N: x\cdot\xi\le \sqrt{2m(\xi)}
\right\}.
\]
Consequently, Proposition \ref{pro:support-Hausdorff} yields
\[
d_{\mathcal H}\left(\frac{1}{\sqrt r}\left(\W-\{\mathbf v\}\right),\mathcal C\right)
=
\sup_{\xi\in\Sph}
\left|
\frac{c^*(\xi)-\mathbf v\cdot\xi}{\sqrt r}-\sqrt{2m(\xi)}
\right|
\longrightarrow0
\qquad \text{as } r\to0^+.
\]
Recall that $m(\xi)=\xi^TM\xi$ and $M$ is symmetric positive definite, hence $\mathcal C$ is the nondegenerate closed ellipsoid $\left\{x\in\R^N: x^TM^{-1}x\le 2\right\}$.\qedhere
\end{proof}

\begin{proof}[Proof of Corollary \ref{cor:gauge_0}]
Let
\[
M_{ij}:=\int_{\mathbb R^N}x_i x_j J(x)dx.
\]
First, by the symmetry hypothesis $(i)$, one has $\mathbf v=0$. The same reflection symmetry implies that $M_{ij}=0,$ for all $i\neq j$. Next, by the symmetry $(ii)$, all diagonal entries $M_{ii}$ coincide.
Thus, for any $i=1,\dots,N$, there holds
\[
N M_{ii}=\sum_{j=1}^N M_{jj}=\int_{\mathbb R^N}|x|^2J(x)dx=m_0,
\]
that is $M=(m_0/N)I_N$, so that $m(\xi)=m_0/N$. Applying Theorem \ref{thm:con_0}, we conclude
\[
\frac{1}{\sqrt r}\W
\longrightarrow
B\left(0,\sqrt{\frac{2m_0}{N}}\right)
\qquad \text{as } r\to0^+.\qedhere
\]
\end{proof}

\section{The finite-reaction regime: \texorpdfstring{$0<f'(0)<+\infty$}{}}\label{s:not-p-ball}

In this section, we deal with the finite-reaction regime $0<r=f'(0)<+\infty$. Unlike the extreme limits studied in Section \ref{s:r-to-infty} and Section \ref{s:r-to-zero}, this regime is not governed by a single dominant mechanism. Instead, the geometry of the asymptotic invasion shape results from a competition between reaction and tail constraints. In this range, the minimal wave speed ceases to be described by a uniform asymptotic law, and the invasion boundary develops the phase dichotomy presented in Section \ref{ss:finite}.

\subsection{Continuity of the asymptotic invasion shape: Proof of Theorem \ref{thm:W_r}}

A first structural property is that the asymptotic invasion shape varies continuously with respect to $r$. This allows us to regard the map $r\mapsto \W_r$ as a continuous path.

\begin{proof}[Proof of Theorem \ref{thm:W_r}]
Throughout the proof, we make the dependence on the reaction $r$ explicit by writing $c_r^*(\xi)$, $\lambda_r^*(\xi)$ and $\W_r$. Recall that, by Lemma \ref{lem:minimizer}, for every $r>0$ and $\xi\in\Sph$,
\[
c_r^*(\xi)
=
\min_{\lambda\in(0,\Lambda(\xi)]\cap\R}
\frac{F_\xi(\lambda)-1+r}{\lambda},
\]
and that the minimizer $\lambda_r^*(\xi)\in(0,\Lambda(\xi)]\cap\R$ is unique.

We first prove a uniform lower bound for the minimizer.
Let $\underline r>0$. We claim that there exists $\underline\lambda>0$ (depending on $\ul r$) such that
\begin{equation}\label{lambda-star-lower-bound-final}
\lambda_r^*(\xi)\ge \underline\lambda\qquad\text{for all }r\ge \underline r\text{ and } \xi\in\Sph.
\qquad
\end{equation}
Assume by contradiction that \eqref{lambda-star-lower-bound-final} fails. Then there exist two sequences $(r_n)_{n\in\N}$ in $[\ul r,+\infty)$ and $(\xi_n)_{n\in\N}$ in $\Sph$ such that $\lambda^*_{r_n}(\xi_n)\to0$. By the exponential moment assumption \eqref{lambda0}, one has $\Lambda(\xi)\ge \lambda_0$ for every $\xi\in\Sph$. Hence, for $n$ large enough, $\lambda^*_{r_n}(\xi_n)<\lambda_0\le\Lambda(\xi_n)$, so by Lemma \ref{lem:minimizer}, 
$\lambda^*_{r_n}(\xi_n)$ satisfies~\eqref{criticalpoint}. Due to Lemma \ref{lem:LambdaC}$(6)$, 
the maps $(\xi,\lambda)\mapsto F_\xi(\lambda)$ and $(\xi,\lambda)\mapsto F_\xi'(\lambda)$ are continuous on $\Sph\times[0,\lambda_0/2]$. We therefore get 
\[
r_n=
\lambda^*_{r_n}(\xi_n) F'_{\xi_n}(\lambda^*_{r_n}(\xi_n))-
F_{\xi_n}(\lambda^*_{r_n}(\xi_n))+1\to 0, \quad\text{ as }\;n\to+\infty.
\]
which contradicts $r_n\geq\ul r$. This proves \eqref{lambda-star-lower-bound-final}.

The lower bound \eqref{lambda-star-lower-bound-final} yields 
the uniform Lipschitz continuity of $r\mapsto c_r^*(\xi)$ in~$[\ul r,+\infty)$. 
Indeed, take $r,s\ge \underline r$. Then for any $\xi\in\Sph$, one has
\begin{align*}
c_r^*(\xi)
=
\min_{\lambda\in(0,\Lambda(\xi)]\cap\R}
\frac{F_\xi(\lambda)-1+r}{\lambda}
\le
\frac{F_\xi(\lambda_s^*(\xi))-1+s}{\lambda_s^*(\xi)}+\frac{r-s}{\lambda_s^*(\xi)}
=c_s^*(\xi)+\frac{r-s}{\lambda_s^*(\xi)}.
\end{align*}
Using \eqref{lambda-star-lower-bound-final}, one obtains
\[
c_r^*(\xi)-c_s^*(\xi)\le \frac{|r-s|}{\underline\lambda}.
\]
Exchanging the roles of $r$ and $s$, one derives the Lipschitz continuity of 
$r\mapsto c_r^*(\xi)$ in~$[\ul r,+\infty)$.

At this point, 
the Lipschitz continuity of the map $r\mapsto \W_r$ with respect to Hausdorff convergence,
follows from Lemma \ref{lem:support-function} and Proposition \ref{pro:support-Hausdorff}.
\end{proof}

\subsection{Regularity in the reaction-driven region: Proof of Theorem \ref{thm:strict-convex}}
    We describe the local geometry of the asymptotic invasion boundary by means of the support-function parametrization stated in 
    Section \ref{parametrization}.  We begin with the local regularity on the region~$\mathcal R$, then on the whole $\mathcal R=\Sph$ when $0<r<\Upsilon_*$.

\begin{lemma}\label{lem:Q}
Let $J$ satisfy Assumption \ref{ass:conv-kernel}. For every $\xi\in\mathcal R$, the reverse Weingarten map
\[
Q_\xi:=\nabla_{\mathbb S}^{2} c^*(\xi)+c^*(\xi)I
\]
is positive definite on $T_\xi\Sph$.
\end{lemma}

\begin{proof}
Let $\xi\in\mathcal R$ and $v\in T_\xi\Sph$ be a unit tangent vector. Consider the unit-speed geodesic 
\[
\omega(t):=\xi\cos t+v\sin t.
\]
According to Lemma \ref{lem:minimizer}, for simplicity, we write $\lambda^*(t):=\lambda^*(\omega(t))$ and $c^*(t):=c^*(\omega(t))$. Since $\mc R$ is open and $\omega(t)\in\mathcal R$ for $t$ sufficiently small, the minimizer remains interior and satisfies
\begin{equation}\label{ths}
\lambda^*F'_{\omega}(\lambda^*)-F_{\omega}(\lambda^*)+1-r=0,
\end{equation}
such that
\[
c^*(t)=F'_{\omega}(\lambda^*)
=\int_{\mathbb R^N}(x\cdot\omega)J(x)e^{\lambda^*x\cdot\omega}dx.
\]

Recalling Lemma \ref{lem:continuous} we may
differentiate the critical equation \eqref{ths} with respect to $t$ to obtain
\begin{equation}\label{H2}
    \int_{\R^N} (x\cdot\omega) J(x) \left(e^{\lambda^*x\cdot\omega}\right)' dx = 0.
\end{equation}
Thus
\[
(c^*)'(t)
=
\int_{\mathbb R^N}(x\cdot\omega')J(x)e^{\lambda^*x\cdot\omega}dx.
\]
Differentiating again and using $\omega''=-\omega$, we obtain
\[
(c^*)''(t)+c^*(t)
=
\lambda^*\int_{\mathbb R^N}(x\cdot\omega')^2J(x)e^{\lambda^*x\cdot\omega}dx
+
(\lambda^*)'\int_{\mathbb R^N}(x\cdot\omega')(x\cdot\omega)J(x)e^{\lambda^*x\cdot\omega}dx.
\]
On the other hand, expanding the orthogonality relation \eqref{H2} gives
\[
(\lambda^*)'\int_{\mathbb R^N}(x\cdot\omega)^2J(x)e^{\lambda^*x\cdot\omega}dx
+
\lambda^*\int_{\mathbb R^N}(x\cdot\omega')(x\cdot\omega)J(x)e^{\lambda^*x\cdot\omega}dx
=0.
\]
Eliminating $(\lambda^*)'$ and evaluating at $t=0$, we have
\begin{align}\label{form}
\begin{split}
&\langle Q_\xi v,v\rangle
=(c^*)''(0)+c^*(0)\\
&=\lambda^*(\xi)\left[
\int_{\mathbb R^N}(x\cdot v)^2J(x)e^{\lambda^*(\xi)x\cdot\xi}dx
-
\frac{\left(\int_{\mathbb R^N}(x\cdot v)(x\cdot\xi)J(x)e^{\lambda^*(\xi)x\cdot\xi}dx\right)^2}
{\int_{\mathbb R^N}(x\cdot\xi)^2J(x)e^{\lambda^*(\xi)x\cdot\xi}dx}
\right].
\end{split}
\end{align}
Since the functions $x\cdot v$ and $x\cdot \xi$ are linearly independent, the strict Cauchy--Schwarz inequality and  \eqref{nearzero} imply that $\langle Q_\xi v,v\rangle>0$ for all unit tangent vector $v\in T_\xi\Sph$.\qedhere
\end{proof}

\begin{proof}[Proof of Theorem \ref{thm:strict-convex}]

We follow the support-function parametrization recalled in
Section \ref{parametrization}. By Lemma \ref{lem:support-function} and Lemma \ref{lem:continuous}, we see that $h_{\W_r}(\xi)= c^*(\xi)\in C^\infty(\mathcal R)$. Hence for any $\xi\in\mc R$, there exists a unique $X(\xi)\in\partial\W_r$ such that $X(\xi)\cdot\xi=c^*(\xi)$. 

The support point $X(\xi)$ is a $C^\infty$ reverse Gauss map with the form
\[
X(\xi)=\nabla_{\mathbb S}c^*(\xi)+c^*(\xi)\xi,\qquad \xi\in\mathcal R.
\]
Its differential at $\xi$, restricted to $T_\xi\Sph$, is given by the reverse Weingarten map
\[
Q_\xi:=\nabla_{\mathbb S}^{2} c^*(\xi)+c^*(\xi)I,\qquad \xi\in\mathcal R.
\]
By Lemma \ref{lem:Q}, the curvature-radius operator $Q_\xi$ is positive definite. Since $c^*\in C^\infty(\mathcal R)$ and $\mc R$ is open, then $X(\xi)$ is a locally $C^{\infty}$ diffeomorphism. Therefore, the boundary portion $X(\mc R)$ is locally a strictly convex $C^\infty$ submanifold. Moreover, the Weingarten map $W_{x}=Q_\xi^{-1}$ is positive definite, so all the principal curvatures at $X(\xi)$ are finite and positive.

Finally, when $0<r<\Upsilon_*$, then $\mathcal R=\Sph$. Hence $c^*\in C^\infty(\Sph)$, and the above argument applies to every direction $\xi\in\Sph$. It follows that $\W_r$ is strictly convex and the whole boundary $\partial\W_r$ is of class $C^\infty$ with finite positive principal curvatures.\qedhere
\end{proof}

\subsection{Non-conformity to the limit objects: Proof of Theorem \ref{thm:non-gauge-ball}}

The strong- and weak-reaction regimes exhibit two distinct canonical geometries for norm-convolution kernels $J=K(\|\.\|)$. However, at finite-reaction regime, the asymptotic invasion shape may not  coincide with one of these two limiting objects, unless $\|\.\|$ is quadratic.

\begin{proof}[Proof of Theorem \ref{thm:non-gauge-ball}]
We begin with three elementary observations. First, by Lemma \ref{lem:support-function}, $\W_r$ is a convex body for any $0<r<+\infty$, hence it is nondegenerate. 
Second, the families of closed geodesic balls and of closed ellipsoids are closed with respect to 
the Hausdorff distance. Third, both families are invariant under translations and positive dilations.

\medskip\noindent
$(1)$ By Theorem \ref{thm:con_0}, one has
\[
\frac{1}{\sqrt r}\left(\W_r-\{\mathbf v\}\right)\longrightarrow \mc C
\qquad\text{as }r\to0^+,
\]
where $\mc C$ is a nondegenerate closed ellipsoid. 
If $\mc C$ were a closed geodesic ball, then it would force $\|\.\|$ to be an elliptic norm. This contradicts the assumption, hence $\mc C$ cannot be a closed geodesic ball. By the closedness, it follows that $\left(\W_r-\{\mathbf v\}\right)/\sqrt r$ is not a closed geodesic ball for all sufficiently small $r>0$. That is, $\W_r$ itself cannot be a closed geodesic ball for all sufficiently small $r>0$.

\medskip\noindent
$(2)$ By Theorem \ref{thm:gauge_infty}, there exists a positive rescaling factor $\varphi(r)$ and $R>0$ such that
\[
\varphi(r)\W_r \longrightarrow B_{\|\.\|}(0,R)
\qquad\text{as }r\to+\infty.
\]
Since $\|\.\|$ is not an elliptic norm, $\overline{B_{\|\.\|}(0,R)}$ is not a closed ellipsoid. By the closedness, it follows that $\varphi(r)\W_r$ is not a closed ellipsoid for all sufficiently large $r>0$. Then $\W_r$ itself is not a closed ellipsoid for all sufficiently large $r>0$.

\medskip\noindent
$(3)$ Consider the two subsets of $(0,+\infty)$:
\[
\mathcal O_{\rm ell}:=\{r>0:\W_r \text{ is not a closed ellipsoid}\},
\]
\[
\mathcal O_{\rm geo}:=\{r>0:\W_r \text{ is not a closed geodesic ball}\}.
\]
By Theorem \ref{thm:W_r}, the map $r\mapsto \W_r$ is continuous. Due to the closedness, 
$\mathcal O_{\rm ell}$ and $\mathcal O_{\rm geo}$ are open subsets of $(0,+\infty)$.
By parts $(1)$ and $(2)$, both sets are nonempty. Moreover, no set can be simultaneously a closed ellipsoid and a closed geodesic ball, because that would again force $\|\.\|$ to be an elliptic norm. Hence $\mathcal O_{\rm ell}\cup \mathcal O_{\rm geo}=(0,+\infty)$. Since $(0,+\infty)$ connected, the sets $\mathcal O_{\rm ell}$ and $\mathcal O_{\rm geo}$ must intersect. Namely, there exists $r>0$ such that $\W_r$ is neither a closed ellipsoid nor a closed geodesic ball.\qedhere
\end{proof}

\subsection{Non-conformity to the \texorpdfstring{$\ell_p$}{lp}-ball: Proof of Theorem \ref{thm:not-p-ball}}

We finally consider the class of $\ell_p$-norm-convolution kernels $J=K(\|\cdot\|_p)$, which provides a canonical family of negative examples to finite-reaction geometric conformity. For convenience, we record the basic geometric facts for the $\ell_p$-metric. Let $\rho=\|\cdot\|_p$ with $p\in[1,+\infty]$, then its polar gauge, as stated after Assumption \ref{ass:conv-gauge-kernel}, is given by
\[
\rho^\circ=\max_{\|x\|_p\le1}x\cdot z=\|z\|_{p'},\qquad z\in\mathbb R^N,
\]
where $p'\in[1,+\infty]$ denotes the conjugate exponent of $p$, defined by $\frac1p+\frac1{p'}=1$
with the usual convention $\frac1{+\infty}=0$. Consequently, for every $R>0$, the support function of  $\overline{B_p(0,R)}$ is
\[
h_{\overline{B_p(0,R)}}(z)=R\|z\|_{p'},
\qquad z\in\mathbb R^N.
\]

Since the kernel geometry is prescribed by the $\ell_p$-norm, the asymptotic invasion shape $\W_r$ has the same discrete symmetries as the $\ell_p$-norm. 
Our goal is to show that, nevertheless, $\W_r$ does not just reproduce the geometry of the kernel, that is, 
it does not coincide with a closed $\ell_p$-ball,
unless of course $p=2$. 
Recall that, according to Lemma \ref{lem:support-function}, the support function of
$\W$ coincides with $c^*$ (extended to $\R^N$ by 1-homogeneity). Since the support function uniquely determines a convex body,
one has that
\Fi{W=ball}
\W=\overline{B_p(0,R)} \quad\iff\quad c^*(\xi)\equiv R\|\xi\|_{p'}
\text{ \ \ for all }\;\xi\in\Sph.
\Ff

\refstepcounter{subsubsection}
\subsubsection*{\thesubsubsection\quad The reaction-driven case: incompatibility with the axis geometry}

We first rule out the possibility that $\W_r$ is a closed $\ell_p$-ball when the directions of the canonical basis 
$(e_1,\dots,e_N)$ lie in the open set $\mathcal R$.

\begin{lemma}\label{lem:nopball}
Let $N\ge2$ and let $J=K(\|\cdot\|_p)$ satisfy Assumption \ref{ass:conv-kernel}. Assume that $p\neq2$ and $e_1\in\mathcal R$. Then $\W_r$ is not a closed $\ell_p$-ball for every finite $r>0$.
\end{lemma}

\begin{proof}
Since $e_1\in\mathcal R$, Theorem \ref{thm:strict-convex} yields a unique point $X(e_1)\in\partial\W_r$ such that $X(e_1)\cdot e_1=c^*(e_1)$ and $\partial\W_r$ is of class $C^\infty$ with finite positive principal curvatures near $X(e_1)$. In particular, the invariance of $\W_r$ by coordinate reflections 
implies that $X(e_1)=c^*(e_1)e_1$.

Assume by contradiction that $\W_r=\overline{B_p(0,R)}$ for some $r>0$ and $R>0$, then $
c^*(\xi)=R\|\xi\|_{p'}$ so that $X(e_1)=Re_1$. We compare the local geometry of  $\partial B_p(0,R)$ near $Re_1$, 
summarized in Table~\ref{Table2}, with the above intrinsic properties of $\partial\W_r$. If $1\leq p<2$, then $\partial B_p(0,R)$ is not locally of class $C^\infty$ near $Re_1$, and all principal radii of curvature $r_1=\dots=r_{N-1}=0$ at $e_1$. If $2<p\leq+\infty$, then all the principal curvatures $k_1=\dots=k_{N-1}=0$ at $Re_1$. In all cases $p\neq2$, we obtain a contradiction. Therefore, for any $r>0$, $\W_r$ cannot be a closed $\ell_p$-ball.\qedhere

\begin{table}[htpb]
\centering
\renewcommand{\arraystretch}{1.3} 
\begin{tabular}{|c|c|c|c|}
\hline
$p$&Local regularity &$k_i(Re_1)$ &$r_i(e_1)$\\ \hline
$p=1$&$C^0$&undefined &0\\ \hline
$1<p<2$&$C^{1}$&$+\infty$&$0$\\ \hline
$p=2$&$C^\infty$&$R^{-1}$&$R$\\ \hline
$2<p<+\infty$,\;{$p\notin 2\N$}&$C^{\lceil p\rceil-1}$&0&$+\infty$\\ \hline
$2<p<+\infty$,\;{$p\in 2\N$}&$C^{\infty}$&0&$+\infty$\\ \hline
$p=+\infty$&$C^\infty$&0&undefined\\ \hline
\end{tabular}
\caption{Local regularity of $\partial B_p(0,R)$ near $Re_1$.}
\label{Table2}
\end{table}
\end{proof}

\refstepcounter{subsubsection}
\subsubsection*{\thesubsubsection\quad The tail-constrained case: a moment obstruction to local constancy}

We next treat the situation in which the directions of the canonical basis 
$(e_1,\dots,e_N)$ lie in the interior of the closed set $\mathcal T$.

\begin{lemma}\label{lem:e_1}
Let $N\ge2$ and let $J=K(\|\cdot\|_p)$ satisfy Assumption \ref{ass:conv-kernel}. Assume that $p\neq2$ and  $e_1\in\inter(\mathcal T)$. Then $\W_r$ is not a closed $\ell_p$-ball for every finite $r>0$.
\end{lemma}

\begin{proof}
Since $e_1\in\inter(\mathcal T)$, there exists an open
neighbourhood $U(e_1)\subset\mathcal T$. By Lemma \ref{lem:minimizer}, Lemma \ref{lem:endpoint-zero-one}, and using the 
polar gauge identity $\rho^\circ=\|\.\|_{p'}$, we get
\[
\lambda^*(\xi)=\Lambda(\xi)=\frac{R_\varphi}{\|\xi\|_{p'}}\qquad\text{for all }\xi\in U(e_1).
\]
Assume by contradiction that $\W_r=\overline{B_p(0,R)}$ for some $r>0$ and $R>0$.
Then, on the one hand, \eqref{W=ball} yields
$c^*(\xi)=R\|\xi\|_{p'}$ for all $\xi\in\Sph$. On the other hand, for every $\xi\in U(e_1)$, it holds
\[
c^*(\xi)
=
\frac{1}{\Lambda(\xi)}
\left(\int_{\mathbb R^N}K(\|x\|_p)e^{\Lambda(\xi)x\cdot\xi}dx-1+r\right).
\]
We thus obtain
\[
\int_{\R^N}K(\|x\|_p)e^{\frac{R_\varphi x\cdot\xi}{\|\xi\|_{p'}}}dx
=R_\varphi R+1-r
\qquad \text{for all } \xi\in U(e_1).
\]
Notice that the map $\xi\mapsto\xi/\|\xi\|_{p'}$ is a homeomorphism from $\Sph$ onto $\Sph_{p'}$,  hence there exists an open neighborhood $V(e_1)$ of $e_1$ in $\Sph_{p'}$ such that
\[
\mathcal N(\omega):=\int_{\R^N}K(\|x\|_p)e^{R_\varphi x\cdot\omega}dx\equiv\text{const.}\qquad\text{for all }\omega\in V(e_1).
\]

Since $K(\|\cdot\|_p)$ is even, the series expansion of $e^t$ yields    
\begin{align*}
\mathcal N(\omega)=1+\sum_{k=1}^{+\infty}\frac{R_\varphi^{2k}}{(2k)!}M_{2k}(\omega),
\end{align*}
where $M_{2k}$ is the $2k$-order moment function of $J$ defined by
\[
M_{2k}(\omega):=\int_{\R^N}(x\cdot \omega)^{2k}K(\|x\|_p)dx.
\]

The extrema of the $M_{2k}(\omega)$ are provided by Lemma \ref{lem:extremizers} in the Appendix.
It follows that, there exists $\omega_{0}\in V(e_1)$ such that for any $k\ge1$,
one has
\[
\begin{cases}
M_{2k}(\omega_{0})>M_{2k}(e_1), &\text{if }\;1\le p<2,\\[4pt]
M_{2k}(\omega_{0})<M_{2k}(e_1), &\text{if }\;2<p\le+\infty,
\end{cases}
\]
and therefore
\[
\begin{cases}
\mathcal N(\omega_{0})>\mathcal N(e_1), &\text{if }\;1\le p<2,\\[4pt]
\mathcal N(\omega_{0})<\mathcal N(e_1), &\text{if }\;2<p\le+\infty.
\end{cases}
\]
In the case $p\neq2$, this contradicts the fact that $\mathcal N$ is constant on $V(e_1)$. Therefore $\W_r$ cannot be a closed $\ell_p$-ball for any $r>0$.\qedhere
\end{proof}

\refstepcounter{subsubsection}
\subsubsection*{\thesubsubsection\quad The phase boundary case: nondegenerate curvature}

We finally deal with the case where the directions of the canonical basis $(e_1,\dots,e_N)$ belong to  $\partial\mathcal T$.

\begin{lemma}\label{lem:boundary-axis}
Let $N\ge2$ and let $J=K(\|\cdot\|_p)$ satisfy Assumption \ref{ass:conv-kernel}. Assume that $1\le p<2$ and $e_1\in\partial\mathcal T$. Then $\W_r$ is not a closed $\ell_p$-ball for every finite $r>0$.
\end{lemma}

\begin{proof}
Since $e_1\in\partial\mathcal T$, there exists a sequence $(\xi_n)_{n\in\N}$ in $\mathcal R$ (note that, in the present case, Lemma \ref{lem:locating} prevents $\mathcal R$ to be empty) such that $\xi_n\to e_1$ as $n\to+\infty$. For each large $n$, let $v_n\in T_{\xi_n}\Sph$ be the normalization of the orthogonal projection of $e_2$ onto $T_{\xi_n}\Sph$, namely
\[
    v_n:=
    \frac{e_2-(e_2\cdot\xi_n)\xi_n}
    {|e_2-(e_2\cdot\xi_n)\xi_n|}.
\]
Then $v_n\to e_2$. Also, at every $\xi_n\in\mathcal R$, it follows from \eqref{form} that the reverse second fundamental form is recast
\[
\langle Q_{\xi_n}v_n,v_n\rangle
=\lambda^*(\xi_n)\min_{s\in\R}\int_{\R^N}\left(x\cdot v_n-sx\cdot\xi_n\right)^2K(\|x\|_p)e^{\lambda^*(\xi_n)x\cdot\xi_n}dx.
\]

Fix $T>0$, and define 
\[
\begin{aligned}
A_n(T)
&:=
\int_{B(0,T)}
(x\cdot v_n)^2K(\|x\|_p)e^{\lambda^*(\xi_n) x\cdot\xi_n}dx,\\
B_n(T)
&:=
\int_{B(0,T)}
(x\cdot v_n)(x\cdot\xi_n)
K(\|x\|_p)e^{\lambda^*(\xi_n) x\cdot\xi_n}dx,\\
C_n(T)
&:=
\int_{B(0,T)}
(x\cdot\xi_n)^2K(\|x\|_p)e^{\lambda^*(\xi_n) x\cdot\xi_n}dx.
\end{aligned}
\]
We have $C_n(T)>0$ by \eqref{nearzero}. Then we have
\[
\begin{aligned}
\langle Q_{\xi_n}v_n,v_n\rangle
&\ge
\lambda^*(\xi_n)\min_{s\in\R}
\int_{B(0,T)}
\left(x\cdot v_n-sx\cdot\xi_n\right)^2K(\|x\|_p)e^{\lambda^*(\xi_n)x\cdot\xi_n}dx\\
&=
\lambda^*(\xi_n)\left(A_n(T)-\frac{B_n^2(T)}{C_n(T)}\right).
\end{aligned}
\]
By Lemma \ref{lem:continuous}, the sequence 
$(\lambda^*(\xi_n))_{n\in\N}$ converges to $\Lambda(e_1)<+\infty$.
Then, the
dominated convergence theorem yields
\[
\begin{aligned}
\lim_{n\to+\infty} A_n(T)
&=\int_{B(0,T)}x_2^2K(\|x\|_p)e^{\Lambda(e_1)x_1}dx>0,\\
\lim_{n\to+\infty} B_n(T)& =\int_{B(0,T)}x_1x_2K(\|x\|_p)e^{\Lambda(e_1)x_1}dx=0,\\
\lim_{n\to+\infty} C_n(T)& =\int_{B(0,T)}x_1^2K(\|x\|_p)e^{\Lambda(e_1)x_1}dx>0.
\end{aligned}
\]
Consequently, for every $T>0$,
\[
\liminf_{n\to+\infty}
\langle Q_{\xi_n}v_n,v_n\rangle
\ge\Lambda(e_1)\int_{B(0,T)}x_2^2K(\|x\|_p)e^{\Lambda(e_1)x_1}dx.
\]
Sending $T\to+\infty$ and using the monotone convergence theorem, we conclude that
\begin{align}\label{R-side}
    \liminf_{n\to+\infty}
    \langle Q_{\xi_n}v_n,v_n\rangle\ge\Lambda(e_1) \int_{\R^N} x_2^2K(\|x\|_p) e^{\Lambda(e_1) x_1} dx > 0.
\end{align}

Let us show that \eqref{R-side} is inconsistent with the curvature property of an $\ell_p$-ball
for $1\leq p<2$. Assume by contradiction 
that $\W_r=\overline{B_p(0,R)}$ for some $r>0$ and $R>0$. Then
the quantity $\langle Q_{e_1}e_2,e_2\rangle$ coincides with the principal radius of curvature of $\partial B_p(0,R)$ at $e_1$, hence, according to Table \ref{Table2}, the reverse second fundamental form $\langle Q_{\xi_n}v_n,v_n\rangle$ satisfies
\[
\lim_{n\to+\infty}\langle Q_{\xi_n}v_n,v_n\rangle=\langle Q_{e_1}e_2,e_2\rangle=0\qquad\text{for }1\le p<2.
\]
This contradicts \eqref{R-side}, thus $\W_r$ cannot be a closed $\ell_p$-ball for any $r>0$.
\end{proof}

\begin{proof}[Proof of Theorem \ref{thm:not-p-ball}]
We distinguish the position of $e_1$ with respect to the open set $\mathcal R$ and the closed set $\mathcal T$. 

\begin{enumerate}[$(1)$]
\item If $e_1\in\mathcal R$, then we apply Lemma \ref{lem:nopball}.
\item If $e_1\in\inter(\mathcal T)$, then we apply Lemma \ref{lem:e_1}.
\item If $e_1\in\partial\mathcal T$, then in particular $\Upsilon(e_1)\leq r$, 
which, in the case $p>2$, implies $\mathcal T=\Sph$ by Lemma \ref{lem:locating}.
Therefore, we are left with the case $1\le p<2$, where we can apply Lemma~\ref{lem:boundary-axis}.
\end{enumerate}
As a result, in any case, $\W_r$ is not a closed $\ell_p$-ball for any $r>0$. The theorem is proved.\qedhere
\end{proof}

\appendix

\section{Uniform Laplace estimate}
\begin{lemma}
\label{lem:laplace}
Let $a>1$, $a'=a/(a-1)$, $b>0$, $R\ge0$ and $0<m<M<+\infty$. Then
\[
\lim_{\lambda\to+\infty}
\sup_{\mu\in[m,M]}
\left|
\frac1{\lambda^a}
\ln
\int_R^{+\infty}
e^{\lambda \mu s-bs^{a'}}s^{N-1}ds
-
\frac{\mu^a}{a(a'b)^{a-1}}
\right|
=0.
\]
\end{lemma}

\begin{proof}
Let $\Psi_\mu(t):=\mu t-bt^{a'}$, $t\ge0$.
With the change of variables $s=\lambda^{a-1}t$, we get
\[
\begin{aligned}
\int_R^{+\infty}
e^{\lambda\mu s-b s^{a'}}s^{N-1}ds
&=
\lambda^{N(a-1)}
\int_{R/\lambda^{a-1}}^{+\infty}
e^{\lambda^a\Psi_\mu(t)}t^{N-1}dt.
\end{aligned}
\]
The prefactor $\lambda^{N(a-1)}$ contributes $\ln\lambda/\lambda^a\to0$ as $\lambda\to+\infty$, and is negligible on the scale $\lambda^a$. 

Denote the maximum
\[
\Psi_\mu^*:=\max_{t\ge0}\Psi_\mu(t)=\Psi_\mu(t^*_\mu)=\frac{\mu^a}{a(a'b)^{a-1}}.
\]
For $\mu\in[m,M]$ and large $\lambda$, the maximizer 
\[
t^*_\mu=\left(\frac{\mu}{ba'}\right)^{a-1}\in[t_m,t_M]\subset(R/\lambda^{a-1},+\infty)
\]
for some constants $t_m,t_M$ independent of $\mu$. 

Since $\Psi_\mu(t)\le Mt-b t^{a'}$, there exists $t_0>1$ such that 
\[ 
\Psi_\mu(t)\le -t\qquad\text{for all }t\ge t_0\text{ and }\mu\in[m,M]. 
\]
Hence
\[
\int_{R/\lambda^{a-1}}^{+\infty}
e^{\lambda^a\Psi_\mu(t)}t^{N-1}dt
\le
\int_0^{t_0}e^{\lambda^a\Psi_\mu(t)}t^{N-1}dt
+
\int_{t_0}^{+\infty}e^{-\lambda^a t}t^{N-1}dt 
\le
C_{t_0} e^{\lambda^a \Psi_\mu^*}.
\]
Therefore
\[
\limsup_{\lambda\to+\infty}
\sup_{\mu\in[m,M]}
\left(
\frac1{\lambda^a}
\ln
\int_{R/\lambda^{a-1}}^{+\infty}
e^{\lambda^a\Psi_\mu(t)}t^{N-1}dt
-\Psi_\mu^*
\right)
\le0.
\]

For any $\varepsilon>0$, there exists $\delta\in(0,t_m/2)$ such that
\[
\Psi_\mu(t)\ge \Psi_\mu^*-\varepsilon\qquad\text{for all }|t-t^*_\mu|\le\delta\text{ and }\mu\in[m,M].
\]
For sufficiently large $\lambda$, 
\[
\int_{R/\lambda^{a-1}}^{+\infty}
e^{\lambda^a\Psi_\mu(t)}t^{N-1}dt
\ge
\int_{t^*_\mu-\delta}^{t^*_\mu+\delta}e^{\lambda^a\Psi_\mu(t)}t^{N-1}dt
\ge
C_\delta e^{\lambda^a(\Psi_\mu^*-\varepsilon)}.
\]
Therefore
\[
\liminf_{\lambda\to+\infty}
\inf_{\mu\in[m,M]}
\left(
\frac1{\lambda^a}
\ln
\int_{R/\lambda^{a-1}}^{+\infty}
e^{\lambda^a\Psi_\mu(t)}t^{N-1}dt
-\Psi_\mu^*
\right)
\ge -\varepsilon.
\]
Letting $\varepsilon\to0^+$, we obtain the matching lower bound.

Combining the upper and lower bounds gives
\[
\lim_{\lambda\to+\infty}
\sup_{\mu\in[m,M]}
\left|
\frac1{\lambda^a}
\ln
\int_{R/\lambda^{a-1}}^{+\infty}
e^{\lambda^a\Psi_\mu(t)}t^{N-1}dt
-\Psi_\mu^*
\right|
=0.
\]
The same limit holds for the original integral.\qedhere
\end{proof}

\section{Extremal directions for \texorpdfstring{$\ell_p$}{}-norm-convolution kernels}

We consider here an $\ell_p$-norm-convolution kernel, and
we establish the location of the extrema for the even moment functions 
and deduce that for the threshold function $\Upsilon$.
\begin{lemma}\label{lem:extremizers}
Let $J=K(\|\cdot\|_p)$ satisfy Assumption \ref{ass:conv-kernel} with $1\le p\le+\infty$. For some integer $k\ge1$, define the $2k$-order moment function
\[
M_{2k}(z):=\int_{\R^N}(x\cdot z)^{2k}K(\|x\|_p)dx,\qquad z\in\R^N.
\]
Then the set of all global minimizers of $M_{2k}(z)$ on $\Sph_{p'}$ is 
\[
Z_*=
\begin{cases}
\left\{\pm e_1,\dots,\pm e_N\right\}, & \text{if }\;1\le p<2,\\[4pt]
\Sph, &  \text{if }\;p=2,\\[4pt]
\big\{\big(\pm N^{-1/p'},\dots,\pm N^{-1/p'}\big)\big\}, &  \text{if }\;2<p\le+\infty,
\end{cases}
\]
while the set of all global maximizers of $M_{2k}(z)$ on $\Sph_{p'}$ is
\[
Z^*=
\begin{cases}
\big\{\big(\pm N^{-1/p'},\dots,\pm N^{-1/p'}\big)\big\}, &  \text{if }\;1\le p<2,\\[4pt]
\Sph, &  \text{if }\;p=2,\\[4pt]
\left\{\pm e_1,\dots,\pm e_N\right\}, &  \text{if }\;2<p\le+\infty,
\end{cases}
\]
where $(e_1,\dots,e_N)$ is the canonical basis of $\mathbb{R}^N$ and $p'$ is the conjugate exponent of $p$, satisfying $1/p+1/p'=1$ with the convention $1/p'=0$ if $p=1$.
\end{lemma}

\begin{proof}
The function $M_{2k}$ is finite and strictly convex by the assumptions \eqref{lambda0} and \eqref{nearzero}.

When $p=1$, let $z\in\Sph_\infty$. Without loss of generality we write $z=(1,z')$ with 
$z'\in\R^{N-1}$ and $\|z'\|_\infty\le1$. Then strict convexity and reflection symmetry of $M_{2k}$ imply
\[
M_{2k}(e_1)\le\frac12\left(M_{2k}((1,z'))+M_{2k}((1,-z'))\right)=M_{2k}(z),
\]
with equality only for $z'=0$, i.e. $z=e_1$. Hence the minimizers of $M_{2k}$ on $\Sph_\infty$ are the directions of the canonical basis: $z_*=\pm e_i$, $i=1,\dots,N$. On the other hand, a strictly convex function attains its maximum on a compact convex polytope (only) at extreme points. Therefore the maximizers of the strictly convex function $M_{2k}$ on the cube $\Sph_\infty$ are $z^*=(\pm1,\dots,\pm1)$.

When $p=+\infty$, the maximizers of $M_{2k}$ on $\Sph_1$ are $z^*=\pm e_i$, $i=1,\dots,N$. By the reflection symmetry of $M_{2k}$, it suffices to work on the simplex
\[
\mathcal{Z}
:=
\left\{
z\in[0,+\infty)^N,\ \sum_{i=1}^N z_i=1
\right\}.
\]
Averaging all coordinate permutations gives the barycenter $\overline z=(1/N,\dots,1/N)$. Permutation invariance and strict convexity imply $
M_{2k}(\overline z)\le M_{2k}(z)$, with equality only when $z=\overline z$. The minimizers on $\Sph_1$ are therefore $z_*=(\pm1/N,\dots,\pm1/N)$.

When $1<p<+\infty$, let us define a function
\[
N_{2k}(z):=\int_{\R^N}(x\cdot z)^{2k}e^{-\|x\|^p_p}dx,\qquad z\in\R^N.
\]
Notice that
\begin{align*}
M_{2k}(z)
&=(N+2k)\left(\int_{\|x\|_p\le1}(x\cdot z)^{2k}dx\right)\int_0^{+\infty}K(r)r^{N+2k-1}dr\\
&=\frac{\int_0^{+\infty}K(r)r^{N+2k-1}dr}{\int_0^{+\infty}e^{-r^p}r^{N+2k-1}dr}N_{2k}(z),
\end{align*}
hence this homogeneity, together with assumptions \eqref{lambda0} and  \eqref{nearzero},  implies that $M_{2k}$ and $N_{2k}$ have the same extremizers.

For $z\in\Sph_{p'}$, set $y_i=|z_i|^{p'}$, $i=1,\dots,N$. Then $y$ belongs to the simplex $\mathcal{Z}$. Hence $N_{2k}$ can be regarded as a symmetric function of $y\in\mathcal Z$, namely
\[
\widetilde N_{2k}(y):=
\int_{\R^N}\left(\sum_{i=1}^N y_i^\alpha x_i \right)^{2k}e^{-\|x\|^p_p}dx,
\qquad \alpha:=\frac1{p'}.
\]
For $x,y\in\mathcal Z$, let $x^\#$ and $y^\#$ denote their decreasing rearrangements. We write $x\prec y$ ($x$ is majorized by $y$ on $\mathcal{Z}$) if
\[
\sum_{i=1}^m x_i^\#
\le
\sum_{i=1}^m y_i^\#,
\qquad m=1,\dots,N-1.
\]
Let us recall the definition \cite[Section 3, Theorem A.1]{MAO} that $\widetilde N_{2k}$ is called \emph{strictly Schur-convex} (\emph{strictly Schur-concave}) on $\mathcal{Z}$ if
\[
    x\prec y,\qquad x^\#\ne y^\#\qquad\text{on }\mathcal{Z}\quad\Longrightarrow\quad \widetilde N_{2k}(x)< (>) \widetilde N_{2k}(y).
\]
We will claim that
\[
\widetilde N_{2k} \text{\, is }
\begin{cases}
\text{strictly Schur-concave on }\mathcal Z, & \text{if }\;1<p<2,\\[4pt]
\text{constant on }\mathcal Z, & \text{if }\;p=2,\\[4pt]
\text{strictly Schur-convex on }\mathcal Z, & \text{if }\;2<p<+\infty.
\end{cases}
\]

We verify this by the Schur--Ostrowski criterion \cite[Section 3, Theorem A.4]{MAO}, and it suffices to determine the sign of
\[
(y_i-y_j)\left(\frac{\partial \widetilde N_{2k}}{\partial y_i}-\frac{\partial \widetilde N_{2k}}{\partial y_j}\right),\qquad i\ne j,\ y_i\ne y_j.
\]
Without loss of generality, consider $i=1$, $j=2$, and assume $y_1>y_2>0$. Let $x=(x_1,x_2,x')$ and define
\[
F(s):=
\begin{cases}
\displaystyle\int_{\mathbb R^{N-2}}\left(s+\sum_{i=3}^N y_i^\alpha x_i\right)^{2k-1}\exp\left(-\sum_{i=3}^N|x_i|^p\right)dx', &N\ge3,\\[4pt]
s^{2k-1}, & N=2.
\end{cases}
\]
The function $F$ is odd and $F(s)>0$ for $s>0$. Differentiation yields
\[
\frac{\partial \widetilde N_{2k}}{\partial y_1}-\frac{\partial \widetilde N_{2k}}{\partial y_2}=2k\alpha\int_{\mathbb R^2}\left(y_1^{\alpha-1}x_1-y_2^{\alpha-1}x_2\right)F\left(y_1^\alpha x_1+y_2^\alpha x_2\right)e^{-|x_1|^p-|x_2|^p}dx_1dx_2.
\]
Now we take $s=y_1^\alpha x_1+y_2^\alpha x_2$ and $t=y_1^{\alpha-1}x_1-y_2^{\alpha-1}x_2$,  then define
\[
G(s,t):=\frac{y_1|s+y_2 t|^p+y_2|s-y_1 t|^p}{(y_1+y_2)^p},
\]
we obtain
\begin{align*}
\frac{\partial \widetilde N_{2k}}{\partial y_1}-\frac{\partial \widetilde N_{2k}}{\partial y_2}&=\frac{2k\alpha(y_1y_2)^{1/p}}{y_1+y_2}\int_{\mathbb R^2}tF(s)e^{-G(s,t)}dsdt\\
&=\frac{4k\alpha(y_1y_2)^{1/p}}{y_1+y_2}\int_0^{+\infty}\int_0^{+\infty}tF(s)\left(e^{-G(s,t)}-e^{-G(s,-t)}\right)dtds.
\end{align*}
For $s>0$, we define $H_s(u):=|s+u|^p-|s-u|^p$, $u>0$. Since the map $u\mapsto H_s(u)/u$ is strictly increasing for $p>2$ and strictly decreasing for $p<2$, so for $y_1>y_2>0$ and all $s,t>0$,
\[
G(s,t)-G(s,-t)
 =\frac{ty_1y_2}{(y_1+y_2)^p}
 \left(
 \frac{H_s(ty_2)}{ty_2}
 -
 \frac{H_s(ty_1)}{ty_1}
 \right)
\begin{cases}
>0, & \text{if }\;1<p<2,\\[4pt]
=0, & \text{if }\;p=2,\\[4pt]
<0, & \text{if }\;2<p<+\infty.
\end{cases}
\]
It follows that
\[
(y_1-y_2)\left(\frac{\partial \widetilde N_{2k}}{\partial y_1}-\frac{\partial \widetilde N_{2k}}{\partial y_2}\right)
\begin{cases}
<0, & \text{if }\;1<p<2,\\[4pt]
=0, & \text{if }\;p=2,\\[4pt]
>0, & \text{if }\;2<p<+\infty.
\end{cases}
\]
The sign condition above implies that $\widetilde N_{2k}$ is strictly Schur-concave for $1<p<2$ and strictly Schur-convex for $2<p<+\infty$. 

We now determine the minimizers of $N_{2k}$ ($M_{2k}$) on $\mathcal Z$. For every $y\in\mathcal Z$,
\[
    \left(\frac1N,\dots,\frac1N\right)\prec y\prec e_1.
\]

If $1<p<2$, the strict Schur-concavity implies that $\widetilde N_{2k}$ attains its minimum (only) at the vertices $e_1,\ldots,e_N$ of $\mathcal Z$. Thus the minimizers of $N_{2k}$ on $\Sph_{p'}$ are $z_*=\pm e_i$, $i=1,\dots,N$. 

If $2<p<+\infty$, the strict Schur-convexity implies that $\widetilde N_{2k}$ attains its minimum (only) at $(1/N,\dots, 1/N)$. Therefore the minimizers of $N_{2k}$ on $\Sph_{p'}$ are $z_*=(\pm N^{-1/p'},\dots,\pm N^{-1/p'})$.

If $p=2$, the rotational invariance implies that $\widetilde N_{2k}$ is constant on $\mathcal Z$. Hence every point on $\Sph$ is the minimizer of $N_{2k}$. 

The statement for $z^*$ follows by reversing the Schur ordering. The lemma is concluded.\qedhere
\end{proof}

\begin{lemma}\label{lem:locating}
Let $J=K(\|\cdot\|_p)$ satisfy Assumption \ref{ass:conv-kernel}. Assume that $0<\Upsilon_*<+\infty$. Then $\Upsilon_*$ is attained only on the set
\[
\begin{cases}
\left\{\pm e_1,\dots,\pm e_N\right\}, & \text{if }\;1\le p<2,\\[4pt]
\Sph, &  \text{if }\;p=2,\\[4pt]
\big\{\big(\pm N^{-1/2},\dots,\pm N^{-1/2}\big)\big\}, &  \text{if }\;2<p\le+\infty,
\end{cases}
\]
while $\Upsilon^*$ is attained on the set (only on the set if $\Upsilon^*<+\infty$)
\[
\begin{cases}
\big\{\big(\pm N^{-1/2},\dots,\pm N^{-1/2}\big)\big\}, &  \text{if }\;1\le p<2,\\[4pt]
\Sph, &  \text{if }\;p=2,\\[4pt]
\left\{\pm e_1,\dots,\pm e_N\right\}, &  \text{if }\;2<p\le+\infty,
\end{cases}
\]
\end{lemma}

\begin{proof}
By the assumption $\Upsilon_*<+\infty$, Lemma \ref{lem:endpoint-zero-one} yields $\Lambda(\xi)=R_\varphi/\|\xi\|_{p'}$ for all $\xi\in\Sph$. For $\xi\in\Sph$, we call 
$\omega_\xi:=\xi/\|\xi\|_{p'}\in \Sph_{p'}$ and, changing 
$\lambda$ into $s=\lambda\|\xi\|_{p'}$, we get
\begin{align*}
\Upsilon(\xi)
&=\lim_{\lambda\to\Lambda(\xi)^-}\int_{\R^N}\left(\lambda x\cdot\xi-1\right)K(\|x\|_p)e^{\lambda x\cdot\xi}dx+1\\
&=\lim_{s\to R_\varphi^-}\int_{\R^N}\left(sx\cdot\omega_\xi-1\right)K(\|x\|_p)e^{sx\cdot\omega_\xi}dx+1=:\lim_{s\to R_\varphi^-}\Upsilon_s(\omega_\xi).
\end{align*}
Since $K(\|\cdot\|_p)$ is even, we use the series expansion
\[
(t-1)e^t=-1+\sum_{k=2}^{+\infty}\frac{k-1}{k!}t^k
\]
to get, for $\omega\in\Sph_{p'}$ and $0<s<R_\varphi$,
\[
\Upsilon_s(\omega)=
\sum_{k=1}^{+\infty}\frac{2k-1}{(2k)!}s^{2k}M_{2k}(\omega),
\]
where
\[
M_{2k}(\omega):=\int_{\R^N}(x\cdot\omega)^{2k}K(\|x\|_p)dx\,.
\]

By Lemma \ref{lem:extremizers}, for every $k\ge1$, the minima and the maxima 
of $M_{2k}$ on $\Sph_{p'}$ are uniquely attained on the set of points $Z_*$ and $Z^*$
defined there. It follows that, for any $\omega\in\Sph_{p'}$, $z_*\in Z_*$, $z^*\in Z^*$ 
and $0<s<R_\varphi$, there holds
\[
\Upsilon_s(z_*)+(M_2(\omega)-M_2(z_*))\frac{s^2}2\le\Upsilon_s(\omega)\le\Upsilon_s(z^*)
+(M_2(\omega)-M_2(z^*))\frac{s^2}2,
\]
and, we recall, $M_2(z_*)\leq M_2(\omega)\leq  M_2(z^*)$.
In particular, the minimum of $\Upsilon_s$ is uniquely attained on $Z_*$ while the 
maximum is uniquely attained on $Z^*$.
Taking the limit  $s\to R_\varphi^-$ in the above inequalities 
and passing back from $\omega_\xi\in\Sph_{p'}$ to $\xi=\omega_\xi/|\omega_\xi|$
and from $z_*,z^*\in\Sph_{p'}$ to $z_*/|z_*|,z^*/|z^*|\in\Sph$, we conclude 
the stated results for $\Upsilon$.\qedhere
\end{proof}

\section*{Acknowledgements} 

The research leading to these results has received funding from the European Union -- Next Generation EU, on the PRIN project 2022W58BJ5 \lq\lq PDEs and optimal control methods in mean field games, population dynamics and multi-agent models''. This work also received funding from the
ANR project “ReaCh” (ANR-23-CE40-0023-01).

\section*{Declaration of Generative AI Use}

The authors used ChatGPT solely to assist with language editing and the verification of independently obtained mathematical results. All mathematical results and proofs are original contributions of the authors. The authors take full responsibility for the content presented in this manuscript.

\bigskip

\bibliographystyle{siam}
\bibliography{biblio}

\end{document}